\documentclass[12pt]{amsart}
\usepackage{txfonts}      
\usepackage{amssymb}
\usepackage{eucal}
\usepackage{amsmath}
\usepackage{amscd}
\usepackage{xcolor}
\usepackage{multicol}
\usepackage[all]{xy}           
\usepackage{graphicx}
\usepackage{color}
\usepackage{colordvi}
\usepackage{xspace}
\usepackage{amssymb}
\usepackage{tikz}
\usepackage{makecell}
\usepackage{appendix}
\usepackage{enumerate,enumitem}
\usepackage{amsthm}
\usepackage[thicklines]{cancel}
\usepackage[compress]{cite}
\usepackage{ifpdf}
\ifpdf
\usepackage[colorlinks,final,backref=page,hyperindex]{hyperref}
\else
\usepackage[colorlinks,final,backref=page,hyperindex,hypertex]{hyperref}
\fi

\usepackage[active]{srcltx} 
\newtheorem{thm}{Theorem}[section]
\newtheorem{lem}[thm]{Lemma}
\newtheorem{cor}[thm]{Corollary}
\newtheorem{pro}[thm]{Proposition}
\theoremstyle{definition}
\newtheorem{defi}[thm]{Definition}
\newtheorem{ex}[thm]{Example}
\newtheorem{rmk}[thm]{Remark}

\title[Completed Lie bialgebras] 
{Completed Lie bialgebras from noncommutative almost Poisson bialgebras}

\author{Qinxiu Sun}
\address{Qinxiu Sun, Department of Mathematics, Zhejiang University of Science and Technology, Hangzhou, 310023} \email{qxsun@126.com}

\author{Yichi Wang}
\address{Yichi Wang, Department of Mathematics, Zhejiang University of Science and Technology, Hangzhou, 310023} \email{2701259890@qq.com}

\author{Shuangjian Guo}
\address{ Shuangjian Guo, School of Mathematics and Statistics, Guizhou University of Finance and Economics, Guiyang, 550025}
         \email{shuangjianguo@126.com}
         


\begin{document}

\begin{abstract}
We develop a bialgebra theory for coherent noncommutative almost
Poisson algebras, whose skew-symmetric brackets may fail the Jacobi
identity. We characterize these bialgebras by matched pairs and
quadratic noncommutative almost
Poisson algebras, and give a depolarization
criterion in terms of two products and two coproducts. In the
coboundary setting, we introduce the noncommutative almost Poisson
Yang-Baxter equation (NAP-YBE), relate its skew-symmetric solutions
to $\mathcal{O}$-operators, and study solutions with invariant symmetric part.
We construct a completed Lie bialgebra on $A\otimes B$, where $A$
is a finite-dimensional noncommutative almost Poisson bialgebra
and $B$ is a quadratic $\mathbb Z$-graded symmetric
$\mathrm{AWB}^{!}$-algebra. Polarization decomposes this tensor
construction into two compatible completed Lie bialgebra structures.
The graded invariant form on $B$ also allows us to lift NAP-YBE
solutions with invariant symmetric part to completed solutions of the CYBE
 with $\mathrm{ad}$-invariant symmetric part.

\end{abstract}

\maketitle

\vspace{-1.2cm}

\tableofcontents

\vspace{-1.2cm}

\allowdisplaybreaks

\section{Introduction}\label{sec:introduction}
Poisson algebras originated from the study of Hamiltonian mechanics and are connected to various
fields. Algebraically, a Poisson algebra is a commutative associative algebra with a Lie bracket satisfying Leibniz rule,
 the Jacobi identity ensures that Hamiltonian vector fields close under commutation. A parallel development sought 
 to remove the commutativity of the associative product while retaining the Leibniz rule. 
 Early formulations of Poisson structures on noncommutative algebras
appeared in the work of Block and Getzler~\cite{BG} and Xu~\cite{Xu}.
 
 A natural weakening in the commutative direction removes the Jacobi identity while retaining the Leibniz rule.
 Such objects were introduced independently in ~\cite{CW} as almost Poisson algebras and 
 as general Poisson algebras in ~\cite{Sh}, later called generic Poisson algebras. The prototypical example is the algebra of 
 smooth functions on a manifold with an arbitrary bivector field $\Lambda$ and bracket $\{f,g\}=\Lambda(df,dg)$.
  This bracket is Poisson precisely when the Schouten bracket $[\Lambda,\Lambda]=0$. Dotsenko~\cite{DK} studied
how relaxing the Jacobi identity changes the deformation
quantization problem for commutative almost Poisson algebras. In this paper, we study algebras with a possibly noncommutative
associative product and a skew-symmetric bracket that satisfies the
Leibniz rule and may fail the Jacobi identity.

Casas and Pirashvili~\cite{CP} defined an algebra with bracket (AWB)
as an associative algebra $(A,\circ)$ with a bilinear bracket satisfying the Leibniz rule
\begin{equation}\label{Aw1}
[x\circ y,z]=[x,z]\circ y+x\circ[y,z].
\end{equation}
If the AWB bracket is skew-symmetric, this rule implies
\begin{equation}\label{Aw01}[x,y\circ z]=[x,y]\circ z+y\circ[x,z].\end{equation}
 Thus a skew AWB is exactly
what we call a noncommutative almost Poisson algebra.
A commutative product gives an almost Poisson algebra, while a
bracket satisfying Jacobi gives a noncommutative Poisson algebra.
For the commutative case, Mabrouk~\cite{Mab} developed almost
Poisson Drinfel'd bialgebras and studied embeddings into AWBs.

We require coherence on both sides of a noncommutative almost Poisson
bialgebra. On the algebra side, the identity
\begin{equation}\label{Aw2}
[x,y\circ z]+[y,z\circ x]+[z,x\circ y]=0
\end{equation}
ensures that the dual regular actions satisfy the representation
identities. The associative part forms an antisymmetric
infinitesimal bialgebra, and mixed identities couple the two
products and coproducts. This framework is informed by the
noncommutative Poisson bialgebras of Liu, Bai and Sheng~\cite{Lbs}.
We characterize our bialgebras by matched pairs.
The study of coboundary noncommutative almost Poisson bialgebras naturally leads to 
the noncommutative almost Poisson Yang-Baxter equation (NAP-YBE),
  whose skew-symmetric solutions give rise to coboundary bialgebras. Furthermore, 
  we investigate solutions of the NAP-YBE 
  with invariant symmetric part. 

Affinization uses graded coefficients to construct infinite-dimensional
Lie algebras. The loop algebra is a familiar example, with ordinary
Laurent multiplication supplying the coefficients. In their study of
Poisson brackets of hydrodynamic type, Balinskii and Novikov obtained
Lie algebras from Novikov algebras~\cite{BN}. Hong, Bai and Guo extended this construction
to bialgebras. An invariant form on the graded right Novikov coefficient
algebra supplies the coproduct needed for the completed Lie
cobracket~\cite{Hbg}. Related constructions use perm and pre-Lie
bialgebras~\cite{LZB}, dendriform $D$-bialgebras~\cite{Ho}, or Zinbiel
bialgebras with graded Leibniz coefficients~\cite{HL}.

To adapt affinization to AWBs,
we obtain the coefficient operations from the quadratic dual
$\mathcal P^!$ of the binary quadratic AWB operad $\mathcal P$.
The canonical morphism
$\mathrm{Lie}\to\mathcal P\otimes_{\mathrm H}\mathcal P^!$
gives the tensor bracket~\eqref{Af01}, with one coefficient operation
paired with the associative product and the other with the AWB
bracket. Here $\otimes_{\mathrm H}$ denotes the tensor product of
operads taken in each arity~\cite{GK}.
For skew AWBs, the bracket contribution combines into
$[a,b]\otimes(u\ast v+v\ast u)$, motivating the symmetric coefficient
operation in \eqref{Af1}. The coefficient identities ensure Jacobi for
the tensor bracket even when the input bracket fails it.
For a noncommutative almost Poisson bialgebra $A$ and a 
quadratic $\mathbb Z$-graded symmetric $\mathrm{AWB}^{!}$-algebra $B$,
the invariant form on $B$ gives the two completed coefficient
coproducts. These yield a completed Lie bialgebra on $A\otimes B$
(Theorem~\ref{LNP5}). The same form lifts NAP-YBE solutions with
invariant symmetric part to completed solutions of CYBE, preserving
invariance of the symmetric part and skew-symmetry
(Theorem~\ref{LNP6}).

Section~2 characterizes coherence by an adjoint $2$-cocycle
condition and relates it to infinitesimal Lie deformations. It
studies formal deformations and semiclassical limits, describes
polarization, and gives a criterion for depolarization by two
bilinear products. The section concludes with (quasi-) representations and
matched pairs.
Section~3 establishes a bialgebra theory for coherent noncommutative
almost Poisson algebras and  extends two-product
depolarization to bialgebras. It also introduces
the NAP-YBE, relates its skew-symmetric solutions to
$\mathcal{O}$-operators, and studies quasi-triangular bialgebras.
 Section~4 constructs completed Lie bialgebras by affinization,
decomposes the resulting structures by polarization, and lifts
solutions of the NAP-YBE with invariant symmetric part to
completed solutions of the CYBE whose symmetric part is $\mathrm{ad}$-invariant.

\textbf{Convention and Notation}. Throughout the paper, $\mathbb K$ is a field of characteristic zero. 
 All vector spaces and algebras are over $\mathbb K$. Unless otherwise stated, algebras are finite-dimensional,
 although many results still hold in the infinite-dimensional case.
 \begin{enumerate}
	\item  Let $A$ be a vector space with a binary operation $\ast:A\otimes A\longrightarrow A$. Define linear maps
$L_{\ast}, R_{\ast}:A\rightarrow \hbox{End}(A)$ by
 $L_{\ast}(a)b=a\ast b, \  \ R_{\ast}(a)b=b\ast a$ for all$~a, b\in A$. If $(A, [ \ , \ ])$ is an algebra with $[ \ , \ ]$ 
 a skew-symmetric bracket, set $\mathrm{ad}(a)b=[a,b]$.
 \item Suppose that $V$ is a vector space. Let $\tau:V\otimes V\longrightarrow V\otimes V ,~\tau(w\otimes w')=w'\otimes w$ be the flip operator
 and the identity map $I:V\longrightarrow V, \ \ I(w)=w $ for all$~w, w'\in V$.
 \item Let $V_1, V_2$ be two vector spaces and $\varphi:V_1\longrightarrow V_2 $ be a linear map. Denote the dual (linear)
map by $\varphi^{*}:V_{2}^{*}\longrightarrow V_{1}^{*}$ 
\begin{equation*}\langle u,\varphi^{*}(w^{*})\rangle=\langle \varphi(u),w^{*}\rangle, \ \ ~\forall~u\in V_1,w^{*}\in V_{2}^{*}.\end{equation*}
 \item Let $V$ be a vector space. For any linear map $f:A\longrightarrow \hbox{End}(V)$,
define a linear map $f^{*}:A\longrightarrow \hbox{End}(V^{*})$ by $\langle
f^{*}(x)u^{*},v\rangle=-\langle u^{*},f(x)v\rangle$ for all $x\in A,
u^{*}\in V^{*}, v\in V$.
\item Let
 $r=\sum\limits_{i}a_i\otimes b_i \in A\otimes A$. Put
$ r_{12}=\sum_{i}a_i\otimes b_i\otimes 1,~r_{13}=\sum_{i}a_i\otimes 1\otimes b_i,~r_{32}=\sum_{i} 1\otimes b_i\otimes a_i$,
where $1$ is the unit if $(A,\ast)$ is unital or a symbol playing a similar role to the unit for the
non-unital cases. The operation is given in an obvious way. For example,
\begin{small}
\begin{align*}
r_{12}\ast r_{13}:=\sum_{i,j}a_i\ast a_j\otimes b_i\otimes b_j,\;r_{13}\ast r_{32}:=\sum_{i,j}a_i\otimes b_j\otimes b_i\ast a_j.
\end{align*}\end{small}
\item For any $\mathbb{Z}$-graded vector space $B=\oplus_{i\in\mathbb{Z}}B_{i}$, we assume that each component $B_{i}$
is finite-dimensional.
\end{enumerate}

\section{Noncommutative almost Poisson algebras}

We determine the minimum dimensions of algebras with noncommutative
multiplication and a nonzero Jacobiator in the general and coherent
cases. We then relate coherence to infinitesimal Lie deformations and
study formal deformations and semiclassical limits. We also
discuss polarization and give a criterion for depolarization
by two bilinear products. Finally, we develop representations
 and matched pairs for the bialgebra
characterization in Section~3.

\subsection{Coherence and deformations}

\begin{defi} \label{Amp} A noncommutative almost Poisson algebra is an associative algebra $(A,\circ )$ equipped
with a skew bracket $[ \ , \ ]:A\otimes A\longrightarrow A$ satisfying 
Eq.~\eqref{Aw1}.
Such an algebra is called coherent if it also satisfies Eq.~\eqref{Aw2}.
\end{defi}

\begin{ex} \label{Awe1}
Let $A=\mathbb K\varepsilon_1\oplus\mathbb K\varepsilon_2\oplus\mathbb K\varepsilon_3$. Define a multiplication $\circ$
and a skew-symmetric bracket by 
\begin{align*}  \varepsilon_1\circ \varepsilon_i=\varepsilon_i~( i=1,2,3),  \qquad  
   [\varepsilon_1,\varepsilon_2]=\varepsilon_2,\qquad [\varepsilon_2,\varepsilon_3]=\varepsilon_3,
       \end{align*}
respectively. All unlisted products and brackets are zero, except for
brackets determined by skew-symmetry. Then $(A,\circ, [ \ , \ ])$ is a noncommutative almost Poisson algebra.
This example is not coherent, and the bracket $[ \ , \ ]$
 does not satisfy the Jacobi identity. Indeed,
\begin{align*}
J(\varepsilon_1,\varepsilon_2,\varepsilon_3)=[\varepsilon_1,[\varepsilon_2,\varepsilon_3] ]+[\varepsilon_2,[\varepsilon_3,\varepsilon_1] ]
+[\varepsilon_3,[\varepsilon_1,\varepsilon_2] ]=-\varepsilon_3
\ne0.
 \end{align*}
 and
 \begin{align*}
 [\varepsilon_3,\varepsilon_1\circ \varepsilon_2]+ 
 [\varepsilon_2,\varepsilon_3\circ \varepsilon_1]+[\varepsilon_1,\varepsilon_2\circ \varepsilon_3]=-\varepsilon_3,
 \end{align*}
which implies that Eq.~\eqref{Aw2} fails. 
\end{ex}

\begin{ex} \label{Awe2}
Let $A=\mathbb K\varepsilon_1\oplus\mathbb K\varepsilon_2\oplus\mathbb K\varepsilon_3\oplus\mathbb K\varepsilon_4$.
 Define a multiplication $\circ$
and a skew-symmetric bracket respectively by (only non-zero products are listed):
\begin{align*}&  
\varepsilon_1\circ \varepsilon_2=\varepsilon_4,\qquad
\varepsilon_2\circ \varepsilon_1=-\varepsilon_4,
\\&[\varepsilon_1,\varepsilon_2]=\varepsilon_1,\qquad
[\varepsilon_1,\varepsilon_3]=\varepsilon_3,\qquad
[\varepsilon_2,\varepsilon_4]=-\varepsilon_4.\end{align*}
Then $(A,\circ,[ \ , \ ])$ is a coherent noncommutative almost Poisson
algebra whose bracket does not satisfy the Jacobi identity. 
Indeed,
\begin{align*}
[\varepsilon_1,[\varepsilon_2,\varepsilon_3] ]+[\varepsilon_2,[\varepsilon_3,\varepsilon_1] ]
+[\varepsilon_3,[\varepsilon_1,\varepsilon_2] ]=-\varepsilon_3
\ne0.
\end{align*}
\end{ex}

\begin{pro} Assume that associative algebras are not assumed to be unital.
Then
\begin{enumerate}
\item \label{De1} The smallest dimension of a noncommutative almost Poisson algebra with noncommutative
multiplication whose bracket fails the Jacobi identity is three.
\item \label{De2} The smallest dimension of a coherent noncommutative almost Poisson algebra with
noncommutative multiplication whose bracket fails the Jacobi
identity is four.
\end{enumerate}
\end{pro}

\begin{proof}
For a skew-symmetric bracket, denote
\begin{equation*}J(x,y,z)
=[x,[y,z]]+[y,[z,x]]+[z,[x,y]]
\end{equation*}
for all $x,y,z\in A$. 
It is clear that $J(x,y,z)=0$ on a vector space of dimension at most
two. In view of Example~\ref{Awe1}, the Item \eqref{De1} holds.

Suppose that $A$ is a three-dimensional coherent noncommutative almost Poisson algebra
with noncommutative multiplication. 
By skew-symmetry and Eq.~\eqref{Aw1}, we know that
$\mathrm{ad}(x)=[x,-]$ is a derivation of $\circ$. Since
\begin{equation*}
 J(x,y,-)=\mathrm{ad}(x)\mathrm{ad}(y)-\mathrm{ad}(y)\mathrm{ad}(x)-\mathrm{ad}([x,y]),
\end{equation*}
it follows that $ J(x,y,-)$ is also a derivation of $\circ$.
By skew-symmetry and Eq.~\eqref{Aw2},
\begin{equation*}
C(x,y,z)=[x,y\circ z]+[y,z\circ x]+[z,x\circ y]=0.\end{equation*}
Note that
\begin{equation*}
\mathrm{ad}(u)[x,s]=[\mathrm{ad}(u)x,s]+[x,\mathrm{ad}(u)s]+ J(u,x,s),~\forall~u,x,s\in A.
\end{equation*}
Apply this formula to each term of $\mathrm{ad}(u) C(x,y,z)$ and use
the derivation rule for $\mathrm{ad}(u)$ on $\circ$. We obtain
\begin{small}
\begin{align*}
C(\mathrm{ad}(u)x,y,z)+C(x,\mathrm{ad}(u)y,z)+C(x,y,\mathrm{ad}(u)z)
   + J(u,x,y\circ z)+ J(u,y,z\circ x) + J(u,z,x\circ y)=0.
\end{align*}\end{small}
Due to $C(\mathrm{ad}(u)x,y,z)=C(x,\mathrm{ad}(u)y,z)=C(x,y,\mathrm{ad}(u)z)=0$, we obtain
\begin{align*}
 J(u,x,y\circ z)+ J(u,y,z\circ x)+ J(u,z,x\circ y)=0.
\end{align*}
Taking $u=x$, then
\begin{align*}
0&= J(x,y,z\circ x)+ J(x,z,x\circ y)= J(x,y,z)\circ x
  +x\circ J(x,z,y)\\
&= J(x,y,z)\circ x-x\circ J(x,y,z),
\end{align*}
which implies that
$J(x,y,z)\circ x=x\circ J(x,y,z)$. Likewise,
\begin{align*}J(x,y,z)\circ y=y\circ J(x,y,z),\qquad J(x,y,z)\circ z=z\circ J(x,y,z).\end{align*}
 If $x,y,z$ are linearly independent, they form a basis
of $A$, so $ J(x,y,z)$ commutes with every element of
$A$. If they are linearly dependent, then $J(x,y,z)=0$.
Thus $ J(x,y,z)$ lies in the associative
center of $A$.
Now choose $u,v\in A$ such that $w=u\circ v-v\circ u\ne0$,
and extend $w$ to a basis $\{\varepsilon_1,\varepsilon_2,w\}$. 
Since $J(\varepsilon_1,\varepsilon_2,-)$ is a derivation and
$J(\varepsilon_1,\varepsilon_2,u),J(\varepsilon_1,\varepsilon_2,v)$ lie in the associative center, we have
\begin{align*}
J(\varepsilon_1,\varepsilon_2,w)
&=J(\varepsilon_1,\varepsilon_2,u\circ v-v\circ u)\\
&=J(\varepsilon_1,\varepsilon_2,u)\circ v+u\circ J(\varepsilon_1,\varepsilon_2,v)
  -J(\varepsilon_1,\varepsilon_2,v)\circ u-v\circ J(\varepsilon_1,\varepsilon_2,u)\\
&=0.
\end{align*}
Together with Example~\ref{Awe2}, the conclusion \eqref{De2} holds.
\end{proof}

The relation between coherent noncommutative Poisson algebras and
compatible Lie algebras in~\cite{Lbs} has an infinitesimal counterpart
for noncommutative almost Poisson algebras. 

Recall that a compatible Lie algebra $(\mathfrak{g}, [ \ , \ ]_1, [ \ , \ ]_2)$ consists of two Lie algebras
 $(\mathfrak{g}, [ \ , \ ]_1)$ 
 and $(\mathfrak{g}, [ \ , \ ]_2)$ such that for any $k_1, k_2 \in \mathbb{K}$, the following bilinear operation
\begin{equation*}
[x, y] = k_1[x, y]_1 + k_2[x, y]_2, \quad \forall \; x, y \in \mathfrak{g}
\end{equation*}
defines a Lie algebra structure on $\mathfrak{g}$.

\begin{pro} \cite{GV} \label{Col} Let $(\mathfrak{g}, [ \ , \ ]_1)$ and $(\mathfrak{g}, [ \ , \ ]_2)$ be two Lie algebras. 
Then $(\mathfrak{g}, [ \ , \ ]_1, [ \ , \ ]_2)$ is a compatible Lie algebra if and only if for any $x, y, z \in \mathfrak{g}$,
 the following equation holds
\begin{equation*}
[[x, y]_1, z]_2 + [[y, z]_1, x]_2 + [[z, x]_1, y]_2 + [[x, y]_2, z]_1 + [[y, z]_2, x]_1 + [[z, x]_2, y]_1 = 0. 
\end{equation*}
\end{pro}

\begin{pro} \label{Daw1}
Let $(A,\circ,[ \ , \ ])$ be a noncommutative almost Poisson algebra. Write
$[x,y]_\circ=x\circ y-y\circ x$ for the commutator Lie bracket.
Then the following conditions are equivalent.
\begin{enumerate}
\item \label{Coh1} $A$ is coherent.
\item \label{Coh2} The given bracket $[ \ , \ ]$ is a Chevalley-Eilenberg
$2$-cocycle of the commutator Lie algebra $(A,[ \ , \ ]_\circ)$
with coefficients in its adjoint representation. Explicitly, for all
$x,y,z\in A$,
\begin{align}\label{Jf}
0={}&[x,[y,z]]_\circ+[y,[z,x]]_\circ+[z,[x,y]]_\circ\\
&-[[x,y]_\circ,z]-[[y,z]_\circ,x]-[[z,x]_\circ,y].
\end{align}
\item \label{Coh3}
The bracket $[ \ , \ ]_\circ+t[ \ , \ ]$ defines an infinitesimal
deformation of $(A,[ \ , \ ]_\circ)$ over $\mathbb K[t]/(t^2)$.
\end{enumerate}
In the coherent case, the two brackets form a compatible Lie algebra
if and only if $[ \ , \ ]$ satisfies the Jacobi identity.
\end{pro}

\begin{proof} $\eqref{Coh1} \Longleftrightarrow\eqref{Coh2}$.
Write $\beta(x,y)=[x,y]$ and set
\[
C(x,y,z)=\sum_{\mathrm{cyc}}[x,y\circ z],
\qquad
J(x,y,z)=\sum_{\mathrm{cyc}}[x,[y,z]].
\]
Since $[ \ , \ ]$ is skew-symmetric, Eq.~\eqref{Aw2} holds if and only if 
$C(x,y,z)=0$ for all $x,y,z\in A$. Eq.~\eqref{Aw01} implies that
\begin{align*}
C(x,y,z)
&=\sum_{\mathrm{cyc}}\bigl([x,y]\circ z+y\circ[x,z]\bigr)\\
&=\sum_{\mathrm{cyc}}\bigl([x,y]\circ z-z\circ[x,y]\bigr)
 =\sum_{\mathrm{cyc}}[[x,y],z]_\circ,
\end{align*}
 By Eq.~\eqref{Aw01}, we get
\begin{align*}
[x,[y,z]_\circ]=[[x,y],z]_\circ+[y,[x,z]]_\circ=[[x,y],z]_\circ+[[z,x],y]_\circ.
\end{align*}
It follows that
\begin{align*}
\sum_{\mathrm{cyc}}[x,[y,z]_\circ]=2C(x,y,z),\qquad
\sum_{\mathrm{cyc}}[x,[y,z]]_\circ=-C(x,y,z).
\end{align*}
Thus, the Chevalley-Eilenberg differential of $(A,[\, ,\,]_\circ)$ with coefficients
in its adjoint representation satisfies 
\begin{align*}
(d_{\mathrm{CE}}\beta)(x,y,z)
&=\sum_{\mathrm{cyc}}
  \bigl([x,\beta(y,z)]_\circ-\beta([x,y]_\circ,z)\bigr)\\
&=\sum_{\mathrm{cyc}}
  \bigl([x,[y,z]]_\circ+[x,[y,z]_\circ]\bigr)=C(x,y,z),
\end{align*}
which yields that $\eqref{Coh1} \Longleftrightarrow\eqref{Coh2}$.

$\eqref{Coh2} \Longleftrightarrow\eqref{Coh3}$. $[ \ , \ ]_\circ+t[ \ , \ ]$ is skew-symmetric since both $[ \ , \ ]_\circ$ 
and $[ \ , \ ]$ are skew-symmetric.
Let $J_{0}$ and $J_{t}$ denote the Jacobiators of
  $[ \ , \ ]_\circ$ and $[ \ , \ ]_\circ+t[ \ , \ ]$ respectively.
  By direct calculation,
\begin{align*}J_{t}(x,y,z)=&J_{0}(x,y,z)+t^{2}\big([x,[y,z]]+[y,[z,x]]+[z,[x,y]]\big)
\\&+t\big([x,[y,z]]_{\circ}+[y,[z,x]]_{\circ}+[z,[x,y]]_{\circ}\big)
+t\big([x,[y,z]_{\circ}]+[y,[z,x]_{\circ}]+[z,[x,y]_{\circ}]\big)
\\=&t^{2}\big([x,[y,z]]+[y,[z,x]]+[z,[x,y]]\big)
+t\big([x,[y,z]]_{\circ}+[y,[z,x]]_{\circ}+[z,[x,y]]_{\circ}\big)
\\&+t\big([x,[y,z]_{\circ}]+[y,[z,x]_{\circ}]+[z,[x,y]_{\circ}]\big)
\end{align*}
 Consequently, $J_{t}(x,y,z)=0$ over $\mathbb K[t]/(t^2)$ if and only if Eq.~\eqref{Jf} holds,
 that is, $\eqref{Coh2} \Longleftrightarrow\eqref{Coh3}$.
  
If $(A,\circ,[ \ , \ ])$ is coherent, then Eq.~\eqref{Jf} holds.
Combining Proposition \ref{Col}, In the coherent case, the two brackets
 $[ \ , \ ]_\circ$ and $[ \ , \ ]$ form a compatible Lie algebra
if and only if $[ \ , \ ]$ satisfies the Jacobi identity. 
  
\end{proof}

We now consider deformations of the bracket with the associative
product fixed.

\begin{defi}
Let $(A,\circ,[\, ,\,])$ be a noncommutative almost Poisson
algebra. A \emph{formal deformation with fixed associative product}
is a noncommutative almost Poisson algebra $(A[[t]],\circ,[\, ,\,]_t)$
over $\mathbb K[[t]]$ in which $\circ$ is extended coefficientwise and
\[
[x,y]_t=[x,y]+\sum_{n\geq 1}t^n\gamma_n(x,y),
\qquad x,y\in A,
\]
for skew-symmetric bilinear maps $\gamma_n:A\otimes A\to A$.
The deformation is coherent if the deformed bracket $[ \ , \ ]_t$ satisfies
Eq.~\eqref{Aw2}. Reduction modulo $t^2$ gives an infinitesimal
deformation with fixed associative product.
\end{defi}

\begin{pro}\label{Daw2}
Let $(A,\circ,[ \ , \ ])$ be a noncommutative almost Poisson algebra
and let $\gamma\colon A\times A\to A$ be a skew-symmetric bilinear map.
Keep the associative product fixed and define
\[
[x,y]_t=[x,y]+t\gamma(x,y).
\]
Then $(A[[t]],\circ,[ \ , \ ]_t)$ is a formal deformation of
$(A,\circ,[ \ , \ ])$ if and only if
\begin{align}\label{De3}
\gamma(x\circ y,z)=\gamma(x,z)\circ y+x\circ\gamma(y,z)
\end{align}
for all $x,y,z\in A$. If $A$ is coherent, the deformation is
coherent if and only if
\begin{align}\label{De4}
\gamma(x,y\circ z)+\gamma(y,z\circ x)+\gamma(z,x\circ y)=0.
\end{align}
In particular, every infinitesimal deformation with fixed associative
product extends to a formal deformation by taking all higher-order
coefficients to be zero. This extension preserves coherence whenever
the infinitesimal deformation does.
\end{pro}

\begin{proof} Since $\gamma$ and $[ \ , \ ]$ are skew-symmetric, it follows that
$[ \ , \ ]_t$ is skew-symmetric.
By Eq.~\eqref{Aw1}, we have
\begin{align*}
[x\circ y,z]_t-[x,z]_t\circ y-x\circ[y,z]_t
=t\bigl(\gamma(x\circ y,z)-\gamma(x,z)\circ y
                   -x\circ\gamma(y,z)\bigr).
\end{align*}
Consequently, the
deformed bracket $[ \ , \ ]_t$ satisfies Eq.~\eqref{Aw1} if and only if
Eq.~\eqref{De3} holds for all $x,y,z\in A$.
If $A$ is coherent, Eq.~\eqref{Aw2} gives
\begin{align*}[x,y\circ z]_t+[y,z\circ x]_t+[z,x\circ y]_t
=t\bigl(\gamma(x,y\circ z)+\gamma(y,z\circ x)
                    +\gamma(z,x\circ y)\bigr).
\end{align*}
Hence, the deformation is coherent if and only if
Eq.~\eqref{De4} holds for all $x,y,z\in A$.

Finally, an infinitesimal deformation with fixed associative
product has bracket $[ \ , \ ]+t\gamma$ modulo $t^2$. Comparing
coefficients of $t$ in the Leibniz rule gives Eq.~\eqref{De3}.
If the infinitesimal deformation is coherent, the same comparison
in Eq.~\eqref{Aw2} gives Eq.~\eqref{De4}. By the preceding argument,
the same bracket on $A[[t]]$ gives the required formal deformation,
which is coherent in the latter case.
\end{proof}

If $(A,\circ,[ \ , \ ])$ is coherent, Proposition~\ref{Daw2}
shows that $[ \ , \ ]_\circ+t[ \ , \ ]$ defines a coherent formal
deformation of $(A,\circ,[ \ , \ ]_\circ)$ with fixed associative
product. Its reduction modulo $t^2$ is the infinitesimal Lie
deformation in Proposition~\ref{Daw1}.

In Example~\ref{Awe2}, define a  bilinear map
$\gamma$ by $\gamma(\varepsilon_2,\varepsilon_3)=-\gamma(\varepsilon_3,\varepsilon_2)
=\varepsilon_4$~( only non-zero ones are listed).
Here $A^2=\mathbb K\varepsilon_4$ annihilates $A$ on both sides.
Since $\gamma$ takes values in $A^2$ and vanishes whenever either
argument lies in $A^2$, it satisfies Eqs.~\eqref{De3} and~\eqref{De4}.
Thus $[ \ , \ ]+t\gamma$ gives a coherent formal deformation.

We next construct a semiclassical limit from a single formal product.

\begin{defi}\label{Fde1}
Let $(A,\circ)$ be an associative algebra. A formal product deformation
of $(A,\circ)$ is a sequence of bilinear maps
$\mu_n\colon A\otimes A\to A$ for $n\geq0$, with
$\mu_0(x,y)=x\circ y$. These maps define the
$\mathbb K[[t]]$-bilinear product $\star_t$ on $A[[t]]$ by
\[
x\star_t y=\sum_{n\geq0}t^n\mu_n(x,y),\qquad x,y\in A,
\]
extended coefficientwise. Let $\star_{-t}$ denote the product
obtained by replacing $t^n$ by $(-t)^n$ in this formula, and put
\[
m_t(x,y)=\frac{x\star_t y+x\star_{-t}y}{2},\qquad
d_t(x,y)=\frac{x\star_t y-x\star_{-t}y}{2}.
\]
For a bilinear operation $\diamond$, set
$\operatorname{as}_{\diamond}(x,y,z)
=(x\diamond y)\diamond z-x\diamond(y\diamond z)$.
\end{defi}

\begin{pro}\label{Fde2}
Let $\star_t$ be a formal product deformation of $(A,\circ)$ as in
Definition~\ref{Fde1}, with even part $m_t$ and odd part $d_t$.
Assume that $d_t(y,x)=-d_t(x,y)$ and 
\begin{equation}\label{De5}
\operatorname{as}_{\star_t}(x,y,z)
=\operatorname{as}_{d_t}(x,y,z)
 +m_t(d_t(x,z),y)-m_t(y,d_t(x,z))
\end{equation}
for all $x,y,z\in A$. Since $d_t$ has zero constant term, write
$d_t=t\beta_t$. Then $(A[[t]],m_t,\beta_t)$ is a noncommutative
almost Poisson algebra over $\mathbb K[[t]]$. In particular, its
reduction modulo $t$ gives a noncommutative almost Poisson algebra
on $A$ with operations
\[
x\circ y=x\star_0y,\qquad
[x,y]=\left.\frac{x\star_t y-x\star_{-t}y}{2t}\right|_{t=0}.
\]
Moreover, $(A[[t]],m_t,\beta_t)$ is coherent if and only if the odd part of
$\sum_{\mathrm{cyc}}\operatorname{as}_{\star_t}(x,y,z)$
is zero in $t$.

Conversely, every noncommutative almost Poisson algebra
$(A,\circ,[ \ , \ ])$ is obtained in this way by taking
$x\star_t y=x\circ y+t[x,y]$.
\end{pro}

\begin{proof} Note that $m_{t}=m_{-t},~d_{t}=-d_{-t}$ and $\star_t=m_t+d_t$.
By direct calculation,
\begin{align}\label{De6}
&\operatorname{as}_{\star_t}(x,y,z)-\operatorname{as}_{m_t}(x,y,z)-\operatorname{as}_{d_t}(x,y,z)
\\=&d_t(m_t(x,y),z)+m_t(d_t(x,y),z)
 -d_t(x,m_t(y,z))-m_t(x,d_t(y,z))\nonumber.
\end{align}
Comparing the even parts of Eq.~\eqref{De5} 
gives $\operatorname{as}_{m_t}=0$.
Define
\begin{align*}
F_t(x,y,z)=d_t(m_t(x,y),z)
 -m_t(d_t(x,z),y)-m_t(x,d_t(y,z)).
\end{align*}
The skew-symmetry $d_t(x,y)=-d_{t}(y,x)$ implies that
\begin{align*}
F_t(y,z,x)=-d_t(x,m_t(y,z))
 +m_t(d_t(x,y),z)+m_t(y,d_t(x,z)).
\end{align*}
Using Eqs.~\eqref{De5} and~\eqref{De6}, subtracting the right-hand side of
Eq.~\eqref{De5} from its left-hand side yields
\begin{align*}
\operatorname{as}_{\star_t}(x,y,z)-\operatorname{as}_{d_t}(x,y,z)-m_t(d_t(x,z),y)+m_t(y,d_t(x,z))
=F_t(x,y,z)+F_t(y,z,x)=0.
\end{align*}
Analogously, 
\begin{align*}
F_t(y,z,x)+F_t(z,x,y)=0, \qquad
F_t(z,x,y)+F_t(x,y,z)=0
\end{align*}
Consequently, 
\begin{align*}
0=&F_t(x,y,z)+F_t(y,z,x)+F_t(z,x,y)+F_t(x,y,z)
-F_t(y,z,x)-F_t(z,x,y)\\=&2F_t(x,y,z),
\end{align*}
 for all $x,y,z\in A$. It means that $F_t=0$.
Writing $d_t=t\beta_t$. It is clear that $\beta_t$ is skew-symmetric. Cancelling $t$ in $A[[t]]$ yields
\begin{align*}
\beta_t(m_t(x,y),z)
 =m_t(\beta_t(x,z),y)+m_t(x,\beta_t(y,z)).
\end{align*}
 Thus, $(A[[t]],m_t,\beta_t)$ is a noncommutative
almost Poisson algebra over $\mathbb K[[t]]$.
Taking constant terms gives the stated operations on $A$.
We now check the coherence assertion. 
By Eq.~\eqref{De5}, the odd
part of 
$\sum_{\mathrm{cyc}}\operatorname{as}_{\star_t}(x,y,z)$ is equal to
\begin{align*}
\sum_{\mathrm{cyc}}\bigl(m_t(d_t(x,z),y)-m_t(y,d_t(x,z))\bigr)
&=-\sum_{\mathrm{cyc}}
 \bigl(m_t(d_t(x,y),z)+m_t(y,d_t(x,z))\bigr).
\end{align*}
Using Eq.~\eqref{Aw1} and $d_t=t\beta_t$, we get
\begin{align*}
\sum_{\mathrm{cyc}}
\bigl(m_t(d_t(x,y),z)+m_t(y,d_t(x,z))\bigr)
=&\sum_{\mathrm{cyc}}d_t(x,m_t(y,z))
\\=&t\bigl(\beta_t(x,m_t(y,z))
       +\beta_t(y,m_t(z,x))
       +\beta_t(z,m_t(x,y))\bigr).
\end{align*}
By Eq.~\eqref{Aw2},
$(A[[t]],m_t,\beta_t)$ is coherent if and only if 
\begin{align*}
\beta_t(x,m_t(y,z))
       +\beta_t(y,m_t(z,x))
       +\beta_t(z,m_t(x,y))=0.\end{align*}
Thus, $(A[[t]],m_t,\beta_t)$ is coherent if and only if 
the odd
part of $\sum_{\mathrm{cyc}}\operatorname{as}_{\star_t}(x,y,z)$ is zero.

Conversely, suppose that $(A,\circ,[ \ , \ ])$ is a noncommutative almost Poisson algebra,
 take $\star_t=\circ+t[ \ , \ ]$. Then
$m_t=\circ$ and $d_t=t[ \ , \ ]$, so $d_t$ is skew-symmetric.
Associativity gives $\operatorname{as}_{m_t}=0$, and the
Leibniz rule for $[ \ , \ ]$ gives $F_t=0$. The expansion above
now gives Eq.~\eqref{De5}, and reduction modulo $t$ recovers
the original operations.
\end{proof}

\begin{rmk}
If $m_t$ is commutative, then
\begin{align*}
d_t(x,y)=\tfrac12\bigl(x\star_t y-y\star_t x\bigr).
\end{align*}
In this case, Eq.~\eqref{De5} reduces to the Kokoris identity
$\operatorname{as}_{\star_t}=\operatorname{as}_{d_t}$
\cite[Remark~5.2]{DK}.
\end{rmk}

\begin{ex}
Let $(A,\circ,[\, ,\,])$ be the coherent noncommutative almost
Poisson algebra in Example~\ref{Awe2}. Set
\[
x\star_t y=x\circ y+t[x,y].
\]
By Proposition~\ref{Fde2}, this formal product satisfies
Eq.~\eqref{De5}, with $m_t=\circ$ and $\beta_t=[\, ,\,]$.
The resulting formal noncommutative almost Poisson algebra
is coherent.

Since $\varepsilon_1\star_t\varepsilon_2=\varepsilon_4+t\varepsilon_1$
and $\varepsilon_2\star_t\varepsilon_2=0$, we obtain
\begin{align*}
\operatorname{as}_{\star_t}(\varepsilon_1,\varepsilon_2,\varepsilon_2)
=(\varepsilon_4+t\varepsilon_1)\star_t\varepsilon_2=2t\varepsilon_4+t^2\varepsilon_1.
\end{align*}
The semiclassical bracket is the original bracket, and
$J(\varepsilon_1,\varepsilon_2,\varepsilon_3)=-\varepsilon_3\ne 0.$
\end{ex}

\subsubsection*{Polarization and depolarization}

The usual polarization of a bilinear product separates its
symmetric and skew-symmetric parts, see E.~Remm,\cite {Re}.
For a noncommutative almost Poisson algebra, write $m(x,y)=x\circ y$
and $\beta(x,y)=[x,y]$. Polarizing $m$ gives
\[
s(x,y)=\tfrac12\bigl(m(x,y)+m(y,x)\bigr),\qquad
c(x,y)=\tfrac12\bigl(m(x,y)-m(y,x)\bigr).
\]
Since $m$ is associative, $c$ is a Lie bracket
and a biderivation of $m$. A derivation of $m$ is also a derivation of $m^{\mathrm{op}}$
and hence of both $s$ and $c$. Conversely, any common derivation
of $s$ and $c$ is a derivation of $m=s+c$. Thus $\beta$ is a
biderivation of $m$ if and only if it is a biderivation of both
$s$ and $c$.
Because $c$ is a biderivation of $s$, we have
\begin{align*}
c(s(x,y),z)&=s(c(x,z),y)+s(x,c(y,z)),\\
c(x,s(y,z))&=s(c(x,y),z)+s(y,c(x,z)).
\end{align*}
Therefore,
\begin{align*}
\operatorname{as}_{m}(x,y,z)=&\operatorname{as}_{s+c}(x,y,z)\\=&
s(s(x,y),z)+s(c(x,y),z)+c(s(x,y),z)
+c(c(x,y),z)\\&-s(x,s(y,z))-s(x,c(y,z))-c(x,s(y,z))-c(x,c(y,z))
\\=&s(s(x,y),z)+c(c(x,y),z)-s(x,s(y,z))-c(x,c(y,z))
\\=&\operatorname{as}_{s}(x,y,z)+\operatorname{as}_{c}(x,y,z).
\end{align*}
Since $c$ is a Lie bracket, it yields that
\begin{align*}
c(x,c(y,z))+c(y,c(z,x))+c(z,c(x,y))=0.
\end{align*} 
Hence,
\begin{align*}\operatorname{as}_c(x,y,z)=c(c(x,y),z)-c(x,c(y,z))
=-c(y,c(x,z)).
\end{align*}
Thus, $m$ is associative if and only if 
$\operatorname{as}_{s}(x,y,z)=c(y,c(x,z))$.
By Eq.~\eqref{Aw2}, $(A,m,\beta)$ is coherent if and only if 
\begin{align*}
\sum_{\mathrm{cyc}}\beta(x,m(y,z))=0.
\end{align*}
Observe that
\begin{align*}
\sum_{\mathrm{cyc}}\beta(x,m(y,z))=&\sum_{\mathrm{cyc}}\beta(x,c(y,z))+\sum_{\mathrm{cyc}}\beta(x,s(y,z))
\\=&\sum_{\mathrm{cyc}}\beta(x,c(y,z))+\sum_{\mathrm{cyc}}
  \bigl(s(\beta(x,y),z)+s(y,\beta(x,z))\bigr)\\
=&\sum_{\mathrm{cyc}}\beta(x,c(y,z))+\sum_{\mathrm{cyc}}
  \bigl(s(\beta(x,y),z)-s(\beta(z,x),y)\bigr)\\=&\sum_{\mathrm{cyc}}\beta(x,c(y,z)).
\end{align*}
Consequently,
$(A,m,\beta)$ is coherent if and only if $\sum_{\mathrm{cyc}}\beta(x,c(y,z))=0$.

The symmetric and skew-symmetric parts of $m+\beta$ are $s$ and
$c+\beta$ respectively. To recover $m$ and $\beta$ separately,
we use the two-term family $\star_t=m+t\beta$ from
Proposition~\ref{Fde2}. Its values at $t=1$ and $t=-1$ give the
two products $p=m+\beta$ and $q=m-\beta$.

\begin{pro} \label{Por}
Let $p$ and $q$ be bilinear products on a vector space $A$. Put
$m=\tfrac12(p+q)$ and $\beta=\tfrac12(p-q)$, and assume that
$\beta$ is skew-symmetric. Then $(A,m,\beta)$ is a noncommutative
almost Poisson algebra if and only if, for all $x,y,z\in A$,
\begin{align}\label{Dep1}
\tfrac12(\operatorname{as}_p+\operatorname{as}_q)(x,y,z)
  &=\operatorname{as}_\beta(x,y,z),\\
  \label{Dep2} \tfrac12(\operatorname{as}_p-\operatorname{as}_q)(x,y,z)
  &=m(\beta(x,z),y)-m(y,\beta(x,z)).
\end{align}
Under these conditions, $(A,m,\beta)$ is coherent if and only if
\begin{align}\label{Dep3}
\sum_{\mathrm{cyc}}\operatorname{as}_p(x,y,z)
=\sum_{\mathrm{cyc}}\operatorname{as}_q(x,y,z)
\qquad\text{for all }x,y,z\in A.
\end{align}
\end{pro}

\begin{proof}
According to Definition \ref{Amp}, $(A,m,\beta)$ is a noncommutative
almost Poisson algebra if and only if $\operatorname{as}_m(x,y,z)=0, F(x,y,z)=0$.
Furthermore, the noncommutative
almost Poisson algebra $(A,m,\beta)$ is coherent if and only if $\sum_{\mathrm{cyc}}\beta(x,m(y,z))=0$,
where 
\begin{align*}F(x,y,z)=\beta(m(x,y),z)-m(\beta(x,z),y)-m(x,\beta(y,z)).\end{align*}
  By skew-symmetry of $\beta$,
\begin{align*}
F(y,z,x)
 &=\beta(m(y,z),x)
   -m(\beta(y,x),z)-m(y,\beta(z,x))\\
 &=-\beta(x,m(y,z))
   +m(\beta(x,y),z)+m(y,\beta(x,z)).
\end{align*}        
Since $p=m+\beta$ and $q=m-\beta$, it follows that
\begin{align*}
\operatorname{as}_p(x,y,z)
 &=\operatorname{as}_m(x,y,z)+\operatorname{as}_\beta(x,y,z)
   +K(x,y,z),\\
\operatorname{as}_q(x,y,z)
 &=\operatorname{as}_m(x,y,z)+\operatorname{as}_\beta(x,y,z)
   -K(x,y,z),
\end{align*}
where
\begin{align*}
K(x,y,z)=\beta(m(x,y),z)+m(\beta(x,y),z)-\beta(x,m(y,z))-m(x,\beta(y,z)).
\end{align*}
Consequently,
\begin{align*}
(\operatorname{as}_p+\operatorname{as}_q)(x,y,z)
  &=2\operatorname{as}_\beta(x,y,z)+2\operatorname{as}_m(x,y,z),\\
(\operatorname{as}_p-\operatorname{as}_q)(x,y,z)
  &=2K(x,y,z).
\end{align*}
It follows that
\begin{align*}
K(x,y,z)-m(\beta(x,z),y)+m(y,\beta(x,z))=F(x,y,z)+F(y,z,x).
\end{align*}
Thus Eq.~\eqref{Dep2} holds if and only if
$F(x,y,z)+F(y,z,x)=0$ for all $x,y,z\in A$.
If $F(x,y,z)+F(y,z,x)=0$, then
\begin{align*}
F(x,y,z)=\frac{1}{2}\big(F(x,y,z)+F(y,z,x)+F(z,x,y)+F(x,y,z)-F(y,z,x)-F(z,x,y)\big)=0.
\end{align*}
Conversely, $F=0$ implies
Eq.~\eqref{Dep2}.
Thus, $(A,m,\beta)$ is a noncommutative
almost Poisson algebra if and only if Eqs.~\eqref{Dep1}-~\eqref{Dep2} hold.

$\beta$ is skew-symmetric gives
\begin{align*}
\sum_{\mathrm{cyc}}m(\beta(x,z),y)
=-\sum_{\mathrm{cyc}}m(\beta(z,x),y)=-\sum_{\mathrm{cyc}}m(\beta(x,y),z).
\end{align*}
Together with Eqs.~\eqref{Dep2} and ~\eqref{Aw01}, we obtain
\begin{align*}
\sum_{\mathrm{cyc}}
  (\operatorname{as}_p-\operatorname{as}_q)(x,y,z)=&2\sum_{\mathrm{cyc}} \bigl (m(\beta(x,z),y)-m(y,\beta(x,z))\bigr)
   \\=&-2\sum_{\mathrm{cyc}}
  \bigl(m(\beta(x,y),z)+m(y,\beta(x,z))\bigr)
 \\=&-2\sum_{\mathrm{cyc}}\beta(x,m(y,z)).
\end{align*}
Consequently, the noncommutative
almost Poisson algebra $(A,m,\beta)$ is coherent if and only if Eq.~\eqref{Dep3} holds.
\end{proof}

\subsection{Representations and matched pairs of noncommutative almost Poisson algebras}

\begin{defi} 
Let $(A,\circ,[ \ , \ ])$ be a noncommutative almost Poisson algebra, 
$V$ be a vector space and $l_{\circ},r_{\circ},\rho: A
		\longrightarrow \hbox{End} (V)$ be linear maps. 
\begin{enumerate}
	\item
		$(V,l_{\circ},r_{\circ},\rho)$ is called a
		 quasi-representation of $(A,\circ,[ \ , \ ])$ if they satisfy the following conditions for all $x,y\in A$:
		\begin{align}&\label{r1}l_{\circ}(x\circ y)=l_{\circ}(x)l_{\circ}(y),\\&
           \label{r2}l_{\circ}(y)r_{\circ}(x)=r_{\circ}(x)l_{\circ}(y),\\&
             \label{r3}r_{\circ}(x\circ y)=r_{\circ}(y)r_{\circ}(x),\\&
		\label{r4}\rho(x)r_{\circ}(y)=r_{\circ}(y)\rho(x)+r_{\circ}([x,y]),\\&
		\label{r5}\rho(x)l_{\circ}(y)=l_{\circ}(y)\rho(x)+l_{\circ}([x,y]).
		\end{align}
	\item  A quasi-representation $(V,l_{\circ},r_{\circ},\rho)$  is called a
 representation of $(A,\circ,[ \ , \ ])$ if the following condition is satisfied:
\begin{align}\label{r6}\rho(x\circ y)=r_{\circ}(y)\rho(x)+l_{\circ}(x)\rho(y).\end{align}
\end{enumerate}
	 \end{defi}

\begin{pro} \label{Dr} 
   Let $(A,\circ,[ \ , \ ])$ be a noncommutative almost Poisson algebra.
   \begin{enumerate}
 \item If $(V,l_{\circ},r_{\circ},\rho)$ is a quasi-representation of $(A,\circ,[ \ , \ ])$, 
 then $(V^*,-r_{\circ}^{*},-l_{\circ}^{*},\rho^{*})$ is also a quasi-representation of $(A,\circ,[ \ , \ ])$.

 \item If $(V,l_{\circ},r_{\circ},\rho)$ is a quasi-representation and satisfies
\begin{align}\label{r7}\rho(x\circ y)=\rho(y)r_{\circ}(x)+\rho(x)l_{\circ}(y),\end{align} 
   then $(V^*,-r_{\circ}^{*},-l_{\circ}^{*},\rho^{*})$ is a representation of $(A,\circ,[ \ , \ ])$.
   \end{enumerate}
\end{pro}

\begin{proof} (a) According to Lemma 2.1.2 \cite{B2}, 
we know that $(V^*,-r_{\circ}^{*},-l_{\circ}^{*})$ is a
representation of $(A,\circ)$. It therefore remains to verify that Eqs.~(\ref{r4})-(\ref{r5}) hold for the quadruple
$(V^*,-r_{\circ}^{*},-l_{\circ}^{*},\rho^{*})$
Indeed, Eq.~(\ref{r4}) follows from Eqs.~(\ref{r5}); Eq.~(\ref{r5}) follows from Eq.~(\ref{r4}).

(b) By Eq.~(\ref{r7}), we get that Eq.~(\ref{r6}) holds.
\end{proof}

\begin{ex} \label {Er} Let $(A,\circ,[ \ , \ ])$ be a noncommutative almost Poisson algebra.
Then  \begin{enumerate}
 \item $(A,L_{\circ}, R_{\circ},\mathrm{ad})$ is a
representation of $(A,\circ,[ \ , \ ])$, which is called the regular
representation of $(A,\circ,[ \ , \ ])$.
 \item $(A^{*},-R_{\circ}^{*},-L_{\circ}^{*},\mathrm{ad}^{*})$ is a 
quasi-representation of $(A,\circ,[ \ , \ ])$.
 \item $(A^{*},-R_{\circ}^{*},-L_{\circ}^{*},\mathrm{ad}^{*})$ is a
representation of $(A,\circ,[ \ , \ ])$ if and only if $(A,\circ,[ \ , \ ])$ is coherent.
 \end{enumerate}
\end{ex}

Recall the matched pairs of associative algebras studied in \cite{B2}. 
Let $(A_{1},\circ_{1})$ and
$(A_{2},\circ_{2})$ be two associative algebras. Suppose that there exist four linear maps
$l_{1},r_{1}:A_1\longrightarrow \hbox{End}(A_2)$
and $l_{2},r_{2}:A_2\longrightarrow \hbox{End}(A_1)$ such that
$(A_{2},l_{1},r_{1})$ and
 $(A_{1},l_{2},r_{2})$ are
 representations of the associative algebras $(A_{1},\circ_{1})$
and $(A_{2},\circ_{2})$ respectively, and they satisfy
the following conditions:
\begin{align*}l_{1}(x)(a\circ_{2}b)=l_{1}(r_{2}(a)x)b+(l_{1}(x)a)\circ_2b,\end{align*}
\begin{align*}r_{1}(x)(a\circ_{2}b)=r_{1}(l_{2}(b)x)a+a\circ_2(r_{1}(x)b),\end{align*}
\begin{align*}l_{2}(a)(x\circ_{1}y)=l_{2}(r_{1}(x)a)y+(l_{2}(a)x)\circ_1y,\end{align*}
  \begin{align*}r_{2}(a)(x\circ_{1}y)=r_{2}(l_{1}(y)a)x+x\circ_1(r_{2}(a)y),\end{align*}
  \begin{align*}l_{1}(l_2(a)x)b+(r_1(x)a)\circ_{2}b-r_{1}(r_{2}(b)x)a-a\circ_2(l_{1}(x)b)=0,\end{align*}
   \begin{align*}l_{2}(l_1(x)a)y+(r_2(a)x)\circ_{1}y-r_{2}(r_{1}(y)a)x-x\circ_1(l_{2}(a)y)=0,\end{align*} 
   for all $x,y\in A_1$ and $a,b\in A_2$. Then 
 $(A_{1},A_{2},l_{1},r_{1},l_{2},r_{2})$ is called a matched pair of associative algebras.

\begin{pro}\label{Mp}
	 Let $(A_1,\circ_1,[ \ , \ ]_1)$ and $(A_2,\circ_2,[ \ , \ ]_2)$ be two noncommutative almost Poisson algebras. Suppose that there are linear maps
$l_{\circ_1},r_{\circ_1},\rho_{1}:A_1\longrightarrow\hbox{End} (A_2)$ and
$l_{\circ_2},r_{\circ_2},\rho_{2}:A_2\longrightarrow \hbox{End} (A_1)$.
Define operations $\circ,[ \ , \ ]$ on $A_1\oplus A_2$ by
\begin{align}
&\label{Sc1}(x+a)\circ
(y+b)=x{\circ_1}y+l_{\circ_2}(a)y+r_{\circ_2}(b)x+a{\circ_2}b+l_{\circ_1}(x)b+r_{\circ_1}(y)a,\\
&\label{Sc2}[x+a,y+b]=[x,y]_1+\rho_{2}(a)y-\rho_{2}(b)x+[a,b]_2+\rho_{1}(x)b-\rho_{1}(y)a,
\end{align}
for all $~x,y\in A_1,a,b\in A_2$.
Then $(A_{1}\oplus A_{2},\circ,[ \ , \ ])$ is a noncommutative almost Poisson algebra 
if and only if the following conditions hold:
\begin{enumerate}
	\item $(A_2,l_{\circ_1},r_{\circ_1},\rho_{1})$ is a representation of $(A_1,\circ_1,[ \ , \ ]_1)$.
	\item $(A_1,l_{\circ_2},r_{\circ_2},\rho_{2})$ is a representation of $(A_2,\circ_2,[ \ , \ ]_2)$.
	\item $(A_1,A_2,l_{\circ_1},r_{\circ_1},l_{\circ_2},r_{\circ_2})$ is a matched pair of associative algebras.
	\item The following compatibility conditions hold for all $x,y\in A_1,a,b\in A_2$:
\begin{small}
	\begin{align}&\label{Sc3}\rho_{2}(a)(x\circ_1 y)=x\circ_1 (\rho_{2}(a)y)+(\rho_{2}(a)x)\circ_1 y
	-l_{\circ_2}(\rho_{1}(x)a)y-r_{\circ_2}(\rho_{1}(y)a)x,
\\&\label{Sc4}
[r_{\circ_2}(a)x,y]_1 +\rho_{2}(l_{\circ_1}(x)a)y=r_{\circ_2}(a)[x,y]_1 +x\circ_1 (\rho_{2}(a)y)-r_{\circ_2}(\rho_{1}(y)a)x
\\&\label{Sc5}[l_{\circ_2}(a)x,y]_1 +\rho_{2}(r_{\circ_1}(x)a)y=(\rho_{2}(a)y)\circ_1 x-l_{\circ_2}(\rho_{1}(y)a)x
+l_{\circ_2}(a)[x,y]_1 ,\\&
\label{Sc6}\rho_{1}(x)(a\circ_2 b)=a\circ_2 (\rho_{1}(x)b)+(\rho_{1}(x)a)\circ_2 b
	-l_{\circ_1}(\rho_{2}(a)x)b-r_{\circ_1}(\rho_{2}(b)x)a
\\&\label{Sc7}
[r_{\circ_1}(x)a,b]_2 +\rho_{1}(l_{\circ_2}(a)x)b=r_{\circ_1}(x)[a,b]_2 +a\circ_2 (\rho_{1}(x)b)-r_{\circ_1}(\rho_{2}(b)x)a,
\\&\label{Sc8}[l_{\circ_1}(x)a,b]_2 +\rho_{1}(r_{\circ_2}(a)x)b=(\rho_{1}(x)b)\circ_2 a-l_{\circ_1}(\rho_{2}(b)x)a
+l_{\circ_1}(x)[a,b]_2. 
\end{align}
\end{small}
\end{enumerate}
The resulting noncommutative almost Poisson algebra $(A_1\oplus A_2,\circ, [ \ , \ ])$ is denoted 
simply by $A_1\bowtie A_2$,  and $(A_1,A_2,l_{\circ_1},r_{\circ_1},\rho_{1},l_{\circ_2},r_{\circ_2},\rho_{2})$
satisfying the above conditions is called a matched pair of
noncommutative almost Poisson algebras.  Conversely, every noncommutative almost Poisson algebra with
 a decomposition into the direct sum of the underlying
vector spaces of two noncommutative almost Poisson subalgebras can be obtained in this way.
 \end{pro}

\begin{proof} To prove that $(A_1\oplus A_2,\circ, [ \ , \ ])$ is a noncommutative almost Poisson algebra,
we only need to check that Eq.~(\ref{Aw1}) holds for 
all $x+a,y+b,z+c\in A_1\oplus A_2$ with $x,y,z\in A_1,a,b,c\in A_2$. 
Indeed, we may verify the following cases through direct computations:
\begin{enumerate}
\item Eq.~(\ref{Aw1}) holds for $(x,y,a)$ if and only if Eqs.~(\ref {r6}) and (\ref{Sc3}) hold.
\item Eq.~(\ref{Aw1}) holds for $(x,a,y)$ if and only if Eqs.~(\ref {r5}) and (\ref{Sc4}) hold.
\item Eq.~(\ref{Aw1}) holds for $(a,x,y)$ if and only if Eqs.~(\ref {r4}) and (\ref{Sc5}) hold.
\item Eq.~(\ref{Aw1}) holds for $(a,b,x)$ if and only if Eqs.~(\ref {r6}) and (\ref{Sc6}) hold.
\item Eq.~(\ref{Aw1}) holds for $(a,x,b)$ if and only if Eqs.~(\ref {r5}) and (\ref{Sc7}) hold.
\item Eq.~(\ref{Aw1}) holds for $(x,a,b)$ if and only if Eqs.~(\ref {r4}) and (\ref{Sc8}) hold.
\end{enumerate}

On the other hand, assume that $A$ and $B$ are noncommutative almost Poisson subalgebras 
of a noncommutative almost Poisson algebra $C$ such that $C=A\oplus B$
which is a direct sum of the underlying vector spaces of $A$
and $B$, then it is easy to verify that the linear maps $l_A, r_A, \rho_A: A\longrightarrow \hbox{End}(B)$ 
and $l_B, r_B, \rho_B: B\longrightarrow \hbox{End}(A)$ determined by
\begin{equation*}x \circ a = l_A(x)a + r_B(a)x,~~ a \circ x = l_B(a)x + r_A(x)a,~~ [x,a]=\rho_A(x)a - \rho_B(a)x,~~\forall~x\in A,a\in B.\end{equation*}
satisfy Eqs.~\eqref{Sc3}-~\eqref{Sc8}. In addition, $(l_A, r_A,\rho_A)$ is a representation of $A$ and $(l_B, r_B, \rho_B)$ is a
 representation of $B$
\end{proof}

\begin{cor} 
Let $(A,\circ_A,[ \ , \ ]_A)$ be a noncommutative almost Poisson algebra and $(V ,l_{\circ},r_{\circ},\rho)$
 a representation of $(A,\circ_A,[ \ , \ ]_A)$. Then $(A\oplus V, \circ, [ \ , \ ])$ is a noncommutative almost Poisson algebra
 with  
 \begin{align*}&(x+a)\circ
(y+b)=x{\circ_A}y+l_{\circ}(x)b+r_{\circ}(y)a,\\
&[x+a,y+b]=[x,y]_A+\rho(x)b-\rho(y)a
\end{align*}
for all $x,y\in A$ and $a,b\in V$,
 which is called the semi-direct product of $(A,\circ_A,[ \ , \ ]_A)$ by $(V ,l_{\circ},r_{\circ},\rho)$.
 Moreover, $A\ltimes V$ is coherent if and only if $A$ is
coherent and $(V,l_\circ,r_\circ,\rho)$ satisfies Eq.~\eqref{r7}.

\end{cor}

\begin{proof}  
By Proposition~\ref{Mp}, $(A\oplus V,\circ,[ \ ,  \ ])$ is a noncommutative almost Poisson algebra.
For all $x,y\in A$ and $a\in V$,
\begin{align*}
C(x,y,a)&=[x,y\circ a]+[y,a\circ x]+[a,x\circ y]
  =[x,l_\circ(y)a]+[y,r_\circ(x)a]-\rho(x\circ_A y)a\\
  &=\rho(x)l_\circ(y)a+\rho(y)r_\circ(x)a
           -\rho(x\circ_A y)a.
\end{align*}
Thus, $C(x,y,a)=0$ when
Eq.~\eqref{r7} holds. Hence $A\oplus V$ is coherent if and only if $A$ is coherent and Eq.~\eqref{r7} holds.
 \end{proof}

\section{Noncommutative almost Poisson bialgebras and the noncommutative almost Poisson Yang-Baxter equation}\label{sec:awb-bialgebras}
In this section, we introduce the notion of noncommutative almost Poisson bialgebras 
and characterize them in terms of matched pairs of noncommutative almost Poisson algebras and quadratic doubles. 
The double construction extends the two-product depolarization
criterion of Section~2 to the bialgebra setting.
The study of the coboundary case naturally leads to the noncommutative almost 
Poisson Yang-Baxter equation (NAP-YBE), whose skew-symmetric solutions give rise to 
coboundary noncommutative almost Poisson bialgebras. Moreover, 
we explore how solutions that are no longer required to be skew-symmetric yield noncommutative almost Poisson bialgebras.

We begin by reviewing antisymmetric infinitesimal bialgebras from \cite{A1, B2}.

\subsection{Noncommutative almost Poisson bialgebras}

\begin{defi} Let $(A,\circ)$ be an associative algebra. An antisymmetric infinitesimal bialgebra 
structure on $(A,\circ)$ is a linear map 
\( \Delta : A \to A \otimes A \) such that $(A,\Delta)$ is an associative coalgebra and the following conditions hold:
\begin{align}&\label{An1}
\Delta(x \circ y) = (I \otimes L_{\circ}(x)) \Delta(y) + (R_{\circ}(y) \otimes I) \Delta(x),\\&
\label{An2}(L_{\circ}(y) \otimes I-I \otimes R_{\circ}(y)) \Delta(x) + \tau \big((L_{\circ}(x) \otimes I-I\otimes R_{\circ}(x)) \Delta(y) \big) = 0.
\end{align}
\end{defi}

\begin{thm} \label{Cg1}
Let $(A,\circ)$ be an associative algebra and \( r \in A \otimes A \). Define $\Delta:A\longrightarrow A\otimes A$ 
 by 
\begin{equation*}
\Delta(x)=\Delta_{r}(x)=(I\otimes L_{\circ}(x)-R_{\circ}(x)\otimes I)r.
\end{equation*}
Then 
$(A,\circ,\Delta)$ is an antisymmetric infinitesimal bialgebra if and only if the following equations hold:
\begin{align}&\label{Ba1}
(I \otimes I \otimes L_{\circ}(x) - R_{\circ}(x) \otimes I \otimes I)(r_{12}r_{13} + r_{13}r_{23} - r_{23}r_{12}) = 0,\\&
\label{Ba2}(L_{\circ}(x) \otimes I - I \otimes R_{\circ}(x))(I \otimes L_{\circ}(y) - R_{\circ}(y) \otimes I)(r + \tau(r)) = 0.
\end{align}
\end{thm}

Let $(A,\circ)$ be an associative algebra and \( r \in A \otimes A \). The following equation
\begin{equation*}\mathbf{A}(r)=r_{12}\circ r_{13} + r_{13}\circ r_{23}- r_{23}\circ r_{12}=0\end{equation*}
 is called the associative Yang-Baxter equation in $(A,\circ)$ or AYBE in short.

\begin{defi}
A coalgebra with cobracket (CWC) is a triple $(A,\Delta,\delta)$ consisting of a vector space $A$
together with two linear maps $\Delta,\delta\colon A\to A\otimes A$ such that $(A,\Delta)$
is an associative coalgebra and the following compatibility condition holds:
\begin{equation}\label{Pc1}
  (\Delta\otimes I)\delta=(I\otimes\tau)(\delta\otimes I)\Delta+(I\otimes\delta)\Delta .
\end{equation}
If, in addition,
\begin{equation}\label{Pc01}
  \delta=-\tau\delta ,
\end{equation}
then $(A,\Delta,\delta)$ is called a noncommutative almost Poisson coalgebra.
\end{defi}

By Eqs.~\eqref{Pc1} and ~\eqref{Pc01}, we have
\begin{align}\label{Pc11}
( I\otimes \Delta)\delta=(\delta\otimes I)\Delta+(\tau\otimes I)(I\otimes \delta)\Delta.\end{align}

\begin{defi} \label{Ac1} A noncommutative almost Poisson coalgebra
$(A,\Delta,\delta)$ is called coherent if 
it also satisfies
\begin{align}\label{Pc2}(\Delta\otimes I)\delta=
(\tau\otimes I)(I\otimes \tau)(I\otimes \Delta)\delta+(I\otimes \Delta)\delta.
\end{align}
\end{defi}

\begin{defi}\label{Ac2} Let $(A,\circ, [ \ , \ ])$ be a coherent noncommutative almost Poisson algebra.
Suppose that there are comultiplications $\Delta,\delta:A\longrightarrow A\otimes A$ such that
$(A,\Delta,\delta)$ is a coherent noncommutative almost Poisson coalgebra. If in addition, $(A,\circ,\Delta)$ is
an antisymmetric infinitesimal bialgebra and $\Delta,\delta$ satisfy the following compatibility conditions:
\begin{small}
\begin{align}&\label{AB1}
	\delta(x\circ y)=
(I\otimes R_{\circ}(y))\delta(x)+(I\otimes L_{\circ}(x))\delta(y)-( \mathrm{ad}(y)\otimes I)\Delta(x)-( \mathrm{ad}(x)\otimes I)\tau\Delta(y),\\&
\label{AB2}\Delta([x,y])=(I\otimes L_{\circ}(x))\delta(y)-(I\otimes \mathrm{ad}(y))\Delta(x)-(R_{\circ}(x)\otimes I) \delta(y)
-( \mathrm{ad}(y)\otimes I)\Delta(x),\end{align}
\end{small}
for all $x,y\in A$, then $(A,\circ, [ \ , \ ])$ is called
a noncommutative almost Poisson bialgebra.\end{defi}

\begin{defi}
A quadratic noncommutative almost Poisson algebra is a
noncommutative almost Poisson algebra $(A,\circ, [ \ , \ ])$ equipped with a non-degenerate symmetric bilinear
form on $A$ such that the following
invariant conditions hold for all $x, y, z\in A$,
\begin{equation} \label{Cac1}\omega(x\circ y,z)=\omega(x,y\circ z), \ \ \ \omega([x,y],z)=\omega(x,[y,z]).\end{equation}
\end{defi}

\begin{pro}\label{Ps2} Every quadratic noncommutative almost Poisson algebra
$(A,\circ, [ \ , \ ])$ is coherent.
\end{pro}

\begin{proof}
By Eqs.~\eqref{Cac1} and ~\eqref{Aw1}, we have for all $x, y, z,w \in A$,
\begin{align*}
&\omega([x\circ y,z],w)-\omega([y,z\circ x],w)-\omega([x,y\circ z],w)\\
=&\omega(x\circ y,[z, w])+\omega([y, w],z\circ x)-\omega(x,[y\circ z,w])
\\=&\omega(x, y\circ [z, w])+\omega(x,[y,w]\circ z )-\omega(x,[y\circ z,w])
\\=&0,\end{align*}
which implies that Eq.~\eqref{Aw2} holds. 

The proof is completed.
\end{proof}

\begin{thm} \label{Mb3} Let $(A, \circ_1,[ \ , \ ]_1)$ be a coherent noncommutative almost Poisson algebra
equipped with comultiplications $\Delta,\delta:A\longrightarrow
A\otimes A$. Suppose that $\Delta^{*},\delta^{*}:A^{*}\otimes
A^{*}\longrightarrow A^{*}$ induce a coherent noncommutative almost Poisson algebra structure
$(\circ_2,[ \ , \ ]_2)$ on $A^{*}$. Then the
following conditions are equivalent:
\begin{enumerate}
\item\label{Ea1} There is a quadratic noncommutative almost Poisson algebra 
$(A\oplus A^{*},\circ, [ \ , \ ],\omega)$ such that $(A, \circ_1, [ \ , \ ]_1)$ and $(A^{*}, \circ_2, [ \ , \ ]_2)$ are
noncommutative almost Poisson subalgebras, where the bilinear form $\omega$ on $A\oplus A^{*}$ is given by
\begin{equation}\label{C2}\omega(x+a, y+b) =\langle x,b\rangle+\langle a,y\rangle,  \ \ ~\forall~x, y\in A,~a,b\in A^{*}.\end{equation}
 \item\label{Ea2}
$(A, A^{*},-R_{\circ_1}^{*}, -L_{\circ_1}^{*},\mathrm{ad}_{1}^{*},-R_{\circ_2}^{*}, -L_{\circ_2}^{*},\mathrm{ad}_{2}^{*}) $ is a matched pair of coherent 
noncommutative almost Poisson algebras.
	\item\label{Ea3} $(A, \circ_1,[ \ , \ ]_1,\Delta,\delta)$ is a noncommutative almost Poisson bialgebra.
\end{enumerate}
\end{thm}

\begin{proof}  
Note that 
\begin{align*}
\omega([x,a],b)&=\omega(\rho_1(x)a-\rho_2(a)x,b)=-\langle \rho_2(a)x,b\rangle,
\\
\omega([x,a],b)&=\omega(x,[a,b]_2)=-\langle \mathrm{ad_2}^{*}(a)x,b\rangle,~\forall~x\in A,a,b\in A^*,
\end{align*}
which implies that $\rho_2=\mathrm{ad_2}^{*}$. Analogously, $\rho_1=\mathrm{ad_1}^{*}$.
Combining Corollary 2.2.6 \cite{B2}, \eqref{Ea1} $\Longrightarrow$ \eqref{Ea2}. \eqref{Ea2} $\Longrightarrow$ \eqref{Ea1}
can be checked similarly. 
To show that \eqref{Ea2} $\Longleftrightarrow$ \eqref{Ea3}, we only need to check that
 $(\ref{Sc3})\Longleftrightarrow (\ref{AB1}),~(\ref{Sc7})\Longleftrightarrow (\ref{AB1}),
 ~(\ref{Sc8})\Longleftrightarrow (\ref{AB1});$ $(\ref{Sc4})\Longleftrightarrow (\ref{AB2}),~(\ref{Sc5})\Longleftrightarrow (\ref{AB2}),
 ~(\ref{Sc6})\Longleftrightarrow (\ref{AB2})$
under the conditions
 \begin{align*}l_{\circ_1}=-R_{\circ_1}^{*}, \ \ \ r_{\circ_1}=-L_{\circ_1}^{*},\ \ \ \rho_1=\mathrm{ad}_{1}^{*},\ \ \
 l_{\circ_2}=-R_{\circ_2}^{*}, \ \ \ r_{\circ_2}=-L_{\circ_2}^{*},\ \ \ \rho_2=\mathrm{ad}_{2}^{*}.\end{align*}
 In fact, we obtain for all $x,y\in A,a,b\in A^{*}$, 
\begin{align*}
\langle x\circ_1 (\mathrm{ad}_{2}^{*}(a)y),b\rangle
&=-\langle \mathrm{ad}_{2}^{*}(a)y,L_{\circ_1}^{*}(x)b\rangle
=\langle y,[a, L_{\circ_1}^{*}(x)b]\rangle
\\&=\langle \delta(y), a\otimes (L_{\circ_1}^{*}(x)b)\rangle
=-\langle (I\otimes L_{\circ_1}(x))\delta(y),a\otimes b\rangle,\\
\langle (\mathrm{ad}_{2}^{*}(a)x)\circ_1 y,b\rangle
&=-\langle \mathrm{ad}_{2}^{*}(a)x,R_{\circ_1}^{*}(y)b\rangle
=\langle x,[a,R_{\circ_1}^{*}(y)b]\rangle
\\&=\langle \delta(x), a\otimes (R_{\circ_1}^{*}(y)b)\rangle
=-\langle  (I\otimes R_{\circ_1}(y))\delta(x),a\otimes b\rangle,\\
\langle R_{\circ_2}^{*}(\mathrm{ad}_{1}^{*}(x)a)y,b\rangle&=-\langle y, b\circ_2(\mathrm{ad}_{1}^{*}(x)a)\rangle
=-\langle \Delta(y),b\otimes (\mathrm{ad}_{1}^{*}(x)a)\rangle
\\&=\langle (\mathrm{ad}_{1}(x)\otimes I)\tau\Delta(y),a\otimes b\rangle,
\\
\langle L_{\circ_2}^{*}(\mathrm{ad}_{1}^{*}(y)a)x,b\rangle&=-\langle x,(\mathrm{ad}_{1}^{*}(y)a)\circ_2 b\rangle,
=-\langle \Delta(x),(\mathrm{ad}_{1}^{*}(y)a)\otimes b\rangle
\\& =\langle (\mathrm{ad}_{1}(y)\otimes I)\Delta(x),a\otimes b\rangle,\\
\langle \mathrm{ad}_{2}^{*}(a)(x\circ_1 y),b\rangle
&=\langle -x\circ_1 y,[a,b]_2\rangle
=\langle -\delta(x\circ_1 y),a\otimes b\rangle.\end{align*}
Thus, $(\ref{Sc3})\Longleftrightarrow (\ref{AB1})$. The other equivalences can be proved analogously.
The proof is completed.
\end{proof}

\begin{pro}\label{Bpo}
Let $A$ be a finite-dimensional vector space with bilinear products
$p_\pm$ and linear maps $\Upsilon_\pm\colon A\to A\otimes A$.
Define $m,\beta,\Delta,\delta$ by
\[
p_\pm=m\pm\beta,\qquad \Upsilon_\pm=\Delta\pm\delta.
\]
Then $(A,m,\beta,\Delta,\delta)$ is a noncommutative almost Poisson
bialgebra if and only if there are bilinear products $P_\pm$ on
$D=A\oplus A^*$ satisfying
\[
P_\pm|_{A\otimes A}=p_\pm,\qquad
P_\pm|_{A^*\otimes A^*}=\Upsilon_\pm^*.
\]
Both products must be invariant with respect to the canonical
form $\omega$ in Eq.~\eqref{C2}, their difference $P_{+}-P_{-}$ must
be skew-symmetric, and Eqs.~\eqref{Dep1} and~\eqref{Dep2} must hold
with $P_{+},P_{-}$ in place of $p,q$.
\end{pro}

\begin{proof}
Let $(A,m,\beta,\Delta,\delta)$ be a noncommutative
almost Poisson bialgebra. Then,
$(A^*,\Delta^*,\delta^*)$ is a coherent noncommutative almost
Poisson algebra. By Theorem~\ref{Mb3}, there is a quadratic noncommutative
almost Poisson algebra $(D,m_D,\beta_D,\omega)$ whose restrictions
to $A$ and $A^*$ are $(m,\beta)$ and $(\Delta^*,\delta^*)$,
respectively. Put $P_\pm=m_D\pm\beta_D$. Then
$P_\pm|_{A\otimes A}=m\pm\beta=p_\pm,~P_\pm|_{A^*\otimes A^*} =\Delta^*\pm\delta^*=\Upsilon_\pm^*.$
The form $\omega$ is invariant under $P_\pm$ by linearity, and
$P_+-P_-=2\beta_D$ is skew-symmetric. 
Since $(D,m_D,\beta_D)$ is a noncommutative almost Poisson
algebra, Proposition~\ref{Por} gives Eqs.~\eqref{Dep1} and~\eqref{Dep2} with
$p=P_+$, $q=P_-$, $m=m_D$ and $\beta=\beta_D$.

On the other hand, suppose that $P_\pm$ satisfy the stated conditions.
Set $m_D=\tfrac12(P_++P_-),~\beta_D=\tfrac12(P_+-P_-).$
Since $\beta_D$ is skew-symmetric and Eqs.~\eqref{Dep1}
and~\eqref{Dep2} hold, Proposition~\ref{Por} implies that $(D,m_D,\beta_D)$ is a noncommutative
almost Poisson algebra. Invariance under $P_\pm$ gives invariance
under $m_D$ and $\beta_D$, so $(D,m_D,\beta_D,\omega)$ is quadratic.
The restrictions of $P_\pm$ give
$(m_D,\beta_D)|_{A\otimes A}=(m,\beta),~
(m_D,\beta_D)|_{A^*\otimes A^*}=(\Delta^*,\delta^*).$
Thus $A$ and $A^*$ are subalgebras of $(D,m_D,\beta_D)$. Both inherit
coherence from $D$ by Proposition~\ref{Ps2}. By Theorem~\ref{Mb3},
$(A,m,\beta,\Delta,\delta)$ is a noncommutative almost Poisson
bialgebra.
\end{proof}


\subsection{Coboundary noncommutative almost Poisson bialgebras and the noncommutative almost Poisson Yang-Baxter equation}

In this subsection, we consider the coboundary noncommutative almost Poisson
bialgebras. 

\begin{defi} A noncommutative almost Poisson bialgebra $(A, \circ,[ \ , \ ],\Delta_{r},\delta_{r})$ 
is called coboundary if there is some
$r\in A\otimes A$ such that
\begin{align}&\label{CB1}
\Delta_{r}(x)=(I\otimes L_{\circ}(x)-R_{\circ}(x)\otimes I)r,
\\&\label{CB2}\delta_{r}(x)=(\mathrm{ad}(x)\otimes I+I\otimes \mathrm{ad}(x))r.
\end{align}
\end{defi}

\begin{pro} \label{Ac3}
Let $(A, \circ,[ \ , \ ],\Delta_{r},\delta_{r})$ be a coherent noncommutative almost Poisson algebra and
 $\Delta_{r},\delta_r:A\longrightarrow A\otimes A$ be linear maps given by Eqs.~(\ref{CB1})-(\ref{CB2}) respectively. Then
\begin{enumerate}
\item \label{CNPB3} Eq.~(\ref{Pc1}) holds if and only if
\begin{small}
\begin{align}\label{CA1}&(I\otimes L_{\circ}(x)\otimes  I)([r_{12}, r_{23}]-[r_{13},r_{32}]+[r_{12}, r_{13}])
-(R_{\circ}(x)\otimes I\otimes I)([r_{12}, r_{23}]+[r_{13},r_{23}]+[r_{12}, r_{13}])
\\&+(I \otimes I\otimes \mathrm{ad}(x))(r_{12}\circ r_{13}-r_{23}\circ r_{12}-r_{13}\circ r_{32})
+\sum_{i}(I \otimes I\otimes \mathrm{ad}(x\circ b_i))(a_i\otimes(r+\tau(r)))
=0.\nonumber
\end{align}\end{small}
\item \label{CNPB4} Eq.~(\ref{Pc2}) holds if and only if
\begin{small}
\begin{align}\label{CA2}&(I\otimes  I\otimes \mathrm{ad}(x))(r_{12}\circ r_{13}-r_{23}\circ r_{12}-r_{31}\circ r_{23})
+( I\otimes \mathrm{ad}(x)\otimes I)(r_{21}\circ r_{31}-r_{31}\circ r_{23}-r_{23}\circ r_{12})
\\&+(\mathrm{ad}(x) \otimes I\otimes I)(r_{12}\circ r_{13}+r_{13}\circ r_{23}-r_{23}\circ r_{12})
\nonumber\\&+\sum_{i}(I \otimes I\otimes L_{\circ}([x,a_i])(b_i\otimes r)
+(I \otimes I\otimes L_{\circ}([x,b_i])(a_i\otimes r)
\nonumber\\&+( L_{\circ}([x,b_i]\otimes I\otimes I)(\tau\otimes I)(a_i\otimes \tau(r))
-( L_{\circ}([x,a_i]\otimes I\otimes I)(\tau\otimes I)(b_i\otimes r)
=0.\nonumber
\end{align}\end{small}
\item \label{PB1} Eq.~(\ref{AB1}) holds if and only if
\begin{small}
\begin{align}\label{CA3}
(\mathrm{ad}(x)\otimes R_{\circ}(y)-\mathrm{ad}(x)L_{\circ}(y)\otimes I)(r+ \tau(r))=0.\end{align}\end{small}
\item \label{PB2}
	 Eq.~(\ref{AB2}) holds automatically.
\end{enumerate}
\end{pro}

\begin{proof}
Combining Eqs.~\eqref{CB1}-\eqref{CB2}, we have for all $x\in A$, 
\begin{small}
\begin{align*}&(I\otimes \delta_{r})\Delta_{r}(x)+(I\otimes \tau)(\delta_{r}\otimes I)\Delta_{r}(x)-( \Delta_{r}\otimes I)\delta_{r}(x)
\\=&\sum_{i,j}a_i\otimes [x\circ b_i,a_j]\otimes b_j+a_i\otimes a_j\otimes [x\circ b_i, b_j]
-a_i\circ x\otimes [b_i,a_j]\otimes b_j-a_i\circ x\otimes a_j\otimes [b_i,b_j]\\&
+[a_i,a_j]\otimes x\circ b_i\otimes b_j+a_j\otimes x\circ b_i\otimes [a_i,b_j]
-[a_i\circ x,a_j]\otimes b_i\otimes b_j-a_j\otimes  b_i\otimes [a_i\circ x,b_j]
\\&
-a_j\otimes [x,a_i]\circ b_j\otimes b_i+a_j\circ [ x,a_i]\otimes b_j\otimes b_i
-a_j\otimes a_i\circ b_j\otimes [x,b_i]
+a_j\circ a_i\otimes b_j \otimes [x,b_i]
\\=&A(1)+A(2)+A(3),
\end{align*}
\end{small}
where
\begin{small}
\begin{align*}A(1)=&\sum_{i,j}a_j\circ [ x,a_i]\otimes b_j\otimes b_i
-a_i\circ x\otimes [b_i,a_j]\otimes b_j-a_i\circ x\otimes a_j\otimes [b_i,b_j]
-[a_i\circ x,a_j]\otimes b_i\otimes b_j,
\\ 
A(2)=&\sum_{i,j}a_i\otimes [x\circ b_i,a_j]\otimes b_j
+[a_i,a_j]\otimes x\circ b_i\otimes b_j+a_j\otimes x\circ b_i\otimes [a_i,b_j]-a_j\otimes [x,a_i]\circ b_j\otimes b_i,\\
A(3)=&\sum_{i,j}a_i\otimes a_j\otimes [x\circ b_i, b_j]
-a_j\otimes  b_i\otimes [a_i\circ x,b_j]
-a_j\otimes a_i\circ b_j\otimes [x,b_i]
+a_j\circ a_i\otimes b_j \otimes [x,b_i].\end{align*}\end{small}
Using Eqs.~(\ref{Aw1})-(\ref{Aw2}), we have
\begin{small}
\begin{align*}A(1)=&\sum_{i,j}a_j\circ [ x,a_i]\otimes b_j\otimes b_i-(R_{\circ}(x)\otimes I\otimes I)([r_{12}, r_{23}]+[r_{13}, r_{23}])
\\&+\sum_{i,j}[a_j,a_i]\circ x\otimes b_i\otimes b_j-a_i\circ[ x,a_j]\otimes b_i\otimes b_j
\\=&-(R_{\circ}(x)\otimes I\otimes I)([r_{12}, r_{23}]+[r_{13}, r_{23}]+[r_{12}, r_{13}]),\\
A(2)=&\sum_{i,j}a_i\otimes [x,a_j]\circ b_i\otimes b_j+a_i\otimes x\circ[b_i,a_j] \otimes b_j+
(I\otimes L_{\circ}(x)\otimes I)([r_{12},r_{13}]+[r_{32},r_{13}])\\&-a_j\otimes [x,a_i]\circ b_j\otimes b_i
\\=&(I\otimes L_{\circ}(x)\otimes I)([r_{12},r_{13}]+[r_{32},r_{13}]+[r_{12},r_{23}]),\\
A(3)=&\sum_{i,j}a_i\otimes a_j\otimes [x\circ b_i, b_j]-a_j\otimes  b_i\otimes [x,b_j\circ a_i]+a_j\otimes  b_i\otimes [a_i,x\circ b_j ]
\\&+(I\otimes I\otimes \mathrm{ad}(x))(-r_{23}\circ r_{12}+r_{12}\circ r_{13})
\\=&\sum_{i}(I\otimes I\otimes \mathrm{ad}(x\circ b_i))(a_i\otimes (r+\tau(r)))
+(I\otimes I\otimes \mathrm{ad}(x))(r_{12}\circ r_{13}-r_{23}\circ r_{12}-r_{13}\circ r_{32})
.\end{align*}\end{small}
Thus, Eq.~(\ref{Pc1}) holds if and only if Eq.~(\ref{CA1}) holds. The other Items can be checked similarly.\end{proof}

\begin{thm}\label{Bc1}
Let $(A,\circ,[ \ , \ ])$ be a coherent noncommutative almost
Poisson algebra and let $r\in A\otimes A$. Define
$\Delta_r$ and $\delta_r$ by \eqref{CB1} and \eqref{CB2}
respectively. Then $(A,\circ,[ \ , \ ],\Delta_r,\delta_r)$
is a noncommutative almost Poisson bialgebra if and only if
\eqref{Ba1}-\eqref{Ba2}, \eqref{CA1}-\eqref{CA3}, and the
following identity hold for all $x\in A$,
\begin{equation}\label{Csk}
\bigl(\mathrm{ad}(x)\otimes I+I\otimes\mathrm{ad}(x)\bigr)
(r+\tau(r))=0.
\end{equation}
\end{thm}

\begin{proof}
Since
\begin{align*} 
\tau(\mathrm{ad}(x)\otimes I)=(I\otimes \mathrm{ad}(x))\tau,\qquad
\tau(I\otimes \mathrm{ad}(x))=(\mathrm{ad}(x)\otimes I)\tau,
\end{align*}
it follows that
\begin{align*} 
\delta_r(x)+\tau\delta_r(x)
=(\mathrm{ad}(x)\otimes I+I\otimes \mathrm{ad}(x))(r+\tau(r)).
\end{align*}
Thus the skew-cosymmetry condition~\eqref{Pc01} is equivalent
to Eq.~\eqref{Csk}. By Theorem~\ref{Cg1}, $(A,\circ,\Delta_r)$ is an antisymmetric
infinitesimal bialgebra if and only if \eqref{Ba1} and
\eqref{Ba2} hold. By Proposition~\ref{Ac3},
\eqref{Pc1}, \eqref{Pc2}, and \eqref{AB1} are equivalent to
\eqref{CA1}, \eqref{CA2}, and \eqref{CA3}, respectively, and
\eqref{AB2} holds automatically.
Combining Definition~\ref{Ac2}, the conclusion holds.\end{proof}

\begin{defi} \label{Yy}
Let $(A,\circ, [ \ , \ ])$ be a coherent noncommutative almost Poisson algebra and $r\in
A\otimes A$.
We say that $r$ satisfies the noncommutative almost Poisson Yang-Baxter equation
 in $(A,\circ, [ \ , \ ])$ or NAP-YBE in short
 if $r$ satisfies both the associative Yang-Baxter equation $\mathbf{A}(r)=0$ and the equation $\mathbf{S}(r)=0$, where
 \begin{align*}\mathbf{S}(r)=[r_{12},r_{13}]+[r_{13},r_{23}]+[r_{12},r_{23}].\end{align*}
 \end{defi}

\begin{thm} \label{Ac5} Let $(A,\circ, [ \ , \ ])$ be a coherent noncommutative almost Poisson algebra.
Then $(A, \circ, [ \ , \ ],\Delta_{r},\delta_r)$ is a noncommutative almost Poisson bialgebra 
if $r$ is a skew-symmetric solution of the
 NAP-YBE in $(A,\circ, [ \ , \ ])$, 
 where $\Delta_{r},\delta_r$ are defined by Eqs.~\eqref{CB1}-\eqref{CB2} respectively.
\end{thm}
\begin{proof} 
It follows from Theorem \ref{Bc1} and Definition \ref{Yy}.
\end{proof}

For a vector space $A$, the isomorphism $A\otimes A\simeq Hom (A^{*},A)$ identifies an element $r\in A\otimes A$ with a map
$T_{r}:A^{*}\longrightarrow A$. Explicitly, 
\begin{equation} \label{Op1} T_{r}:A^{*}\longrightarrow A,\ \ \  \langle T_{r}(\zeta),\eta\rangle=\langle r,\zeta\otimes\eta\rangle,
\ \ \ \forall~\zeta,\eta\in A^{*}.\end{equation}
It is clear that $T_{r}^{*}=T_{\tau(r)},~T_{r+\tau(r)}^{*}=T_{r+\tau(r)}$. 

 \begin{defi} Let $(A,\circ, [ \ , \ ])$ be a (coherent) noncommutative almost Poisson algebra 
 and $(V,l_{\circ},r_{\circ},\rho)$ be
 its representation.
  An $\mathcal O$-operator $T$ of $(A,\circ, [ \ , \ ])$ associated to $(V,l_{\circ},r_{\circ},\rho)$
   is a linear map $T:V\longrightarrow A$ satisfying
\begin{equation*}T(u)\circ T(v)=T (l_{\circ}(T(u))v+r_{\circ}(T(v))u),\ \ \
[T(u), T(v)]=T (\rho(T(u))v-\rho(T(v))u),~~\forall~u,v\in V.\end{equation*}
\end{defi}

\begin{thm} \label{Yo}
 Let $(A,\circ, [ \ , \ ])$ be a coherent noncommutative almost Poisson algebra. Suppose that $(V,l_{\circ},r_{\circ},\rho)$ is 
  a representation of $(A,\circ, [ \ , \ ])$ and 
  $(V^{*},-r_{\circ}^*,-l_{\circ}^*,\rho^*)$ is the dual representation of $A$.
Let $\hat{A}=A\ltimes V^{*}$ and
 $T:V\longrightarrow A$ be a linear map which identifies an element in $\hat{A}\otimes \hat{A}$ through
 ($\mathrm{Hom}(V,A)\simeq A\otimes V^{*}\subseteq \hat{A}\otimes \hat{A}$).
  Then $r=T-\tau(T)$ is a skew-symmetric solution
of the NAP-YBE in the  coherent noncommutative almost Poisson algebra $\hat{A}$ if and only if $T$ is an $\mathcal O$-operator
of $(A,\circ, [ \ , \ ])$ associated to $(V,l_{\circ},r_{\circ},\rho)$.
\end{thm}

\begin{proof} The proof follows the same argument as in the Lie algebra case \cite{B1}.
\end{proof}

\subsection{Quasi-triangular noncommutative almost Poisson bialgebras }
Having shown in Theorem \ref{Ac5} that skew-symmetric solutions of the NAP-YBE
 yield coboundary noncommutative almost Poisson bialgebras, we now address the more general case of non skew-symmetric solutions.

\begin{defi} \label{In}
 Let $(A,\circ, [ \ , \ ])$ be a coherent noncommutative almost Poisson algebra 
 and $r\in A\otimes A$. Then $r$ is called invariant if 
 \begin{align}&\label{Iv1}
(I\otimes L_{\circ}(x)-R_{\circ}(x)\otimes I)r=0,
\\&\label{Iv2}\big(\mathrm{ad}(x)\otimes I+I\otimes \mathrm{ad}(x)\big)r=0,~\forall~x\in A.
\end{align}
\end{defi} 

\begin{lem} \label{In1}
 Let $(A,\circ, [ \ , \ ])$ be a coherent noncommutative almost Poisson algebra and $r\in A\otimes A$. 
 Then $r$ is invariant if and only if
 \begin{align}&
\label{Iv3}L_{\circ}(x) T_{r}(\zeta)=-T_{r}(R_{\circ}^{*}(x)\zeta),
\\&\label{Iv4}\mathrm{ad}(x) T_{r}(\zeta)=T_{r}(\mathrm{ad}^{*}(x)\zeta),~~\forall~x\in A,\zeta\in A^{*}.
\end{align}
Moreover, Eqs.~(\ref{Iv1})-(\ref{Iv2}) hold if and only if the following equations hold:
\begin{align}&\label{Iv5}L_{\circ}^{*}(T_{\tau(r)}(\eta))\zeta=R_{\circ}^{*}(T_{r}(\zeta))\eta,\\&
\label{Iv6}\mathrm{ad}^{*} (T_{\tau(r)}(\eta))\zeta=-\mathrm{ad}^{*}(T_{r}(\zeta))\eta,~~\forall~x\in A,\zeta\in A^{*}.
\end{align}
\end{lem}
\begin{proof} 
For all $~x\in A,\zeta,\eta\in A^{*}$, we have
\begin{small}
\begin{align*}\langle(I\otimes L_{\circ}(x)-R_{\circ}(x)\otimes I)r,\zeta\otimes \eta\rangle
=&\langle r,R_{\circ}^{*}(x)\zeta\otimes \eta\rangle- \langle r,\zeta\otimes L_{\circ}^{*}(x)\eta\rangle
\\=&\langle T_{r}(R_{\circ}^{*}(x)\zeta), \eta\rangle+\langle L_{\circ}(x)T_{r}(\zeta), \eta\rangle
\\=&-\langle \zeta, T_{\tau(r)}\eta\circ x\rangle-\langle  x, R_{\circ}^{*}(T_{r}(\zeta))\eta\rangle
\\=&\langle L_{\circ}^{*}(T_{\tau(r)}(\eta))\zeta-R_{\circ}^{*}(T_{r}(\zeta))\eta,  x \rangle.\end{align*}
\end{small}
Thus, Eqs.~$(\ref{Iv1})\Longleftrightarrow (\ref{Iv3})\Longleftrightarrow (\ref{Iv5})$. By the same token,
Eqs.~$(\ref{Iv2})\Longleftrightarrow (\ref{Iv4})\Longleftrightarrow (\ref{Iv6})$.

\end{proof}

\begin{pro} \label{Si}
 Let $(A,\circ, [ \ , \ ])$ be a coherent noncommutative almost Poisson algebra and $r\in A\otimes A$. Then the following
 conditions are equivalent for all $x\in A,~\zeta,\eta\in A^{*}$:
  \begin{enumerate}
\item $r+\tau(r)$ is invariant.
\item The following equations hold:
\begin{align}&\label{Iv7}L_{\circ}(x) T_{r+\tau(r)}(\zeta)=-T_{r+\tau(r)}(R_{\circ}^{*}(x)\zeta),\ \
\mathrm{ad}(x) T_{r+\tau(r)}(\zeta)=T_{r+\tau(r)}(\mathrm{ad}^{*}(x)\zeta).\end{align} 
\item The following equations hold:
\begin{align}&\label{Iv8}L_{\circ}^{*}(T_{r+\tau(r)}(\eta))\zeta=R_{\circ}^{*}(T_{r+\tau(r)}(\zeta))\eta, \ \
\mathrm{ad}^{*} (T_{r+\tau(r)}(\eta))\zeta=-\mathrm{ad}^{*}(T_{r+\tau(r)}(\zeta))\eta.\end{align}
\end{enumerate}
 \end{pro}
  
  \begin{proof} This is immediate from Lemma~\ref{In1}.
\end{proof}
  
\begin{thm} \label{Qs} Let $(A,\circ, [ \ , \ ])$ be a coherent noncommutative almost Poisson algebra
 and $r=\sum_{i}a_i\otimes b_i\in A\otimes A$. 
 Assume that
$\Delta_{r},\delta_r$ are given by Eqs.~(\ref{CB1})-(\ref{CB2}).
 If $r$ is a solution of the 
NAP-YBE in $(A,\circ, [ \ , \ ])$ and $r+\tau(r)$ is invariant.
Then $(A,\circ, [ \ , \ ],\Delta_{r},\delta_r)$ is a noncommutative almost Poisson bialgebra.
\end{thm}
\begin{proof}
As $r$ is a solution of the 
NAP-YBE in $(A,\circ, [ \ , \ ])$ and $r+\tau(r)$ is invariant, we conclude that $S(r)=A(r)=0$ and
Eqs.~(\ref{Iv7})-(\ref{Iv8}) hold. By Definition 2.8~\cite{SW},
 $(A,\circ, \Delta_{r})$ is an antisymmetric infinitesimal bialgebra.
We only need to prove that Eqs.~(\ref{CA1})-(\ref{CA3}) hold.
 Note that
\begin{align*}
[r_{12}, r_{23}]-[r_{13},r_{32}]+[r_{12}, r_{13}]
=&\mathbf{S}(r)-[r_{13},r_{23}+r_{32}]
\\=&\mathbf{S}(r)-\sum_i\big(I\otimes I\otimes \mathrm{ad}(b_i)\big)\big(a_i\otimes (\tau(r)+r)\big),
\\r_{12}\circ r_{13}-r_{23}\circ r_{12}-r_{13}\circ r_{32}
=&\mathbf{A}(r)-r_{13}\circ(r_{23}+r_{32})
\\=&\mathbf{A}(r)-\sum_i\big(I\otimes I\otimes L_{\circ}(b_i)\big)\big(a_i\otimes (\tau(r)+r)\big).\end{align*}
Using Eqs.~(\ref{Iv7}),~(\ref{r7}) and (\ref{Op1}), we have for all $\zeta,\eta,\theta\in A^{*}$,
\begin{align*}&
\langle(I\otimes \mathrm{ad}(x\circ b_i)-L_{\circ}(x)\otimes \mathrm{ad}(b_i)-I\otimes \mathrm{ad}(x)L_{\circ} (b_i))\big(r+\tau(r)\big),
\zeta\otimes\eta\rangle
\\=&\langle(I\otimes \mathrm{ad}(b_i)R_{\circ} (x)-L_{\circ}(x)\otimes \mathrm{ad}(b_i))\big(r+\tau(r)\big),
\zeta\otimes\eta\rangle
\\=&\langle r+\tau(r),\zeta\otimes R_{\circ} ^{*}(x)\mathrm{ad}^{*}(b_i)
-L_{\circ}^{*}(x)\zeta\otimes \mathrm{ad}^{*} (b_i),\eta\rangle
\\=&\langle \mathrm{ad}(b_i)R_{\circ} (x)T_{r+\tau(r)}(\zeta)+\mathrm{ad} (b_i)T_{r+\tau(r)}(L_{\circ}^{*}(x)\zeta),\eta \rangle
\\=&\langle \mathrm{ad}(b_i)R_{\circ} (x)T_{r+\tau(r)}(\zeta)-\mathrm{ad}(b_i)R_{\circ} (x)T_{r+\tau(r)}(\zeta),\eta \rangle
\\=&0.\end{align*}
Since $\mathbf{A}(r)=\mathbf{S}(r)=0$, it follows that
\begin{align*}&(I\otimes L_{\circ}(x)\otimes  I)([r_{12}, r_{23}]-[r_{13},r_{32}]+[r_{12}, r_{13}])
-(R_{\circ}(x)\otimes I\otimes I)([r_{12}, r_{23}]+[r_{13},r_{23}]+[r_{12}, r_{13}])
\\&+(I \otimes I\otimes \mathrm{ad}(x))(r_{12}\circ r_{13}-r_{23}\circ r_{12}-r_{13}\circ r_{32})
+\sum_{i}(I \otimes I\otimes \mathrm{ad}(x\circ b_i))(a_i\otimes(r+\tau(r)))
\\= &\sum_i \big(I \otimes I\otimes \mathrm{ad}(x\circ b_i)-I\otimes L_{\circ}(x)\otimes \mathrm{ad}(b_i)
-I\otimes I\otimes \mathrm{ad}(x)L_{\circ}(b_i)\big)\big(a_i\otimes (\tau(r)+r)\big)
\\=&0,
\end{align*}
that is, Eq.~(\ref{CA1}) holds. The same argument shows that Eqs.~(\ref{CA2})-(\ref{CA3}) hold.

The proof is completed.
\end{proof}
\begin{pro} \label{Qsc} Let $(A,\circ)$ be an associative algebra
 and $r=\sum_{i}a_i\otimes b_i\in A\otimes A$. 
 If $r$ is a solution of the AYBE in $(A,\circ)$ and $r+\tau(r)$ is invariant in $A$. Then
\begin{align*}r_{12}\circ r_{23}-r_{23}\circ r_{13}-r_{13}\circ r_{12}=0.\end{align*}

\begin{proof} 
The proof is analogous to that of Theorem~\ref{Qs}.
\end{proof}

\end{pro}
\begin{defi} \label{Qt1}
 Let $(A,\circ, [ \ , \ ])$ be a coherent noncommutative almost Poisson algebra
 and $r\in A\otimes A$. If $r$ is a solution of the NAP-YBE in $(A,\circ, [ \ , \ ])$
 and $r+\tau(r)$ is invariant, then the noncommutative almost Poisson 
  bialgebra $(A, \circ, [ \ , \ ],\Delta_{r},\delta_{r})$ induced by $r$
   is called a quasi-triangular noncommutative almost Poisson
 bialgebra. In particular, $(A,\circ, [ \ , \ ],\Delta_{r},\delta_{r})$
is called a triangular noncommutative almost Poisson bialgebra if $r$ is skew-symmetric, 
where $\Delta_{r}$ and $\delta_{r}$ 
are given by Eqs.~(\ref{CB1})-(\ref{CB2}) respectively.
\end{defi}

\begin{pro} \label{Da1}
Let $(A,\circ, [ \ , \ ],\Delta_{r},\delta_{ r})$ be a noncommutative almost Poisson bialgebra and $r\in A\otimes A$,
where the comultiplications
$\Delta_{r},\delta_{ r}$ are given by Eqs.~(\ref{CB1})-(\ref{CB2}).
 Then the noncommutative almost Poisson algebra structure $(\circ_r,[ \ , \ ]_r)$ on $A^{*}$ is
given by
\begin{align}&\label{CE1}\zeta\circ_{r}\eta=L_{\circ}^{*}(T_{\tau(r)}(\eta))\zeta-R_{\circ}^{*}(T_{r}(\zeta))\eta,
\\&\label{CE2}[ \zeta , \eta ]_{r}=\mathrm{ad}^{*}(T_{r}(\zeta))\eta+\mathrm{ad}^{*}(T_{\tau(r)}(\eta))\zeta,
\end{align}

\end{pro}
\begin{proof} 
By Lemma 2.10~\cite{SW}, Eq.~(\ref{CE1}) holds. For all $\zeta,\eta\in A^{*}$ and $x\in A$,
\begin{align*}\langle [ \zeta , \eta ]_{r},x\rangle
&=\langle \zeta\otimes\eta,\delta_{r}(x)\rangle
=\langle \zeta\otimes\eta,(\mathrm{ad}(x)\otimes I+I\otimes \mathrm{ad}(x))r
\rangle
\\&=-\langle \mathrm{ad}^{*}(x)\zeta\otimes\eta, r\rangle-\langle \zeta\otimes \mathrm{ad}^{*}(x)\eta,r\rangle
\\&=\langle [x, T_{\tau(r)}(\eta)],\zeta\rangle+\langle [x,T_{r}(\zeta)],\eta\rangle
\\&=\langle \mathrm{ad}^{*}(T_{\tau(r)}(\eta))\zeta+\mathrm{ad}^{*}(T_{r}(\zeta))\eta,x\rangle.
\end{align*}
It yields that Eq.~(\ref{CE2}) holds. 
\end{proof}

\begin{thm}\label{QB0} Let $(A,\circ, [ \ , \ ])$ be a coherent noncommutative almost Poisson algebra and
$r\in A\otimes A$. Suppose that $r+\tau(r)$ is invariant. Then the following conditions are equivalent:
 \begin{enumerate}
\item $r$ is a solution of the NAP-YBE in $(A,\circ, [ \ , \ ])$ 
 such that $(A,\circ, [ \ , \ ],\Delta_{r},\delta_{r})$
with $\Delta_{r},\delta_{r}$ given by Eqs.~(\ref{CB1})-(\ref{CB2}) is a quasi-triangular noncommutative almost Poisson bialgebra.
 \item $(A^{*},\circ_r, [ \ , \ ]_r)$ is a coherent noncommutative almost Poisson algebra and the linear maps
$T_{r},-T_{\tau(r)}$ are both noncommutative almost algebra
 homomorphisms from $(A^{*},\circ_r, [ \ , \ ]_r)$ to $(A,\circ, [ \ , \ ])$.
 \end{enumerate}
\end{thm}

\begin{proof} 
By Eq.~(\ref{Op1}), for all $\zeta,\eta,\theta\in A^{*}$, we have
\begin{align*}\langle\theta\otimes \zeta\otimes \eta,[r_{12}, r_{13}]\rangle
&=\sum_{i,j}\langle \theta\otimes \zeta\otimes \eta,[a_i, a_j]\otimes b_i\otimes b_j\rangle
\\&=\sum_{i,j}\langle \theta,[a_i,a_j]\rangle\langle \zeta,b_i\rangle \langle \eta,b_j\rangle
=\langle [T_{\tau(r)}(\zeta), T_{\tau(r)}(\eta)],\theta \rangle\\
&=-\langle T_{r}(\mathrm{ad}^{*}(T_{\tau(r)}(\zeta))\theta, \eta \rangle,
\\
\langle \theta\otimes \zeta\otimes \eta,[r_{13}, r_{23}]\rangle
&=\sum_{i,j}\langle \theta\otimes \zeta\otimes \eta,a_i \otimes a_j\otimes [b_i,b_j]\rangle
\\&=\sum_{i,j}\langle \zeta,a_j\rangle \langle \theta,a_i\rangle\langle \eta,[b_i,b_j]\rangle
=\langle \eta,[T_{r}(\theta) , T_{r}(\zeta)]\rangle
\\&=\langle \mathrm{ad}^{*}(T_{r}(\zeta))\eta, T_{r}(\theta)\rangle
=\langle T_{\tau(r)}(\mathrm{ad}^{*}(T_{r}(\zeta))\eta), \theta\rangle,\\
\langle \theta\otimes \zeta\otimes \eta,[r_{12}, r_{23}]\rangle
 &=\sum_{i,j}\langle \theta\otimes \zeta\otimes \eta,a_i \otimes [b_i, a_j]\otimes b_j\rangle
 \\& =\sum_{i,j}\langle \theta,a_i\rangle\langle \eta,b_j\rangle \langle \zeta,[b_i, a_j]\rangle
 =\langle \zeta,[T_{r}(\theta), T_{\tau(r)}(\eta)]\rangle
  \\&=-\langle T_{r}(\mathrm{ad}^{*}(T_{r}(\theta))\zeta),\eta\rangle
 =\langle T_{\tau(r)}(\mathrm{ad}^{*}(T_{\tau(r)}(\eta))\zeta),\theta\rangle.\end{align*}
 Thus, $\mathbf{S}(r)=[r_{12}, r_{23}]+[r_{13},r_{23}]+[r_{12}, r_{13}]=0$ is equivalent to 
 \begin{align*}&[T_{\tau(r)}(\zeta), T_{\tau(r)}(\eta)]+T_{\tau(r)}(\mathrm{ad}^{*}(T_{r}(\zeta))\eta)
 +T_{\tau(r)}(\mathrm{ad}^{*}(T_{\tau(r)}(\eta))\zeta)=0,
 \\&[T_{r}(\theta), T_{r}(\zeta)]-T_{r}(\mathrm{ad}^{*}(T_{\tau(r)}(\zeta))\theta-T_{r}(\mathrm{ad}^{*}(T_{r}(\theta))\zeta
 =0.\end{align*}
  Together with Theorem 2.11 \cite{SW}, we complete the proof.

\end{proof}

By Theorem \ref{QB0}, we have the following conclusion.

\begin{cor} Let $(A,\circ, [ \ , \ ])$ be a coherent noncommutative almost Poisson algebra and
$r\in A\otimes A$ be skew-symmetric. Then the following conditions are equivalent:
\begin{enumerate}
		\item $r$ is a solution of the NAP-YBE in $(A,\circ, [ \ , \ ])$.
 \item $T_r$
is an $\mathcal O$-operator of the noncommutative almost Poisson algebra $(A,\circ, [ \ , \ ])$ associated to
 $(A^{*}, -R_{\circ}^{*}, -L_{\circ}^{*},\mathrm{ad}^{*})$.
\end{enumerate}
\end{cor}

\begin{ex} \label{Yea1}
Let $A=\mathbb K\varepsilon_1\oplus\mathbb K\varepsilon_2\oplus\mathbb K\varepsilon_3\oplus\mathbb K\varepsilon_4$.
 Define a multiplication $\circ$ and a skew-symmetric
bracket $[ \ , \ ]$ by
 \begin{align*}
\varepsilon_1\circ \varepsilon_2=\varepsilon_4,\qquad [\varepsilon_1,\varepsilon_3]=\varepsilon_3,\qquad [\varepsilon_2,\varepsilon_3]=\varepsilon_4.
\end{align*}
All unlisted products and brackets are zero, except for the
brackets determined by skew-symmetry. Then $(A,\circ,[ \ , \ ])$ is a coherent noncommutative almost Poisson algebra, and the bracket
on $A$ fails the Jacobi identity. Then
 \begin{align*}
r_k=\varepsilon_1\otimes \varepsilon_4-\varepsilon_4\otimes \varepsilon_1+k\varepsilon_4\otimes \varepsilon_4,~k\in\mathbb K
\end{align*}
 is a solution of the NAP-YBE and $r_k+\tau(r_k)$ is
invariant. In particular, $r_0$ is skew-symmetric, whereas $r_1$
has nonzero invariant symmetric part $\varepsilon_4\otimes \varepsilon_4$.

All $r_k$ induce the same noncommutative almost Poisson bialgebra
$(A,\circ,[ \ , \ ],\Delta,\delta)$, with the coproduct given by ~(only non-zero coproducts are listed):
 \begin{align*}
\Delta(\varepsilon_2)=-\varepsilon_4\otimes \varepsilon_4,\qquad
\delta(\varepsilon_3)=\varepsilon_4\otimes \varepsilon_3-\varepsilon_3\otimes \varepsilon_4.
\end{align*}
\end{ex}

\section{Infinite-dimensional Lie bialgebras from noncommutative almost Poisson bialgebras}\label{sec:awb-affinization}
In this section, we first use $\mathrm{AWB}^{!}$-algebras and their coalgebra
counterparts to construct Lie brackets and completed Lie
cobrackets on tensor products. Moreover, completed Lie bialgebras are obtained through tensor
products of noncommutative almost Poisson bialgebras and quadratic $\mathbb{Z}$-graded symmetric $\mathrm{AWB}^{!}$-algebras.
 Polarization then
decomposes the resulting completed Lie bialgebra into two
compatible structures.
Finally, we lift the NAP-YBE solutions with invariant symmetric part to completed
solutions of the CYBE with $\mathrm{ad}$-invariant symmetric part.

  \subsection{Lie algebras via tensor product of AWBs and \(\mathrm{AWB}^{!}\)-algebras}

  \begin{defi}
An \(\text{AWB}^!\)-algebra is a vector space $B$ equipped with two binary operations 
  $\cdot, \ast : B \otimes B \longrightarrow B$ such that the following identities hold for all $u,v,w\in B$:
\begin{align}
(u\cdot v)\cdot w&=u\cdot(v\cdot w),\label{G1}\\
(u\cdot v)\ast w&=u\cdot(v\ast w),\label{G2}\\
(u\ast v)\cdot w&=(u\cdot w)\ast v,\label{G3}\\
u\ast (v\cdot w)&=0,\label{G4}\\
(u\ast v)\ast w&=u\ast (v\ast w)=0.\label{G5}
\end{align}
\end{defi}

\begin{rmk}
With the signed pairing of~\cite[Appendix~B, Proposition~B.3]{LodayDialgebras},
the mixed relation \eqref{G3} reads equivalently as
$(u\cdot v)\ast w-(u\ast w)\cdot v=0$.
This corrects the sign in the second mixed relation of~\cite[Section~5.1]{CP}.
\end{rmk}

\begin{ex} Let $B=\hbox{Span}\{x,y,z,w\}$ with the following nonzero
products,
\begin{equation*}
x\cdot x=y,\qquad x\cdot z=z\cdot x=w,\qquad
x\ast x=z,\qquad y\ast x=w.
\end{equation*}
 Then $(B,\cdot,\ast)$ is an \(\text{AWB}^!\)-algebra.
\end{ex}

  \begin{pro} \label{LNP1} Let $(A, \circ, [ \ , \ ])$ be an AWB and $(B, \cdot,\ast)$ be an \(\text{AWB}^!\)-algebra.
Define a binary operation $\{ \ , \ \}$ on $A\otimes B$ by
\begin{equation}\label{Af01}
\{a\otimes u,b\otimes v\}
=a\circ b\otimes(u\cdot v)-b\circ a\otimes(v\cdot u)+[a,b]\otimes u\ast v-[b,a]\otimes v\ast u
\end{equation}
for any $a,b\in A$ and $u,v\in B$. Then
$(A\otimes B, \{ \ , \ \})$ is a Lie algebra, which is called the Lie algebra induced 
from $(A, \circ, [ \ , \ ])$ by $(B, \cdot,\ast)$. 
\end{pro}

\begin{proof}
It is obvious that $\{ \ , \ \}$ is skew-symmetric. It remains to verify the Jacobi identity
 \begin{align*}
J(a\otimes u,b\otimes v,c\otimes w)=\{a\otimes u,\{b\otimes v,c\otimes w\}\}
-\{\{a\otimes u,b\otimes v\},c\otimes w\}
-\{b\otimes v,\{a\otimes u,c\otimes w\}\}
=0.
\end{align*}
By Eq.~\eqref{Af01},
\begin{align*}
J(a\otimes u,b\otimes v,c\otimes w)=J_0+J_1+J_2.
\end{align*}
where 
\begin{align*}
J_0=&\big((a\circ b) \circ c\big)\otimes\alpha(u,v,w)-\big((a\circ c)\circ b\big)\otimes\alpha(u,w,v)
-\big((b\circ a)\circ c\big)\otimes\alpha(v,u,w)\\&+\big((b\circ c)\circ a\big)\otimes\alpha(v,w,u)
+\big((c\circ a)\circ b\big)\otimes\alpha(w,u,v)-\big((c\circ b)\circ a\big)\otimes\alpha(w,v,u),
\end{align*}
where $\alpha(u,v,w)
=u\cdot (v\cdot w)-(u\cdot  v)\cdot w,$
\begin{align*}
J_1=&
 [a,b\circ c]\otimes\bigl(u\ast(v\cdot w)\bigr)-[a,c\circ b]\otimes\bigl(u\ast(w\cdot  v)\bigr)
-[b,a\circ c]\otimes\bigl(v\ast(u\cdot  w)\bigr)
\\&+[b,c\circ a]\otimes\bigl(v\ast(w\cdot u)\bigr)+[c,a\circ b]\otimes\bigl(w\ast(u\cdot  v)\bigr)
-[c,b\circ a]\otimes\bigl(w\ast(v\cdot  u)\bigr)
\\&+a\circ [b,c]\otimes
 \bigl(u\cdot (v\ast w)-(u\cdot  v)\ast w\bigr)+a\circ [c,b]\otimes
 \bigl((u\cdot w)\ast v-u\cdot (w\ast v)\bigr)\\&+b\circ [a,c]\otimes
 \bigl((v\cdot u)\ast w-v\cdot (u\ast w)\bigr)+b\circ [c,a]\otimes
 \bigl(v\cdot (w\ast u)-(v\cdot  w)\ast u\bigr)\\
&+c\circ [a,b]\otimes
 \bigl(w\cdot (u\ast v)-(w\cdot  u)\ast v\bigr)+c\circ [b,a]\otimes
 \bigl((w\cdot  v)\ast u-w\cdot (v\ast u)\bigr)\\
&+[a,b]\circ c\otimes
 \bigl((u\cdot  w)\ast v-(u\ast v)\cdot w\bigr)+[a,c]\circ b\otimes
 \bigl((u\ast w)\cdot  v-(u\cdot  v)\ast w\bigr)\\&+[b,a]\circ c\otimes
 \bigl((v\ast u)\cdot  w-(v\cdot  w)\ast u\bigr)+[b,c]\circ a\otimes\bigl((v\cdot  u)\ast w-(v\ast w)\cdot  u\bigr)
\\&+[c,a]\circ b\otimes \bigl((w\cdot  v)\ast u-(w\ast u)\cdot  v\bigr)
+[c,b]\circ a\otimes\bigl((w\ast v)\cdot  u-(w\cdot  u)\ast v\bigr),
\\
J_2=&
 [a,[b,c]]\otimes\bigl(u\ast (v\ast w)\bigr)-[a,[c,b]]\otimes\bigl(u\ast (w\ast v)\bigr)-[b,[a,c]]\otimes\bigl(v\ast (u\ast w)\bigr)\\
&+[b,[c,a]]\otimes\bigl(v\ast (w\ast u)\bigr)
+[c,[a,b]]\otimes\bigl(w\ast (u\ast v)\bigr)
-[c,[b,a]]\otimes\bigl(w\ast (v\ast u)\bigr)\\
&-[[a,b],c]\otimes\bigl((u\ast v)\ast w\bigr)
+[[a,c],b]\otimes\bigl((u\ast w)\ast v\bigr)
+[[b,a],c]\otimes\bigl((v\ast u)\ast w\bigr)\\
&-[[b,c],a]\otimes\bigl((v\ast w)\ast u\bigr)
-[[c,a],b]\otimes\bigl((w\ast u)\ast v\bigr)
+[[c,b],a]\otimes\bigl((w\ast v)\ast u\bigr).
\end{align*}
Since  $\alpha(u,v,w)=0$, it follows that $J_0=0$. Using Eqs.~(\ref{G2})-(\ref{G4}), we know that
 $J_1=0$. By Eq.~(\ref{G5}), $J_2=0$.
 Thus, $(A\otimes B, \{ \ , \ \})$ is a Lie algebra.
\end{proof}
  
  \begin{defi}
A symmetric \(\text{AWB}^!\)-algebra is a vector space $B$ equipped with two bilinear binary operations 
  $\cdot, \ast : B \otimes B \longrightarrow B$ such that the following identities hold for all $u,v,w\in B$:
  \begin{align}\label{Cw1}&
(u\cdot v)\cdot w=u\cdot(v\cdot w),\\&  \label{Cw2}
(u\ast v)\ast w=u\ast(v\ast w)=0,\\& \label{Cw3}
u\cdot (v\ast w)=(u\cdot v)\ast w+v\ast(u\cdot w),\\&  
\label{Cw4}(u\ast v)\cdot w=(u\cdot w)\ast v+u\ast(v\cdot w),
\\&  \label{Cw5}u\ast v=v\ast u.
\end{align}
\end{defi} 
  
  \begin{rmk}``Symmetric'' refers to the operation \(*\).
If \((B,\cdot,\star)\) is an \(\mathrm{AWB}^{!}\)-algebra, then
the operation \(u*v=u\star v+v\star u\) makes \((B,\cdot,*)\)
a symmetric \(\mathrm{AWB}^{!}\)-algebra.
In this class, \(u*(v\cdot w)\) may be nonzero.
  \end{rmk}

\begin{pro}\label{LNP2}
Let $(A, \circ, [ \ , \ ])$ be a non-commutative almost Poisson algebra and
 $(B, \cdot,\ast)$ be a symmetric \(\text{AWB}^!\)-algebra .
Define a binary operation $\{ \ , \ \}$ on $A\otimes B$ by
\begin{equation}\label{Af1}
\{a\otimes u,b\otimes v\}
=a\circ b\otimes(u\cdot v)-b\circ a\otimes(v\cdot u)+[a,b]\otimes (u\ast v)
\end{equation}
for any $a,b\in A$ and $u,v\in B$. Then
$(A\otimes B, \{ \ , \ \})$ is a Lie algebra, which is called the Lie algebra induced 
from $(A, \circ, [ \ , \ ])$ by $(B, \cdot,\ast)$. 
\end{pro}

 \begin{proof} Denote $u\ast v=q(u,v)$. Here we adopt the same notations as in Proposition ~\ref{LNP1}.
 It follows from Eq.~\eqref{Cw1} that $J_0=0$, and from Eq.~\eqref{Cw2} that $J_2=0$.
Using Eq.~\eqref{Aw1},
the mixed part is $J_1=\sum_{i=1}^6M_i\otimes K_i$, where
\begin{align*}
M_1&=[a,b]\circ c,&
K_1&=q(u,v\cdot w)-q(u,v)\cdot w+q(v,u\cdot w),\\
M_2&=c\circ [a,b],&
K_2&=-q(u,w\cdot v)+w\cdot q(u,v)-q(v,w\cdot u),\\
M_3&=[a,c]\circ b,&
K_3&=-q(u,w\cdot v)-q(u\cdot v,w)+q(u,w)\cdot v,\\
M_4&=b\circ [a,c],&
K_4&=q(u,v\cdot w)+q(v\cdot u,w)-v\cdot q(u,w),\\
M_5&=a\circ [b,c],&
K_5&=u\cdot q(v,w)-q(u\cdot v,w)-q(v,u\cdot w),\\
M_6&=[b,c]\circ a,&
K_6&=-q(v,w)\cdot u+q(v\cdot u,w)+q(v,w\cdot u).
\end{align*}
By Eqs.~\eqref{Cw3}-~\eqref{Cw5}, $K_i=0~(i=1,2\cdot\cdot\cdot,6)$.

 This completes the proof.
 \end{proof}

\subsection{Lie coalgebras induced from CWC and completed \(\text{AWB}^!\)-coalgebras}
In this subsection, we develop the coalgebraic analogue of Proposition~\ref{LNP1} and Proposition~\ref{LNP2}.
 We first recall the completed tensor product of graded vector spaces, following~\cite{Hbg}.
 
Let \(U=\bigoplus_{i\in\mathbb Z}U_i\) and
\(V=\bigoplus_{j\in\mathbb Z}V_j\) be \(\mathbb Z\)-graded vector
spaces. Their completed tensor product is the vector space
\[U\hat{\otimes}V=\prod_{(i,j)\in\mathbb Z^2}(U_i\otimes V_j).\]
An element of \(U\hat{\otimes}V\) is a family
\(X=(X_{ij})_{(i,j)\in\mathbb Z^2}\) with \(X_{ij}\in U_i\otimes V_j\).
The ordinary tensor product \(U\otimes V\) identifies with the
subspace of finitely supported families. In particular, the two
tensor products coincide when \(U\) and \(V\) are finite-dimensional. 
In general, an element of $U\hat{\otimes}V$ is an infinite formal sum $\sum_{i,j\in\mathbb{Z}} X_{ij}$ 
 with $X_{ij}\in U_{i}\otimes V_{j}$. Consequently, each $X_{ij}$ can be expressed as
  $\sum_{\alpha} u_{i,\alpha}\otimes v_{j,\alpha}$, where $u_{i,\alpha}\otimes v_{j,\alpha}\in U_{i}\otimes V_{j}$ 
  are pure tensors and the index set for $\alpha$ is finite. With these notations, For degree-preserving linear maps \(\phi:U\to U'\) and
\(\psi:V\to V'\), write \(\phi_i:U_i\to U'_i\) and
\(\psi_j:V_j\to V'_j\) for their restrictions.
Define
\[\phi\hat{\otimes}\psi:U\hat{\otimes}V\longrightarrow U'\hat{\otimes}V',
\qquad
(X_{ij})_{i,j\in\mathbb Z}\longmapsto
\bigl((\phi_i\otimes\psi_j)(X_{ij})\bigr)_{i,j\in\mathbb Z}.\]
The flip operator $\tau$ can be extended to a completed operator
$\hat{\tau}: V \hat{\otimes} V \rightarrow V \hat{\otimes}V$ given by
$\sum_{i,j,\alpha}u_{i, \alpha}\otimes v_{j, \alpha}\mapsto
\sum_{i,j,\alpha}v_{j, \alpha}\otimes u_{i, \alpha}$.

\begin{defi} \cite{Hbg}
    A completed Lie coalgebra is a pair $(L, \pi)$ where $L = \oplus_{i \in \mathbb{Z}} L_i$ is a $\mathbb{Z}$-graded 
    vector space with all $L_i$ finite-dimensional and $\pi: L \to L \hat{\otimes} L$ is a linear map such that
    \begin{align}& \label{La1}
        \pi(a) + \hat{\tau}\pi(a) = 0,  \\&
        \label{La2}(I \hat{\otimes} \pi)\pi(a) - (\hat{\tau} \hat{\otimes} I)(I \hat{\otimes} \pi)\pi(a) 
        - (\pi \hat{\otimes} I)\pi(a)=0, \;\; \forall a \in L. 
    \end{align}
    When $L$ is finite dimensional, $(L, \pi)$ is just a Lie coalgebra.
\end{defi}

 \begin{defi}  
 An \(\text{AWB}^!\)-coalgebra is a triple $(B,\mu,\eta)$ consisting of a vector space
 $B$ and comultiplications $\mu,\eta:B\to B\otimes B$ that satisfy the following conditions:
\begin{align}\label{Lac1}
(I\otimes\mu)\mu&=(\mu\otimes I)\mu,\\
\label{Lac2}(\mu\otimes I)\eta&=(I\otimes\eta)\mu=(I\otimes \tau)(\eta\otimes I)\mu,
\\
\label{Lac3}(I\otimes\mu)\eta&=0,\\
\label{Lac4}(\eta\otimes I)\eta&=0=(I\otimes\eta)\eta.
\end{align}
\end{defi}

\begin{pro} \label{LNP3} Let $(A, \Delta,\delta)$ be a CWC and
$(B = \oplus_{i \in \mathbb{Z}} B_i,\mu,\eta)$ a completed \(\text{AWB}^!\)-coalgebra.
 Define a linear map $\pi: A\otimes B\rightarrow(A\otimes B)\hat{\otimes}(A\otimes B)$ by
\begin{small}\begin{align}\label{PL01}
\pi(a\otimes x)=&\Delta(a)\bullet \mu(x)-\tau\Delta(a)\bullet \hat{\tau}\mu(x)+\delta(a)\bullet\eta(x) -\tau\delta(a)\bullet\hat{\tau}\eta(x)
  \\=&\sum_{(a)}\sum_{i,j,\alpha}(a_{1}\otimes x_{1,i,\alpha}) 
\otimes(a_{2}\otimes x_{2,j,\alpha})-(a_{2}\otimes x_{2,j,\alpha}) 
\otimes(a_{1}\otimes x_{1,i,\alpha})\nonumber\\&+(a_{[1]}\otimes x_{[1],i,\alpha}) 
\otimes(a_{[2]}\otimes x_{[2],j,\alpha})-(a_{[2]}\otimes x_{[2],j,\alpha}) 
\otimes(a_{[1]}\otimes x_{[1],i,\alpha}),\nonumber  
\end{align}\end{small}
for any $a,b\in A$ and $x,y\in B$, where
 $\Delta(a)=\sum_{(a)}a_{1}\otimes a_{2},~\delta(a)=\sum_{(a)}a_{[1]}\otimes a_{[2]}$,
$\mu(x)=\sum_{i,j,\alpha}x_{1,i,\alpha}\otimes x_{2,j,\alpha}$ and $\eta(x)=\sum_{i,j,\alpha}x_{[1],i,\alpha}\otimes x_{[2],j,\alpha}$.
 Then $(A\otimes B, \pi)$ is a Lie coalgebra, which is called the completed 
 Lie coalgebra induced from $(A,\Delta,\delta)$ by $(B, \mu,\eta)$. 
 
\end{pro}

\begin{proof} It is clear that $\hat{\tau}\pi=-\pi$. We only need to check that
\begin{align*}
\mathcal {J_\pi}
= (I \hat{\otimes} \pi)\pi-(\tau\otimes I)(I \hat{\otimes} \pi)\pi-(\pi \hat{\otimes} I)\pi=0.
\end{align*} 
For any comultiplications $\delta_1,\delta_2:C\longrightarrow C\otimes C$, without using any coalgebra identities yet,
we obtain the following equations~($i,j=1,2$):
\begin{align*} 
 &(I \otimes \delta_{i})\tau\delta_{j}=(\tau\otimes I)(I\otimes \tau)(\delta_{i} \otimes I)\delta_{j},\\&
 (\delta_{i} \otimes I)\tau\delta_{j}=(I\otimes \tau)(\tau\otimes I)(I \otimes \delta_{i})\delta_{j}.
    \end{align*}
Using $(I\otimes \Delta)\Delta=(\Delta\otimes I )\Delta$, we have
\begin{align*} E_1(a)&=(I\otimes \Delta)\Delta(a)-(\Delta\otimes I )\Delta(a)=0,
\\E_2(a)&=(I\otimes \tau)(I\otimes \Delta)\Delta(a)-(\tau\otimes I)(I\otimes \Delta)\tau\Delta(a)=0,
\\E_3(a)&=(I\otimes \Delta)\tau\Delta(a)-(\tau\otimes I)(I\otimes \tau)(I\otimes \Delta)\Delta(a)=0,
\\E_4(a)&=(I\otimes \tau)(I\otimes \Delta)\tau\Delta(a)-(\tau\otimes I)(\Delta\otimes I)\tau\Delta(a)=0,
\\E_5(a)&=(\tau\otimes I)(I\otimes \Delta)\Delta(a)-(\tau\otimes I)(\Delta\otimes I)\Delta(a)=0,
\\E_6(a)&=(\tau\otimes I)(I\otimes \tau)(I\otimes \Delta)\tau\Delta(a)-(\Delta\otimes I)\tau\Delta(a)=0.\end{align*}
By Eq.~\eqref{Pc1} and its permutations, we get
 \begin{align*}  
  F_1(a)&=(I\otimes \delta)\Delta(a)+(\tau\otimes I)(I\otimes \delta)\tau\Delta(a)-(\Delta\otimes I)\delta(a)=0,
\\F_2(a)&=(I\otimes \tau)(I\otimes \delta)\Delta(a)-(\tau\otimes I)(I\otimes \Delta)\tau\delta(a)+(\delta\otimes I)\Delta(a)=0,
\\F_3(a)&=(I\otimes \delta)\tau\Delta(a)+(\tau\otimes I)(I\otimes \delta)\Delta(a)-(\tau\otimes I)(\Delta\otimes I)\delta(a)=0,
\\F_4(a)&=(I\otimes \tau)(I\otimes \delta)\tau\Delta(a)-(\tau\otimes I)(I\otimes \tau)(I\otimes \Delta)\tau\delta(a)+(\delta\otimes I)\tau\Delta(a)=0,
\\F_5(a)&=(I\otimes \Delta)\tau\delta(a)-(\tau\otimes I)(I\otimes \tau)(I\otimes \delta)\Delta(a)-(\tau\otimes I)(\delta\otimes I)\Delta(a)=0,
\\F_6(a)&=(I\otimes \tau)(I\otimes \Delta)\tau\delta(a)-(\tau\otimes I)(I\otimes \tau)(I\otimes \delta)\tau\Delta(a)-(\tau\otimes I)
(\delta\otimes I)\tau\Delta(a)=0.
\end{align*}  
By Eq.~\eqref{Lac2}, we have
\begin{align*} 
 &(I \hat{\otimes} \eta)\mu=(\hat{\tau}\hat{\otimes} I) (I \hat{\otimes} \eta)\hat{\tau}\mu= (\mu \hat{\otimes} I)\eta,\\&
 (I\hat{\otimes} \hat{\tau})(I \hat{\otimes} \eta)\mu
 = (\hat{\tau}\hat{\otimes} I)(I \hat{\otimes} \mu)\hat{\tau}\eta= (\eta \hat{\otimes} I)\mu,
 \\&(I \hat{\otimes} \eta)\hat{\tau}\mu=(\hat{\tau}\hat{\otimes} I)(I \hat{\otimes} \eta)\mu
 =(\hat{\tau}\hat{\otimes} I)(\mu \hat{\otimes} I)\eta,\\&
    (I\hat{\otimes} \hat{\tau})(I \hat{\otimes} \eta)\hat{\tau}\mu
    =(\hat{\tau}\hat{\otimes} I) (I\hat{\otimes} \hat{\tau})(I \hat{\otimes} \mu)\hat{\tau}\eta=(\eta \hat{\otimes} I)\hat{\tau}\mu,
    \\&(I \hat{\otimes} \mu)\hat{\tau}\eta=(\hat{\tau}\hat{\otimes} I)(I\hat{\otimes} \hat{\tau})(I \hat{\otimes} \eta)\mu
    =(\hat{\tau}\hat{\otimes} I)(\eta \hat{\otimes} I)\mu,
\\&   (I\hat{\otimes} \hat{\tau}) (I \hat{\otimes} \mu)\hat{\tau}\eta
=(\hat{\tau}\hat{\otimes} I)(I\hat{\otimes} \hat{\tau})(I \hat{\otimes} \eta)\hat{\tau}\mu
=(\hat{\tau}\hat{\otimes} I)(\eta \hat{\otimes} I)\hat{\tau}\mu
    \end{align*}
By Eq.~\eqref{Lac1}, we have
\begin{align*} 
 &(I\hat{\otimes} \hat{\tau})(I \hat{\otimes} \mu)\mu=(\hat{\tau}\hat{\otimes} I) (I \hat{\otimes} \mu)\hat{\tau}\mu, \ \ \
 (I \hat{\otimes} \mu)\hat{\tau}\mu= (\hat{\tau}\hat{\otimes} I)(I\hat{\otimes} \hat{\tau})(I \hat{\otimes} \mu)\mu,
 \\&(I\hat{\otimes} \hat{\tau})(I \hat{\otimes} \mu)\hat{\tau}\mu=(\hat{\tau}\hat{\otimes} I)(\mu \hat{\otimes} I)\hat{\tau}\mu,
 \ \ \ (\hat{\tau}\hat{\otimes} I) (I \hat{\otimes} \mu)\mu=(\hat{\tau}\hat{\otimes} I)(\mu \hat{\otimes} I)\mu,\\&
 (\hat{\tau}\hat{\otimes} I)(I\hat{\otimes} \hat{\tau})(I \hat{\otimes} \mu)\hat{\tau}\mu=(\mu \hat{\otimes} I)\hat{\tau}\mu.
    \end{align*}
In view of Eqs.~\eqref{Lac3}-\eqref{Lac4}, we have
\begin{align*} 
 (I \hat{\otimes} \eta)\hat{\tau}\eta=(\mu\hat{\otimes} I )\hat{\tau}\eta =(\eta\hat{\otimes} I )\hat{\tau}\eta=0.
    \end{align*}
Using Eq.~\eqref{PL01}, we have
\begin{align*} 
     (I \hat{\otimes} \pi)\pi(a\otimes x)=&(I\otimes \Delta) \Delta(a)\bullet (I \hat{\otimes} \mu)\mu(x)
     -(I\otimes \tau)(I\otimes \Delta) \Delta(a)\bullet (I\hat{\otimes} \hat{\tau})(I \hat{\otimes} \mu)\mu(x)
     \\&+(I\otimes \delta) \Delta(a)\bullet (I \hat{\otimes} \eta)\mu(x)
     -(I\otimes \tau)(I\otimes \delta) \Delta(a)\bullet (I\hat{\otimes} \hat{\tau})(I \hat{\otimes} \eta)\mu(x)
     \\&
     -(I\otimes \Delta) \tau\Delta(a)\bullet (I \hat{\otimes} \mu)\hat{\tau}\mu(x)
     +(I\otimes \tau)(I\otimes \Delta) \tau\Delta(a)\bullet (I\hat{\otimes} \hat{\tau})(I \hat{\otimes} \mu)\hat{\tau}\mu(x)
     \\&-(I\otimes \delta)\tau\Delta(a)\bullet (I \hat{\otimes} \eta)\hat{\tau}\mu(x)
     +(I\otimes \tau)(I\otimes \delta) \tau\Delta(a)\bullet (I\hat{\otimes} \hat{\tau})(I \hat{\otimes} \eta)\hat{\tau}\mu(x)
     \\&+(I\otimes \Delta) \delta(a)\bullet (I \hat{\otimes} \mu)\eta(x)
     -(I\otimes \tau)(I\otimes \Delta)\delta(a)\bullet (I\hat{\otimes} \hat{\tau})(I \hat{\otimes} \mu)\eta(x)
     \\&+(I\otimes \delta) \delta(a)\bullet (I \hat{\otimes} \eta)\eta(x)
     -(I\otimes \tau)(I\otimes \delta) \delta(a)\bullet (I\hat{\otimes} \hat{\tau})(I \hat{\otimes} \eta)\eta(x)
     \\&-(I\otimes \Delta) \tau\delta(a)\bullet (I \hat{\otimes} \mu)\hat{\tau}\eta(x)
     +(I\otimes \tau)(I\otimes \Delta) \tau\delta(a)\bullet (I\hat{\otimes} \hat{\tau})(I \hat{\otimes} \mu)\hat{\tau}\eta(x)
     \\&-(I\otimes \delta)\tau\delta(a)\bullet (I \hat{\otimes} \eta)\hat{\tau}\eta(x)
     +(I\otimes \tau)(I\otimes \delta) \tau\delta(a)\bullet (I\hat{\otimes} \hat{\tau})(I \hat{\otimes} \eta)\hat{\tau}\eta(x),
    \end{align*}
and
\begin{align*} 
     (\pi \hat{\otimes} I)\pi(a\otimes x)=&(\Delta\otimes I ) \Delta(a)\bullet (\mu \hat{\otimes} I)\mu(x)
     -(\tau\otimes I)(\Delta\otimes I) \Delta(a)\bullet (\hat{\tau}\hat{\otimes} I)(\mu \hat{\otimes} I )\mu(x)
     \\&+(\delta\otimes I) \Delta(a)\bullet (\eta \hat{\otimes} I)\mu(x)
     -(\tau\otimes I)(\delta\otimes I) \Delta(a)\bullet (\hat{\tau}\hat{\otimes} I)(\eta \hat{\otimes} I)\mu(x)
     \\&
     -(\Delta\otimes I) \tau\Delta(a)\bullet (\mu \hat{\otimes} I)\hat{\tau}\mu(x)
     +(\tau\otimes I)(\Delta\otimes I) \tau\Delta(a)\bullet (\hat{\tau}\hat{\otimes} I)(\mu \hat{\otimes} I)\hat{\tau}\mu(x)
     \\&-(\delta\otimes I )\tau\Delta(a)\bullet (\eta \hat{\otimes} I)\hat{\tau}\mu(x)
     +(\tau\otimes I)(\delta\otimes I) \tau\Delta(a)\bullet (\hat{\tau}\hat{\otimes} I)(\eta \hat{\otimes} I)\hat{\tau}\mu(x)
     \\&+(\Delta\otimes I) \delta(a)\bullet (\mu \hat{\otimes} I)\eta(x)
     -(\tau\otimes I)(\Delta\otimes I)\delta(a)\bullet (\hat{\tau}\hat{\otimes} I)(\mu \hat{\otimes} I)\eta(x)
     \\&+(\delta\otimes I) \delta(a)\bullet (\eta\hat{\otimes} I)\eta(x)
     -(\tau\otimes I)(\delta\otimes I) \delta(a)\bullet (\hat{\tau}\hat{\otimes} I)(\eta \hat{\otimes} I)\eta(x)
     \\&-(\Delta\otimes I) \tau\delta(a)\bullet (\mu \hat{\otimes} I)\hat{\tau}\eta(x)
     +(\tau\otimes I)(\Delta\otimes I) \tau\delta(a)\bullet (\hat{\tau}\hat{\otimes} I)( \mu \hat{\otimes}I)\hat{\tau}\eta(x)
     \\&-(\delta\otimes I)\tau\delta(a)\bullet (\eta \hat{\otimes} I)\hat{\tau}\eta(x)
     +(\tau\otimes I)(\delta\otimes I) \tau\delta(a)\bullet (\hat{\tau}\hat{\otimes} I)(\eta \hat{\otimes} I)\hat{\tau}\eta(x).
    \end{align*}
Combining the above equations, we have
\begin{align*}
\mathcal {J_\pi}(a\otimes x)
=& (I \hat{\otimes} \pi)\pi(a\otimes x)-(\tau\otimes I)(I \hat{\otimes} \pi)\pi(a\otimes x)-(\pi \hat{\otimes} I)\pi(a\otimes x)
\\=&E_1(a)\bullet \big((I \hat{\otimes} \mu)\mu(x)\big)-E_2(a)\bullet \big((I\hat{\otimes} \hat{\tau})
(I \hat{\otimes} \mu)\mu(x)\big)-E_3(a)\bullet \big((I \hat{\otimes} \mu)\hat{\tau}\mu(x)\big)
\\&+E_4(a)\bullet \big((I\hat{\otimes} \hat{\tau})(I \hat{\otimes} \mu)\hat{\tau}\mu(x)\big)
-E_5(a)\bullet \big((\hat{\tau}\hat{\otimes}I )(I \hat{\otimes} \mu)\mu(x)\big)
-E_6(a)\bullet \big((\mu \hat{\otimes} I )\hat{\tau}\mu(x)\big)
\\&+F_{1}(a)\bullet \big((I\hat{\otimes} \eta )\mu(x)\big)-F_{2}(a)\bullet \big((\eta\hat{\otimes} I )\mu(x)\big)
-F_{3}(a)\bullet \big((I\hat{\otimes} \eta )\hat{\tau}\mu(x)\big)\\&+F_{4}(a)\bullet \big((\eta\hat{\otimes} I )\hat{\tau}\mu(x)\big)
-F_{5}(a)\bullet \big((I\hat{\otimes} \mu )\hat{\tau}\eta(x)\big)+F_{6}(a)
\bullet \big((I\hat{\otimes} \hat{\tau})(I\hat{\otimes} \mu )\hat{\tau}\eta(x)\big)\\=&0.
\end{align*}  
This completes the proof.
\end{proof}

\begin{defi} A symmetric \(\text{AWB}^!\)-coalgebra is a triple $(B,\mu,\eta)$ consisting of a vector space
 $B$ and comultiplications $\mu,\eta:B\to B\otimes B$ that satisfy the following conditions:
\begin{align}
(I\otimes \mu)\mu &=(\mu\otimes I)\mu, \label{SQCo1}\\
\tau \eta&=\eta, \label{SQCo2}\\
(\eta\otimes I)\eta&=0=(I\otimes \eta)\eta, \label{SQCo3}\\
(I\otimes\eta)\mu&=(\mu\otimes I)\eta +(I\otimes\tau)(\mu\otimes I)\eta, \label{SQCo4}\\
(\eta\otimes I)\mu
 &=(I\otimes\tau)(\mu\otimes I)\eta +(I\otimes \mu)\eta, \label{SQCo5}
\end{align}
\end{defi}

\begin{pro}\label{LNP4} Let $(A, \Delta,\delta)$ be a noncommutative almost Poisson coalgebra and
$(B = \oplus_{i \in \mathbb{Z}} B_i,\mu,\eta)$ a completed symmetric \(\text{AWB}^!\)-coalgebra.
 Define a linear map $\pi: A\otimes B\rightarrow(A\otimes B)\hat{\otimes}(A\otimes B)$ by
\begin{align}\label{PL1}
\pi(a\otimes x)=&\Delta(a)\bullet \mu(x)-\tau\Delta(a)\bullet \hat{\tau}\mu(x)+\delta(a)\bullet\eta(x) 
\\=&\sum_{(a)}\sum_{i,j,\alpha}(a_{1}\otimes x_{1,i,\alpha}) 
\otimes(a_{2}\otimes x_{2,j,\alpha})-(a_{2}\otimes x_{2,j,\alpha}) 
\otimes(a_{1}\otimes x_{1,i,\alpha}) \nonumber\\&+(a_{[1]}\otimes x_{[1],i,\alpha}) 
\otimes(a_{[2]}\otimes x_{[2],j,\alpha}) \nonumber,  
\end{align}
for any $a,b\in A$ and $x,y\in B$, where
 $\Delta(a)=\sum_{(a)}a_{1}\otimes a_{2},~\delta(a)=\sum_{(a)}a_{[1]}\otimes a_{[2]}$,
$\mu(x)=\sum_{i,j,\alpha}x_{1,i,\alpha}\otimes x_{2,j,\alpha}$ and $\eta(x)=\sum_{i,j,\alpha}x_{[1],i,\alpha}\otimes x_{[2],j,\alpha}$.
 Then $(A\otimes B, \pi)$ is a completed Lie coalgebra, which is called the completed 
 Lie coalgebra induced from $(A,\Delta,\delta)$ by $(B, \mu,\eta)$. 
\end{pro}

\begin{proof}
The proof is analogous to that of Proposition ~\ref{LNP3}.
\end{proof}

\begin{ex} \label{Acq1}
Let $B=\mathbb Ke_1\oplus \mathbb Ke_2\oplus \mathbb Ke_3\oplus \mathbb Ke_4$. Define comultiplications
$\mu,\eta:B\to B\otimes B$ by
\[
\begin{array}{c|c|c}
b & \mu(b) & \eta(b)\\ \hline
e_1 & 0 & 0\\
e_2 & e_1\otimes e_1 & 0\\
e_3 & 0 & e_1\otimes e_1\\
e_4 & e_1\otimes e_3+e_3\otimes e_1
    & e_2\otimes e_1
\end{array}
\]
Then $(B,\mu,\eta)$ is an $\mathrm{AWB}^{!}$-coalgebra.
\end{ex}

\begin{ex}
Let \((B,\mu,\eta)\) be the \(\mathrm{AWB}^{!}\)-coalgebra in 
Example \ref{Acq1}. Set
\[
\tilde B=B\otimes_{\mathbb K}\mathbb K[t,t^{-1}]
=\bigoplus_{n\in\mathbb Z}\tilde B_n,
\qquad
\widetilde B_n=B\otimes\mathbb K t^n,
\]
and write \(b[n]=b\otimes t^n\). Define comultiplications
$\tilde\mu,\tilde\eta:
\tilde B\to\tilde B\hat{\otimes}\tilde B$
by (only non-zero comultiplications are listed):
\begin{align*}
&\tilde\mu(e_2[n])
  =\sum_{\substack{l,m\in\mathbb Z\\m+l=n}}
      e_1[l]\otimes e_1[m],\qquad
\tilde\mu(e_4[n])
  =\sum_{\substack{l,m\in\mathbb Z\\m+l=n}}
      e_1[l]\otimes e_3[m]+e_3[l]\otimes e_1[m],\\
&\tilde\eta(e_3[n])=\sum_{\substack{l,m\in\mathbb Z\\l+m=n}}
      e_1[l]\otimes e_1[m],\qquad
\tilde\eta(e_4[n])
  =\sum_{\substack{l,m\in\mathbb Z\\l+m=n}}
      e_2[l]\otimes e_1[m].
\end{align*}
 Then
$(\tilde B,\tilde\mu,\tilde\eta)$ is a completed $\mathrm{AWB}^{!}$-coalgebra.
\end{ex}

\subsection{Construction of completed Lie bialgebras from noncommutative almost Poisson bialgebras}
 
Propositions~\ref{LNP2} and~\ref{LNP4} give a Lie algebra and a
completed Lie coalgebra on tensor products respectively. We combine
these constructions by using the graded bilinear form on a quadratic
$\mathbb{Z}$-graded symmetric $\mathrm{AWB}^{!}$-algebra $B$. When $A$ is a
noncommutative almost Poisson bialgebra, the resulting algebra and
coalgebra on $A\otimes B$ satisfy the Lie bialgebra compatibility
condition.

We first show how invariant forms on the two factors induce an
invariant form on the tensor product Lie algebra. Recall that a
quadratic Lie algebra~\cite{Ls} is a Lie algebra $(L,\{\, ,\,\})$
equipped with a nondegenerate symmetric bilinear form $\varpi$
satisfying
\begin{equation}\label{Cbl1}
\varpi(\{x,y\},z)=\varpi(x,\{y,z\}),
\qquad x,y,z\in L.
\end{equation}

\begin{pro}\label{Spq}
Let $(A, \circ,[ \ , \ ],\omega)$ be a quadratic noncommutative almost Poisson algebra, $(B, \cdot,\ast)$ 
a symmetric $\mathrm{AWB}^{!}$-algebra with a non-degenerate 
bilinear form $\nu$, and $(A\otimes B, \{ \ , \ \})$ be the induced Lie algebra from
$(A, \circ,[ \ , \ ])$ by $(B, \cdot,\ast)$. Then $(A\otimes B, \{ \ , \ \}, \varpi)$ is a quadratic Lie algebra 
if $\nu$ is non-degenerate symmetric and the following equalities hold:
\begin{align}\label{Cc1}
\nu(x,y\cdot z)=\nu(x\cdot y,z), \ \ \ \nu(x,y\ast z)=\nu(x\ast y,z) , \ \ \ \forall~x,y,z\in B,\end{align}
 where $\varpi$ is defined by
\begin{align}\label{Cbl2}
\varpi(a\otimes x,b\otimes y)=\omega(a,b)\nu(x, y),\;\;\;~\forall~a, b\in A,\;\;x, y\in B,
\end{align}
\end{pro}
\begin{proof} By Eqs.~\eqref{Cac1},~\eqref{Af1} and~\eqref{Cbl2}, we have for all $a, b,c\in A,\;x, y,z\in B$,
\begin{align*}
	&\varpi(\{a\otimes x,b\otimes y\},c\otimes z)-\varpi(a\otimes x,\{b\otimes y,c\otimes z\})
\\=&\varpi(a\circ b\otimes x\cdot y-b\circ a\otimes y\cdot x+[a,b]\otimes x\ast y,c\otimes z)
\\&-\varpi(a\otimes x,b\circ c\otimes y\cdot z-c\circ b\otimes z\cdot y+[b,c]\otimes y\ast z)
\\=&\omega(a\circ b,c)\nu(x\cdot y,z)-\omega(b\circ a,c)\nu(y\cdot x,z)+\omega([a,b],c)\nu(x\ast y,z)
-\omega(a,b\circ c)\nu(x,y\cdot z)\\&+\omega( a,c\circ b)\nu(x,z\cdot y)-\omega(a,[b,c])\nu(x,y\ast z)
\\=&\omega(a\circ b,c)\big(\nu(x\cdot y,z)-\nu(x,y\cdot z)\big)-
\omega(a,c\circ b)\big(\nu(y\cdot x,z)-\nu(x,z\cdot y)\big)
\\&+\omega([a, b],c)\big(\nu(x\ast y,z)-\nu(x,y\ast z)\big).
\end{align*}
Thus, Eq.~\eqref{Cbl1} holds if Eq.~\eqref{Cc1} holds.
This finishes the proof.
\end{proof}

\begin{defi}
A quadratic symmetric $\mathrm{AWB}^{!}$-algebra $(B, \cdot,\ast, \nu)$ is a symmetric $\mathrm{AWB}^{!}$- algebra 
$(B, \cdot,\ast)$ together with a non-degenerate invariant symmetric bilinear form $\nu$ satisfying Eq.~\eqref{Cc1}.
\end{defi}

 In view of Proposition~\ref{Spq}, we focus on constructing 
Lie bialgebras via the tensor product of noncommutative almost Poisson bialgebras and quadratic symmetric $\mathrm{AWB}^{!}$-algebras.

\begin{defi}
Let $(B=\oplus_{i\in\mathbb{Z}}B_{i}, \cdot,\ast)$ be a $\mathbb{Z}$-graded symmetric $\mathrm{AWB}^{!}$ algebra. A bilinear form $\nu$ on $B$
 is called graded, if there exists some $m\in\mathbb{Z}$ such that $\nu(B_{i}, B_{j})=0$ when $i+j+m\neq0$.
A quadratic $\mathbb{Z}$-graded symmetric $\mathrm{AWB}^{!}$-algebra, denoted by $(B = \bigoplus_{i \in \mathbb{Z}} B_i, \cdot,\ast,\nu)$, 
is a $\mathbb{Z}$-graded symmetric $\mathrm{AWB}^{!}$-algebra equipped with a non-degenerate symmetric,
invariant and graded bilinear form $\nu$. When $B $ is finite dimensional, it reduces to a quadratic symmetric $\mathrm{AWB}^{!}$-algebra.
\end{defi}

\begin{ex} \label{Yea2}
Let $B_{0}=\mathbb Ke\oplus \mathbb Kf$ with binary 
operations $\cdot,\ast$ given by
\begin{align*}e\cdot e=e\cdot f=f\cdot e=f\cdot f=e\ast f=f\ast e=f\ast f=0, \qquad
e\ast e=f.
\end{align*}
 Then $(B_{0},\cdot,\ast)$ is a symmetric
$\mathrm{AWB}^{!}$-algebra. Define a symmetric bilinear form $\nu_{0}$ by
\begin{align*}
\nu_{0}(e,e)=\nu_{0}(f,f)=0,\qquad
\nu_{0}(e,f)=\nu_{0}(f,e)=1.
\end{align*}
It is easy to check that $\nu_{0}$ is nondegenerate and invariant on $B_{0}$. Thus,
 $(B_{0},\cdot,\ast,\nu_{0})$ is a quadratic symmetric $\mathrm{AWB}^{!}$-algebra.
Its Laurent affinization is
\begin{align*}
B=B_{0}\otimes\mathbb K[t,t^{-1}]
 =\bigoplus_{n\in\mathbb Z}
   (\mathbb Ke_n\oplus\mathbb Kf_n),
\qquad e_n=e\otimes t^n,\quad f_n=f\otimes t^n.
\end{align*}
Extend both operations by
\begin{align*}
(x\otimes t^i)\diamond(y\otimes t^j)=(x\diamond y)\otimes t^{i+j},\qquad \diamond\in\{\cdot,\ast\}.
\end{align*}
The bilinear form
\begin{align*}
\nu(x\otimes t^i,y\otimes t^j)=\nu_{0}(x,y)\delta_{i+j,0}
\end{align*}
is symmetric and graded. Then $(B,\cdot,\ast,\nu)$ is a quadratic $\mathbb Z$-graded
symmetric $\mathrm{AWB}^{!}$-algebra. 
\end{ex}

Given a quadratic $\mathbb{Z}$-graded symmetric $\mathrm{AWB}^{!}$-algebra $(B=\oplus_{i\in\mathbb{Z}}B_{i},\cdot,\ast,\nu)$. 
The bilinear form
$\nu$ can naturally expand to 
\begin{small}\begin{align*}\hat{\nu}:
(\underbrace{B\,\hat{\otimes}\,B\,\hat{\otimes}\,\cdots\,\hat{\otimes}\,
B}_{n\text{-fold}})\otimes(\underbrace{B\otimes B\otimes\cdots
\otimes B}_{n\text{-fold}})\longrightarrow \mathbb K,
\end{align*}\end{small}
for all $n\geq2$ by
\begin{small}\begin{align*}
\hat{\nu}\Big(\sum_{i_{1},\cdots,i_{n},\alpha} x_{1, i_{1}, \alpha}
\otimes\cdots\otimes x_{n, i_{n}, \alpha},\ \ y_{1}\otimes\cdots\otimes y_{n}\Big)
=\sum_{i_{1},\cdots,i_{n},\alpha}\prod_{j=1}^{n}
\nu(x_{j, i_{j}, \alpha},\; y_{j}).
\end{align*}\end{small}
It is easy to prove that $\hat{\nu}$ is left non-degenerate, that is, if
\begin{small}\begin{align*}
\hat{\nu}\Big(\sum_{i_{1}, \cdots, i_{n},\alpha}x_{1, i_{1}, \alpha}
\otimes\cdots\otimes x_{n, i_{n}, \alpha},\ \ y_{1}\otimes\cdots\otimes y_{n}\Big)
=\hat{\nu}\Big(\sum_{i_{1},\cdots,i_{n},\alpha} z_{1, i_{1}, \alpha}
\otimes\cdots\otimes z_{n, i_{n}, \alpha},\ \ y_{1}\otimes\cdots\otimes y_{n}\Big),
\end{align*}\end{small}
for all homogeneous elements $y_{1}, y_{2},\cdots, y_{n}\in B$, then
\begin{align*}
\sum_{i_{1},\cdots,i_{n},\alpha} x_{1, i_{1}, \alpha}
\otimes\cdots\otimes x_{n, i_{n}, \alpha}
=\sum_{i_{1},\cdots,i_{n},\alpha} z_{1, i_{1}, \alpha}
\otimes\cdots\otimes z_{n, i_{n}, \alpha}.
\end{align*}

\begin{lem} Let $(B=\oplus_{i\in\mathbb{Z}}B_{i}, \cdot,\ast, \nu)$ be a quadratic $\mathbb{Z}$-graded symmetric
 $\mathrm{AWB}^{!}$-algebra. Define linear maps $\mu_{\nu},\eta_{\nu}: B\rightarrow B\hat{\otimes} B$ by 
 \begin{align*}&\hat{\nu}(\mu_{\nu}(b_{1}),\;
b_{2}\otimes b_{3})=\nu(b_{1},\; b_{2}\cdot b_{3}),
\\&\hat{\nu}(\eta_{\nu}(b_{1}),\;
b_{2}\otimes b_{3})=\nu(b_{1},\; b_{2}\ast b_{3})\end{align*} for any $b_{1}, b_{2}, b_{3}\in B$.
Then $(B, \mu_{\nu},\eta_{\nu})$ is a completed symmetric $\mathrm{AWB}^{!}$-coalgebra.
\end{lem}

\begin{proof} Applying Eq.~\eqref{Cw3}, we obtain, for all $x,y,z,w\in B$,
\begin{align*}
\hat\nu\big((\mu_\nu\hat{\otimes} I)\eta_\nu(w),x\otimes y\otimes z\big)
=&\nu(w,(x\cdot y)\ast z),\\
=&\nu\big(w,x\cdot (y\ast z)-y\ast(x\cdot z)\big)
\\=&\hat\nu\big((I\hat{\otimes}\eta_\nu)\mu_\nu(w)-(\hat{\tau}\hat{\otimes}I)(I\hat{\otimes} \mu_\nu)\eta_\nu(w),x\otimes y\otimes z\big),
\end{align*}
which yields that Eq.~\eqref{SQCo4} holds.
By the same argument, Eqs.~\eqref{SQCo1}-~\eqref{SQCo3} and ~\eqref{SQCo5} hold.
\end{proof}

\begin{defi}
    A completed Lie bialgebra is a triple $(L=\oplus_{i\in \mathbb{Z}}L_i, \{ \ , \ \},\pi)$ such that
    $(L, \{ \ , \ \})$ is a Lie algebra,
    $(L, \pi)$ is a completed Lie coalgebra,
    and the following compatibility condition holds:
    \begin{equation}\label{Lbc}
        \pi(\{a, b\}) = (\mathrm{ad}(a) \hat{\otimes} I + I \hat{\otimes} \mathrm{ad}(a))\pi(b) 
        - (\mathrm{ad}(b) \hat{\otimes} I + I \hat{\otimes} \mathrm{ad}(b))\pi(a), \;\; \forall a, b \in L,\end{equation}
    where $\mathrm{ad}(a)(b)=\{ a, b \}$ for all $a, b \in L$.
\end{defi}
 An element
$\hat{r}\in L\hat{\otimes} L$ is said to be $\mathrm{ad}$-invariant if
$\bigl(I\hat{\otimes}\mathrm{ad}(x)+\mathrm{ad}(x)\hat{\otimes} I\bigr)(\hat{r})=0$. The equation
\[\mathbf{C}(\hat{r})=\{\hat{r}_{12},\hat{r}_{13}\}+\{\hat{r}_{13},\hat{r}_{23}\}+\{\hat{r}_{12},\hat{r}_{23}\}=0\]
is called the completed classical Yang-Baxter equation in $(L=\oplus_{i\in \mathbb{Z}}L_i,\{ \ , \ \})$ 
or completed CYBE for short.

\begin{defi} 
 Let $(L=\oplus_{i\in \mathbb{Z}}L_i,\{ \ , \ \})$ be a $\mathbb{Z}$-graded 
 Lie algebra and $\hat{r}\in L\hat{\otimes} L$. If $\hat{r}$ is a completed solution of the
CYBE in $(L,\{ \ , \ \})$ and $\hat{r}+\hat{\tau}(\hat{r})$ is $\mathrm{ad}$-invariant, then the completed Lie
  bialgebra $(L,\{ \ , \ \},\pi_{\hat{r}})$ induced by $\hat{r}$ is called a
 completed quasi-triangular Lie bialgebra. In particular, $(L,\{ \ , \ \},\pi_{\hat{r}})$
is called a completed triangular Lie bialgebra if $\hat{r}$ is skew-symmetric, where $\pi_{\hat{r}}$ 
is given by 
\begin{equation}\label{CB3}\pi_{\hat{r}}(x)=\bigl(I\hat{\otimes}\mathrm{ad}(x)+\mathrm{ad}(x)\hat{\otimes} I\bigr)\hat{r}.\end{equation}
\end{defi}

\begin{pro} Let $(B=\oplus_{i\in\mathbb{Z}}B_{i}, \cdot,\ast, \nu)$ be a quadratic $\mathbb{Z}$-graded
  symmetric $\mathrm{AWB}^{!}$-algebra.
Then the following identities hold
for all $x,y,z\in B$,
\begin{align}
&\mu(x\cdot y)=(I\hat\otimes L_{\cdot}(x))\mu(y)=(R_{\cdot}(y)\hat\otimes I)\mu(x), \label{SQt1}\\
&(L_{\cdot}(x)\hat\otimes I)\mu(y)=(I\hat\otimes R_{\cdot}(x))\mu(y), \label{SQt2}\\
&\eta(x\cdot y)=(L_{\cdot}(x)\hat\otimes I +I\hat\otimes L_{\cdot}(x))\eta(y), \label{SQt3}\\
&\eta(y\cdot x)=(R_{\cdot}(x)\hat\otimes I+I\hat\otimes R_{\cdot}(x))\eta(y), \label{SQt4}\\
&(L_{\ast}(x)\hat\otimes I)\mu(y)=\mu(x\ast y)+(I\hat\otimes R_{\cdot}(x))\eta(y)=(I\hat\otimes L_{\cdot}(y))\eta(x), \label{SQt5}\\
&(I\hat\otimes L_{\ast}(x))\mu(y)=\mu(x\ast y)+(L_{\cdot}(x)\hat\otimes I)\eta(y)=(R_{\cdot}(y)\hat\otimes I)\eta(x), \label{SQt6}\\
&(L_{\ast}(x)\hat\otimes I)\eta(y)=(I\hat\otimes L_{\ast}(x))\eta(y)=0, \label{SQt7}\\
&\eta(x\ast y)=0. \label{SQt8}
\end{align}
Moreover,
\begin{align}
(x\cdot y+y\cdot x)\ast z=0, \label{SQt9}\\
x\cdot (y\ast z)+(y\ast z)\cdot x&=0. \label{SQt10}
\end{align}
Consequently,
\begin{align}
&\eta(x\cdot y)=-\eta(y\cdot x), \label{SQt11}\\
&\tau \mu(x\ast y)=-\mu(x\ast y), \label{SQt12}\\
&((L_{\cdot}(x)+R_{\cdot}(x))\hat\otimes I)\eta(y)
=\big(I\hat\otimes(L_{\cdot}(x)+R_{\cdot}(x))\big)\eta(y)=0.
 \label{SQt13}
\end{align}
\end{pro}

\begin{proof} Using Eqs.~(\ref{Cc1}) and (\ref{Cw4}), we obtain for all $x,y,u,v\in B$
\begin{align*}
\hat\nu(\eta(x\cdot y),u\otimes v)&=\nu(x\cdot y,u\ast v)=\nu(y,(u\ast v)\cdot x)\\
 &=\nu(y,(u\cdot x)\ast v+u\ast(v\cdot x))\\
 &=\hat\nu\big(
 (L_{\cdot}(x)\hat\otimes I+I\hat\otimes L_{\cdot}(x))\eta(y),
 u\otimes v\big),
\end{align*}
that is, Eq.~(\ref{SQt3}) holds.
Note that
\begin{align*}
\hat\nu((L_{\ast}(x)\hat\otimes I)\mu(y),u\otimes v)
&=\nu(y,(x\ast u)\cdot v)\\
&=\nu(y,(x\cdot v)\ast u+x\ast(u\cdot v))\\
&=\hat\nu\big((I\hat\otimes R_{\cdot}(x))\eta(y)+\mu(x\ast y),u\otimes v\big).
\end{align*}
On the other hand, invariance gives
\[
\nu(y,(x\ast u)\cdot v)
=\nu((x\ast u),v\cdot y)
=\nu(x,u\ast(v\cdot y))=\hat\nu((I\hat\otimes L_{\cdot}(y))\eta(x),u\otimes v).
\]
Thus, Eq.~(\ref{SQt5}) holds.

To prove Eq.~\eqref{SQt9}, set
\[
S(x,y;z,w)=\nu(x\ast y,z\cdot w+w\cdot z).
\]
The expression $S$ is symmetric in $x,y$ and in $z,w$.
By invariance of $\nu$ and Eqs.~\eqref{Cw3} and~\eqref{Cw4}, we have
\begin{align*}
S(x,y;z,w)
&=\nu\bigl((x\ast y)\cdot z+z\cdot(x\ast y),w\bigr)\\
&=\nu\bigl((x\cdot z+z\cdot x)\ast y
           +x\ast(y\cdot z+z\cdot y),w\bigr)\\
&=\nu(y\ast w,x\cdot z+z\cdot x)
  +\nu(x\ast w,y\cdot z+z\cdot y)\\
&=S(y,w;z,x)+S(x,w;z,y).
\end{align*}
Fix $z$ and use cyclic permutations in $x,y,w$, we get
\begin{align*}&
S(x,y;z,w)=S(y,w;z,x)+S(w,x;z,y),\\&
S(y,w;z,x)=S(x,y;z,w)+S(w,x;z,y),\\& S(w,x;z,y)=S(x,y;z,w)+S(y,w;z,x).
\end{align*}
 It follows that
 $S(x,y;z,w)=S(y,w;z,x)=S(w,x;z,y)=0$. Consequently,
\begin{align*}
\nu\bigl(x,y\ast(z\cdot w+w\cdot z)\bigr)
=\nu\bigl(x\ast y,z\cdot w+w\cdot z\bigr)=0
\end{align*}
for all $x,y,z,w\in B$. Since 
$\nu$ is nondegenerate and $\ast$ is symmetric, this yields Eq.~\eqref{SQt9}.
The remaining identities can be verified analogously.
\end{proof}

Since $\ast$ is symmetric, $\hat{\tau}\eta=\eta$. Combining Eqs.~(\ref{SQt1})-(\ref{SQt13}), we have
\begin{align}&
(L_{\cdot}(y)\hat\otimes I)\mu(x)=\hat{\tau}(L_{\cdot}(x)\hat\otimes I)\mu(y)=
(R_\cdot(x)\hat\otimes I)\hat{\tau}\mu(y)=(I\hat\otimes R_\cdot(y))\mu(x), \label{SQt14}\\
&\eta(x\cdot y)=(L_{\cdot}(x)\hat\otimes I)\eta(y)
+\hat{\tau}(L_{\cdot}(x)\hat\otimes I)\eta(y), \label{SQt15}\\
&(L_{\cdot}(y)\hat\otimes I)\eta(x)=-\mu(x\ast y)-(L_{\cdot}(x)\hat\otimes I)\eta(y), \label{SQt16}\\
&(L_{\ast}(x)\otimes I)\mu(y)=\mu(x\ast y)-\hat{\tau}(L_{\cdot}(x)\hat\otimes I)\eta(y),
 \label{SQt17}\\
&(I\otimes L_{\ast}(x))\mu(y)=\mu(x\ast y)+(L_{\cdot}(x)\hat\otimes I)\eta(y),
 \label{SQt18}\\
&\mu(x\ast y)=\mu(y\ast x),\qquad \hat{\tau}\mu(x\ast y)=-\mu(x\ast y).
 \label{SQt19}
\end{align}

 \begin{thm}\label{LNP5}
Let $(A,\circ[ \ , \ ],\Delta, \delta)$ be a noncommutative almost Poisson bialgebra
and $(B=\oplus_{i\in\mathbb{Z}}B_{i}, \cdot,\ast, \nu)$ be a quadratic $\mathbb{Z}$-graded
  symmetric $\mathrm{AWB}^{!}$-algebra.
Define a Lie bracket $\{ \ , \ \}$ on $A\otimes B$ by Eq.~\eqref{Af1}, and
 a linear map $\pi: A\otimes B\rightarrow(A\otimes B)
\,\hat{\otimes}\,(A\otimes B)$ by Eq.~\eqref{PL1}.
Then $(A\otimes B,\{ \ , \  \},\pi)$ is a completed Lie bialgebra, where $\mu=\mu_{\nu}$ and $\eta=\eta_{\nu}$.
\end{thm} 

\begin{proof} In view of Proposition~\ref{LNP2} and Proposition~\ref{LNP4}, the proof that
 $(A\otimes B,\{ \ , \  \},\pi)$ is a completed Lie bialgebra
 reduces to verifying that Eq.~\eqref{Lbc} holds. In view of Eqs.~\eqref{An1}-~\eqref{An2} and ~\eqref{AB1}-~\eqref{AB2}, we obtain
 for all $a,b\in A$,
 \begin{align*}H_{1}(a,b)=&(L_{\circ}(a)\otimes I)\Delta(b)-(I\otimes R_{\circ}(a))\Delta(b)
  -(R_{\circ}(b)\otimes I)\tau\Delta(a)+(I\otimes L_{\circ}(b))\tau\Delta(a)=0
 ,\\H_{2}(a,b)=&(I\otimes L_{\circ}(b))\Delta(a)+(R_{\circ}(a)\otimes I)\Delta(b)=\Delta(b\circ a) ,
\\H_{3}(a,b)=&(I\otimes L_{\circ}(a))\Delta(b)+(R_{\circ}(b)\otimes I)\Delta(a)=\Delta(a\circ b),
\\H_{4}(a,b)=&(L_{\circ}(a)\otimes I)\tau\Delta(b)+(I\otimes R_{\circ}(b))\tau\Delta(a)=\tau\Delta(a\circ b),\\
H_{5}(a,b)=&(R_{\circ}(a)\otimes I)\tau\Delta(b)-(I\otimes L_{\circ}(a))\tau\Delta(b)
-(L_{\circ}(b)\otimes I)\Delta(a)+(I\otimes R_{\circ}(b))\Delta(a)=0,\\
H_{6}(a,b)=&(I\otimes R_{\circ}(a))\tau\Delta(b)+(L_{\circ}(b)\otimes I)\tau\Delta(a)=\tau\Delta(b\circ a),
\\H_{7}(a,b)=&(\mathrm{ad}(a)\otimes I+I\otimes \mathrm{ad}(a))(\Delta(b)+\tau\Delta(b))
+\big((L_{\circ}(b)+R_{\circ}(b))\otimes I-I\otimes (L_{\circ}(b)+R_{\circ}(b))\big)\delta(a)
\\=&(\Delta+\tau\Delta)([a, b]),\\
H_{8}(a,b)=&(I\otimes L_{\circ}(a))\delta(b)+(I\otimes R_{\circ}(a))\delta(b)
+(I\otimes L_{\circ}(b))\delta(a)+(I\otimes R_{\circ}(b))\delta(a)
\\&-(\mathrm{ad}(a)\otimes I)\Delta(b)-(\mathrm{ad}(a)\otimes I)\tau\Delta(b)
-(\mathrm{ad}(b)\otimes I)\Delta(a)-(\mathrm{ad}(b)\otimes I)\tau\Delta(a)
\\=&\delta(a\circ b+b\circ a),\\
H_{9}(a,b)=&(\mathrm{ad}(a)\otimes I)\Delta(b)+(I\otimes \mathrm{ad}(a))\Delta(b)
+(\mathrm{ad}(a)\otimes I)\tau\Delta(b)+(I\otimes \mathrm{ad}(a))\tau\Delta(b)
\\&+(L_{\circ}(a)\otimes I)\delta(b)+(R_{\circ}(a)\otimes I)\delta(b)
+(\mathrm{ad}(b)\otimes I)\Delta(a)+(I\otimes \mathrm{ad}(b))\Delta(a)
\\&+(\mathrm{ad}(b)\otimes I)\tau\Delta(a)+(I\otimes \mathrm{ad}(b))\tau\Delta(a)
+(L_{\circ}(b)\otimes I)\delta(a)+(R_{\circ}(b)\otimes I)\delta(a)
\\&-(I\otimes L_{\circ}(a))\delta(b)
-(I\otimes R_{\circ}(a))\delta(b)
-(I\otimes L_{\circ}(b))\delta(a)
-(I\otimes R_{\circ}(b))\delta(a)
\\=&-(\delta+\tau\delta)(a\circ b+b\circ a)=0
\end{align*}
Using Eqs.~\eqref{Af1} and ~\eqref{PL1}, we have for all $a\otimes x,b\otimes y\in A\otimes B$, 
\begin{align*}
 &\big(\mathrm{ad}(a\otimes x) \hat{\otimes} I + I \hat{\otimes} \mathrm{ad}(a\otimes x)\big)\pi(b\otimes y)
 \\=&\big(\mathrm{ad}(a\otimes x) \hat{\otimes} I + I \hat{\otimes} \mathrm{ad}(a\otimes x)\big)\big(\Delta(b)\bullet \mu(y)-\tau\Delta(b)\bullet \hat{\tau}\mu(y)+\delta(b)\bullet\eta(y)\big)
 \\=&\big((L_{\circ}(a)\otimes I)\Delta(b)\big)\bullet \big((L_{\cdot}(x)\otimes I)\mu(y)\big)
 -\big((R_{\circ}(a)\otimes I)\Delta(b)\big)\bullet \big((R_{\cdot}(x)\otimes I)\mu(y)\big)
 \\&+\big((\mathrm{ad}(a)\otimes I)\Delta(b)\big)\bullet \big((L_{\ast}(x)\otimes I)\mu(y)\big)
  +\big((I\otimes L_{\circ}(a))\Delta(b)\big)\bullet \big((I\otimes L_{\cdot}(x))\mu(y)\big)
 \\&-\big((I\otimes R_{\circ}(a))\Delta(b)\big)\bullet \big((I\otimes R_{\cdot}(x))\mu(y)\big)
 +\big((I\otimes \mathrm{ad}(a))\Delta(b)\big)\bullet \big((I\otimes L_{\ast}(x))\mu(y)\big)
 \\&-\big((L_{\circ}(a)\otimes I)\tau\Delta(b)\big)\bullet \big((L_{\cdot}(x)\otimes I)\hat{\tau}\mu(y)\big)
 +\big((R_{\circ}(a)\otimes I)\tau\Delta(b)\big)\bullet \big((R_{\cdot}(x)\otimes I)\hat{\tau}\mu(y)\big)
 \\&-\big((\mathrm{ad}(a)\otimes I)\tau\Delta(b)\big)\bullet \big((L_{\ast}(x)\otimes I)\hat{\tau}\mu(y)\big)
  -\big((I\otimes L_{\circ}(a))\tau\Delta(b)\big)\bullet \big((I\otimes L_{\cdot}(x))\hat{\tau}\mu(y)\big)
  \\&+\big((I\otimes R_{\circ}(a))\tau\Delta(b)\big)\bullet \big((I\otimes R_{\cdot}(x))\hat{\tau}\mu(y)\big)
-\big((I\otimes \mathrm{ad}(a))\tau\Delta(b)\big)\bullet \big((I\otimes L_{\ast}(x))\hat{\tau}\mu(y)\big) 
  \\&+\big((L_{\circ}(a)\otimes I)\delta(b)\big)\bullet \big((L_{\cdot}(x)\otimes I)\eta(y)\big)
 -\big((R_{\circ}(a)\otimes I)\delta(b)\big)\bullet \big((R_{\cdot}(x)\otimes I)\eta(y)\big)
 \\&+\big((\mathrm{ad}(a)\otimes I)\delta(b)\big)\bullet \big((L_{\ast}(x)\otimes I)\eta(y)\big)
 +\big((I\otimes L_{\circ}(a))\delta(b)\big)\bullet \big((I\otimes L_{\cdot}(x))\eta(y)\big)
 \\&-\big((I\otimes R_{\circ}(a))\delta(b)\big)\bullet \big((I\otimes R_{\cdot}(x))\eta(y)\big)
 +\big((I\otimes \mathrm{ad}(a))\delta(b)\big)\bullet \big((I\otimes L_{\ast}(x))\eta(y)\big)
\end{align*}
and
\begin{align*}
 &\big (\mathrm{ad}(b\otimes y) \hat{\otimes} I + I \hat{\otimes} \mathrm{ad}(b\otimes y)\big)\pi(a\otimes x)
 \\=&\big (\mathrm{ad}(b\otimes y) \hat{\otimes} I + I \hat{\otimes} \mathrm{ad}(b\otimes y)\big)
 \big(\Delta(a)\bullet \mu(x)-\tau\Delta(a)\bullet \hat{\tau}\mu(x)+\delta(a)\bullet\eta(x)\big)\\
 =&\big((L_{\circ}(b)\otimes I)\Delta(a)\big)\bullet \big((L_{\cdot}(y)\otimes I)\mu(x)\big)
 -\big((R_{\circ}(b)\otimes I)\Delta(a)\big)\bullet \big((R_{\cdot}(y)\otimes I)\mu(x)\big)
 \\&+\big((\mathrm{ad}(b)\otimes I)\Delta(a)\big)\bullet \big((L_{\ast}(y)\otimes I)\mu(x)\big)
  +\big((I\otimes L_{\circ}(b))\Delta(a)\big)\bullet \big((I\otimes L_{\cdot}(y))\mu(x)\big)
 \\&-\big((I\otimes R_{\circ}(b))\Delta(a)\big)\bullet \big((I\otimes R_{\cdot}(y))\mu(x)\big)
 +\big((I\otimes \mathrm{ad}(b))\Delta(a)\big)\bullet \big((I\otimes L_{\ast}(y))\mu(x)\big)
 \\& -\big((L_{\circ}(b)\otimes I)\tau\Delta(a)\big)\bullet \big((L_{\cdot}(y)\otimes I)\hat{\tau}\mu(x)\big)
 +\big((R_{\circ}(b)\otimes I)\tau\Delta(a)\big)\bullet \big((R_{\cdot}(y)\otimes I)\hat{\tau}\mu(x)\big)
 \\&-\big((\mathrm{ad}(b)\otimes I)\tau\Delta(a)\big)\bullet \big((L_{\ast}(y)\otimes I)\hat{\tau}\mu(x)\big)
  -\big((I\otimes L_{\circ}(b))\tau\Delta(a)\big)\bullet \big((I\otimes L_{\cdot}(y))\hat{\tau}\mu(x)\big)
  \\&+\big((I\otimes R_{\circ}(b))\tau\Delta(a)\big)\bullet \big((I\otimes R_{\cdot}(y))\hat{\tau}\mu(x)\big)
 -\big((I\otimes \mathrm{ad}(b))\tau\Delta(a)\big)\bullet \big((I\otimes L_{\ast}(y))\hat{\tau}\mu(x)\big) 
 \\&+\big((L_{\circ}(b)\otimes I)\delta(a)\big)\bullet \big((L_{\cdot}(y)\otimes I)\eta(x)\big)
 -\big((R_{\circ}(b)\otimes I)\delta(a)\big)\bullet \big((R_{\cdot}(y)\otimes I)\eta(x)\big)
 \\&+\big((\mathrm{ad}(b)\otimes I)\delta(a)\big)\bullet \big((L_{\ast}(y)\otimes I)\eta(x)\big)
 +\big((I\otimes L_{\circ}(b))\delta(a)\big)\bullet \big((I\otimes L_{\cdot}(y))\eta(x)\big)
 \\&-\big((I\otimes R_{\circ}(b))\delta(a)\big)\bullet \big((I\otimes R_{\cdot}(y))\eta(x)\big)
 +\big((I\otimes \mathrm{ad}(b))\delta(a)\big)\bullet \big((I\otimes L_{\ast}(y))\eta(x)\big),
\\
&\pi(\{a\otimes x,b\otimes y\})\\=&\pi(a\circ b\otimes x\cdot y-b\circ a\otimes y\cdot x+[a,b]\otimes x\ast y)
 \\=&\Delta(a\circ b)\bullet \mu(x\cdot y)-\tau\Delta(a\circ b)\bullet \hat{\tau}\mu(x\cdot y)+\delta(a\circ b)\bullet \eta(x\cdot y)
 \\&-\Delta(b\circ a)\bullet \mu(y\cdot x)+\tau\Delta(b\circ a)\bullet \hat{\tau}\mu(y\cdot x)-\delta(b\circ a)\bullet \eta(y\cdot x)
 \\&+\Delta([a,b])\bullet \mu(x\ast y)-\tau\Delta([a,b])\bullet \hat{\tau}\mu(x\ast y)+\delta([a,b])\bullet \eta(x\ast y).
 \end{align*}
 Combining Eqs.~\eqref{SQt14}-~\eqref{SQt19}, we have
\begin{align*}
 &\big(\mathrm{ad}(a\otimes x) \hat{\otimes} I + I \hat{\otimes} \mathrm{ad}(a\otimes x)\big)\pi(b\otimes y)
-\big (\mathrm{ad}(b\otimes y) \hat{\otimes} I + I \hat{\otimes} \mathrm{ad}(b\otimes y)\big)\pi(a\otimes x)
\\=&H_{1}(a,b)\bullet \big((L_{\cdot}(x)\otimes I)\mu(y)\big)-H_{2}(a,b)\bullet \big(\mu(y\cdot x)\big)
+H_{3}(a,b)\bullet \big(\mu(x\cdot y)\big)\\&-H_{4}(a,b)\bullet \big(\hat{\tau}\mu(x\cdot y)\big)
+H_{5}(a,b)\bullet \big((L_{\cdot}(y)\otimes I)\mu(x)\big)+H_{6}(a,b)\bullet \big(\hat{\tau}\mu(y\cdot x)\big)
\\&+H_{7}(a,b)\bullet \big(\mu(x\ast y)\big)+H_{8}(a,b)\bullet \big(\eta(x\cdot y)\big)
+H_{9}(a,b)\bullet \big((L_\cdot(x)\hat\otimes I)\eta(y)\big)
\\=&-\Delta(b\circ a)\bullet \big(\mu(y\cdot x)\big)+\Delta(a\circ b)\bullet \big(\mu(x\cdot y)\big)
-\tau\Delta(a\circ b)\bullet \big(\hat{\tau}\mu(x\cdot y)\big)\\&+\tau\Delta(b\circ a)\bullet \big(\hat{\tau}\mu(y\cdot x)\big)
+\big((\Delta+\tau\Delta)([a, b])\big)\bullet \big(\mu(x\ast y)\big)+
\big(\delta(a\circ b+b\circ a)\big)\bullet \big(\eta(x\cdot y)\big)
\\=&\pi(\{a\otimes x,b\otimes y\}),
\end{align*}
which indicates that Eq.~\eqref{Lbc} holds.
 
This completes the proof.
  \end{proof}

\begin{cor}\label{cor:polarized-affinization}
Assume that $(A,\circ,[\, ,\,],\Delta,\delta)$ is a noncommutative almost
Poisson bialgebra, and $(B=\bigoplus_{i\in\mathbb Z}B_i,\cdot,\ast,\nu)$ is a quadratic
$\mathbb Z$-graded symmetric $\mathrm{AWB}^{!}$-algebra.
Put $\mu=\mu_\nu$ and $\eta=\eta_\nu$, as in
Theorem~\ref{LNP5}. Write $m(a,b)=a\circ b$ and $\beta(a,b)=[a,b]$.
Let $m=s_A+c_A$ and $\cdot=s_B+c_B$ be the decompositions into
symmetric and skew-symmetric parts. Set
\begin{align*}
\Delta_s&=\tfrac12(\Delta+\tau\Delta),
&
\Delta_c&=\tfrac12(\Delta-\tau\Delta),\\
\mu_s&=\tfrac12(\mu+\hat{\tau}\mu),
&
\mu_c&=\tfrac12(\mu-\hat{\tau}\mu).
\end{align*}
Define two brackets and two cobrackets on $L=A\otimes B$ by
\begin{align*}
\{a\otimes u,b\otimes v\}_0
  &=2c_A(a,b)\otimes s_B(u,v)+2s_A(a,b)\otimes c_B(u,v),\\
\{a\otimes u,b\otimes v\}_1&=\beta(a,b)\otimes(u\ast v),\\
\pi_0(a\otimes u)&=2\Delta_c(a)\bullet\mu_s(u)+2\Delta_s(a)\bullet\mu_c(u),\\
\pi_1(a\otimes u)&=\delta(a)\bullet\eta(u).
\end{align*}
Then, for all $\lambda,\kappa\in\mathbb K$,
$\bigl(A\otimes B,\lambda\{\, ,\,\}_0+\kappa\{\, ,\,\}_1,\lambda\pi_0+\kappa\pi_1\bigr)
$
is a completed Lie bialgebra. When $\lambda=\kappa=1$, it
recovers the completed Lie bialgebra of Theorem~\ref{LNP5}.
Since the conclusion holds for every $\lambda,\kappa\in\mathbb K$,
$(\{\, ,\,\}_0,\pi_0)$ and $(\{\, ,\,\}_1,\pi_1)$ are
completed compatible Lie bialgebra structures on $A\otimes B$.
\end{cor}

\begin{proof} 
Substituting the symmetric and skew-symmetric parts into
Eqs.~\eqref{Af1} and~\eqref{PL1} gives
\[
\{\, ,\,\}=\{\, ,\,\}_0+\{\, ,\,\}_1,
\qquad
\pi=\pi_0+\pi_1.
\]

Under the scaling
\[
(m,\beta,\Delta,\delta)
\longmapsto
(\lambda m,\kappa\beta,\lambda\Delta,\kappa\delta),
\]
associativity, coassociativity, and Eqs.~\eqref{An1} and~\eqref{An2}
acquire the common factor $\lambda^2$. Every term in Eqs.~\eqref{Aw1},~\eqref{Aw2},
 \eqref{Pc1},~\eqref{Pc2},~ \eqref{AB1} and~\eqref{AB2} acquires the
factor $\lambda\kappa$. Thus,
$(A,\lambda m,\kappa\beta,\lambda\Delta,\kappa\delta)$
is a noncommutative almost Poisson bialgebra.
By Theorem~\ref{LNP5}, $\bigl(A\otimes B,\lambda\{\, ,\,\}_0+\kappa\{\, ,\,\}_1,\lambda\pi_0+\kappa\pi_1\bigr)
$ is a completed Lie bialgebra. Since the conclusion holds for every $\lambda,\kappa\in\mathbb K$,
$(\{\, ,\,\}_0,\pi_0)$ and $(\{\, ,\,\}_1,\pi_1)$ are 
completed compatible Lie bialgebra structures on $A\otimes B$.
\end{proof}

In the notation of Proposition~\ref{Bpo},
the data $p_\pm(t)=m\pm t\beta,~
\Upsilon_\pm(t)=\Delta\pm t\delta$
recover the bialgebra $(A,m,t\beta,\Delta,t\delta)$ for each
$t\in\mathbb K$. Its affinization has bracket
$\{\, ,\,\}_0+t\{\, ,\,\}_1$ and cobracket $\pi_0+t\pi_1$.

\begin{lem} \label{Gs}
Let $(B=\bigoplus_{n\in\mathbb Z}B_n,\cdot,\ast,\nu)$ be a
quadratic $\mathbb Z$-graded symmetric
$\mathrm{AWB}^{!}$-algebra. Let $\{e_j\}_{j\in\Omega}$ and
$\{f_j\}_{j\in\Omega}$ be homogeneous dual bases with respect
to $\nu$, so that $\nu(e_i,f_j)=\delta_{ij}$.
Then, for every $b\in B$, the following identities hold in
$B\hat\otimes B$:
\begin{align}
&\label{Sqb1}\sum_{j\in\Omega}(b\cdot e_j)\otimes f_j=\sum_{j\in\Omega}e_j\otimes(f_j\cdot b)
=\sum_{j\in\Omega}(b\cdot f_j)\otimes e_j=\sum_{j\in\Omega}f_j\otimes(e_j\cdot b),
\\&\label{Sqb2} \sum_{j\in\Omega}(e_j\cdot b)\otimes f_j
=\sum_{j\in\Omega}e_j\otimes(b\cdot f_j)=\sum_{j\in\Omega}(f_j\cdot b)\otimes e_j=\sum_{j\in\Omega}f_j\otimes(b\cdot e_j),
\\&\label{Sqb3}\sum_{j\in\Omega}(b\ast e_j)\otimes f_j
=\sum_{j\in\Omega}f_j\otimes(b\ast e_j)=\sum_{j\in\Omega}e_j\otimes(b\ast f_j)=\sum_{j\in\Omega}(b\ast f_j)\otimes e_j.
\end{align}
For either operation
$\diamond\in\{\cdot,\ast\}$, we have
\begin{align}\label{Sqb4}
T_\diamond&=\sum_{i,j\in\Omega}(e_i\diamond e_j)\otimes f_i\otimes f_j
 =\sum_{i,j\in\Omega}e_i\otimes(e_j\diamond f_i)\otimes f_j
 =\sum_{i,j\in\Omega}e_i\otimes e_j\otimes(f_i\diamond f_j),
\\ 
\label{Sqb5}
T_\diamond^{\mathrm{op}}&=\sum_{i,j\in\Omega}(e_j\diamond e_i)\otimes f_i\otimes f_j
=\sum_{i,j\in\Omega}e_i\otimes(f_i\diamond e_j)\otimes f_j
 =\sum_{i,j\in\Omega}e_i\otimes e_j\otimes(f_j\diamond f_i).
\end{align}

\end{lem}

\begin{proof}
Suppose that $\nu(B_p,B_q)=0$ whenever $p+q+m\ne0$.
The dual bases satisfy
\[\deg f_j=-\deg e_j-m.\]
For homogeneous $b$, the two-tensor sums in
Eqs.~\eqref{Sqb1}-\eqref{Sqb3} have total degree $\deg b-m$.
The three-tensor sums $T_\diamond$ and $T_\diamond^{\mathrm{op}}$
in Eqs.~\eqref{Sqb4} and~\eqref{Sqb5} have total degree $-2m$.
The symmetry and nondegeneracy of $\nu$ give
\begin{equation}
\sum_{j\in\Omega}e_j\otimes f_j=\sum_{j\in\Omega}f_j\otimes e_j.
\end{equation}
Indeed, pairing either side with $u\otimes v$ gives $\nu(u,v)$.
Write $\hat\nu$ for the componentwise tensor product pairing.
For arbitrary homogeneous $u,v\in B$, invariance and symmetry yield
\begin{align*}
\hat\nu\big(\sum_j(b\cdot e_j)\otimes f_j,\,u\otimes v\big)
=\nu(b\cdot v,u)=\nu(u\cdot b,v)=\hat\nu\big(\sum_j e_j\otimes(f_j\cdot b),\,u\otimes v\big),
\end{align*}
which implies that
\begin{align*}
\sum_j(b\cdot e_j)\otimes f_j=\sum_j e_j\otimes(f_j\cdot b).
\end{align*}
Every $z\in B$ has the expansions
\begin{equation*}z=\sum_k\nu(z,f_k)e_k=\sum_k\nu(z,e_k)f_k.
\end{equation*}
First, expand $e_i\diamond e_j$ in the basis $\{e_k\}$.
By invariance and symmetry,
\[
\nu(e_i\diamond e_j,f_k)
=\nu(e_i,e_j\diamond f_k)
=\nu(e_j\diamond f_k,e_i).
\]
Consequently,
\begin{align*}
T_\diamond
&=\sum_{i,j}(e_i\diamond e_j)\otimes f_i\otimes f_j=\sum_{i,j,k}
  \nu(e_i\diamond e_j,f_k)e_k\otimes f_i\otimes f_j\\&=\sum_{i,j,k}
  \nu(e_j\diamond f_k,e_i)e_k\otimes f_i\otimes f_j
=\sum_{k,j}e_k\otimes
 \big(\sum_i\nu(e_j\diamond f_k,e_i)f_i\big)
  \otimes f_j\\
&=\sum_{i,j}e_i\otimes(e_j\diamond f_i)\otimes f_j.
\end{align*}
The same argument applies to remaining identities. 
\end{proof}

 \begin{thm} \label{LNP6} Let $(A, \circ, [ \ , \ ])$ be a coherent noncommutative almost Poisson algebra 
 and $(B=\oplus_{i\in\mathbb{Z}}B_{i}, \cdot,\ast, \nu)$
  be a quadratic $\mathbb{Z}$-graded symmetric $\mathrm{AWB}^{!}$-algebra. Assume that $(A\otimes B, \{ \ , \ \})$ is the
induced $\mathbb{Z}$-graded Lie algebra from $(A, \circ, [ \ , \ ])$ 
by $(B=\oplus_{i\in\mathbb{Z}}B_{i}, \cdot,\ast,\nu)$. Let $\{e_j\}_{j\in\Omega}$ be a homogeneous basis of $B$ and
$\{f_j\}_{j\in\Omega}$ its homogeneous dual basis with respect
to $\nu$. Suppose that $r=\sum_{i}u_{i}\otimes v_{i}\in A\otimes A$ is a solution of the NAP-YBE in
  $(A, \circ, [ \ , \ ])$ with $r+\tau(r)$ invariant in $A$. Then
\begin{align}\label{LND} 
\hat{r}=\sum_{i}\sum_{j\in\Omega}(u_{i}\otimes e_{j})\otimes(v_{i}\otimes f_{j})
\in(A\otimes B)\,\hat{\otimes}\,(A\otimes B)  
\end{align}
is a completed solution of the CYBE in $(A\otimes B, \{ \ , \ \})$ with $\hat{r}+\hat{\tau} (\hat{r})$
 $\mathrm{ad}$-invariant in $A\otimes B$. In particular, if $r$ is skew-symmetric, then so is $\hat r$.

\end{thm}

\begin{proof} Since $\hat r$ is homogeneous of total degree $-m$, every
multidegree component of its CYBE expression is a finite sum.
By Eqs.~\eqref{Af1}, ~\eqref{LND}, ~\eqref{Sqb1} and~\eqref{Sqb3}, we obtain
\begin{small} \begin{align*}
&(\mathrm{ad}(a\otimes e_k)\hat{\otimes} I+I\hat{\otimes}\mathrm{ad}(a\otimes e_k) )(\hat{r}+\hat{\tau}\hat{r})
\\=&\sum_{i}\sum_{j} \{a\otimes e_k,u_i\otimes e_j\}\otimes (v_i\otimes f_j)+
(u_i\otimes e_j)\otimes \{a\otimes e_k,v_i\otimes f_j\}
\\&+\{a\otimes e_k,v_i\otimes f_j\}\otimes (u_i\otimes e_j)
+(v_i\otimes f_j)\otimes \{a\otimes e_k,u_i\otimes e_j\}
\\=&\sum_{j}\big((L_{\circ}(a)\otimes I)r\big)\bullet\big((e_k\cdot e_j)\otimes f_j\big)
-\big((R_{\circ}(a)\otimes I)r\big)\bullet\big((e_j\cdot e_k)\otimes f_j\big)
+\big((\mathrm{ad}(a)\otimes I)r\big)\bullet\big((e_k\ast e_j)\otimes f_j\big)
\\&
+\big((I\otimes L_{\circ}(a))r\big)\bullet\big(e_j\otimes (e_k\cdot f_j) \big)
-\big((I\otimes R_{\circ}(a))r\big)\bullet\big(e_j\otimes (f_j\cdot e_k) \big)
+\big((I\otimes \mathrm{ad}(a))r\big)\bullet\big(e_j\otimes (e_k\ast f_j) \big)
\\&+
\big((L_{\circ}(a)\otimes I)\tau(r)\big)\bullet\big((e_k\cdot f_j)\otimes e_j\big)
-\big((R_{\circ}(a)\otimes I)\tau(r)\big)\bullet\big((f_j\cdot e_k)\otimes e_j\big)
+\big((\mathrm{ad}(a)\otimes I)\tau(r)\big)\bullet\big((e_k\ast f_j)\otimes e_j\big)
\\&
+\big((I\otimes L_{\circ}(a))\tau(r)\big)\bullet\big(f_j\otimes (e_k\cdot e_j) \big)
-\big((I\otimes R_{\circ}(a))\tau(r)\big)\bullet\big(f_j\otimes (e_j\cdot e_k) \big)
+\big((I\otimes \mathrm{ad}(a))\tau(r)\big)\bullet\big(f_j\otimes (e_k\ast e_j) \big)
\\=&\sum_{j}(L_{\circ}(a)\otimes I-I\otimes R_{\circ}(a))(r+\tau(r))\bullet\big((e_k\cdot e_j)\otimes f_j\big)
+(I\otimes L_{\circ}(a)-R_{\circ}(a)\otimes I)(r+\tau(r))\bullet\big((e_j\cdot e_k)\otimes f_j\big)
\\&+(\mathrm{ad}(a)\otimes I+I\otimes\mathrm{ad}(a))(r+\tau(r))\bullet\big((e_k\ast e_j)\otimes f_j\big).\end{align*}
Thus, if $r+\tau(r)$ is invariant in $A$, then $\hat{r}+\hat{\tau}(\hat{r})$
 is invariant in $A\otimes B$. 
According to Eqs.~\eqref{Af1}, ~\eqref{LND} and ~\eqref{Sqb4}-~\eqref{Sqb5}, we get
\begin{align*}
\mathbf{C}(\hat{r})&=\{\hat{r}_{13},\hat{r}_{23}\}+\{\hat{r}_{12},\hat{r}_{23}\}+\{\hat{r}_{12},\hat{r}_{13}\}
\\=&\sum_{i,j}\sum_{p,q}\big(u_{i}\otimes u_{j}\otimes v_{i}\circ v_{j}\big)
\bullet \big(e_{p}\otimes e_{q}\otimes (f_{p}\cdot f_{q})\big)
-\big(u_{i}\otimes u_{j}\otimes v_{j}\circ v_{i}\big)
\bullet \big(e_{p}\otimes e_{q}\otimes (f_{q}\cdot f_{p})\big)
\\&+\big(u_{i}\otimes u_{j}\otimes [v_{i}, v_{j}]\big)
\bullet \big(e_{p}\otimes e_{q}\otimes (f_{p}\ast f_{q})\big)
+\big(u_{i}\otimes v_{i}\circ u_{j}\otimes  v_{j}\big)
\bullet \big(e_{p}\otimes (f_{p}\cdot e_{q})\otimes  f_{q}\big)
\\&-\big(u_{i}\otimes u_{j}\circ v_{i} \otimes  v_{j}\big)
\bullet \big(e_{p}\otimes (e_{q}\cdot f_{p})\otimes  f_{q}\big)
+\big(u_{i}\otimes [v_{i},u_{j}]\otimes  v_{j}\big)
\bullet \big(e_{p}\otimes (f_{p}\ast e_{q})\otimes  f_{q}\big)
\\&+\big(u_{i}\circ u_{j}\otimes v_{i}\otimes v_{j}\big)
\bullet \big((e_{p}\cdot e_{q})\otimes f_{p}\otimes f_{q}\big)
-\big(u_{j}\circ u_{i}\otimes v_{i}\otimes v_{j}\big)
\bullet \big((e_{q}\cdot e_{p})\otimes f_{p}\otimes f_{q}\big)
\\&+\big([u_{i}, u_{j}]\otimes v_{i}\otimes v_{j}\big)
\bullet \big((e_{p}\ast e_{q})\otimes f_{p}\otimes f_{q}\big)
\\=&\sum_{p,q}A(r)\bullet \big(e_{p}\otimes e_{q}\otimes (f_{p}\cdot f_{q})\big)
+\mathbf{A_1}(r)\bullet \big(e_{p}\otimes e_{q}\otimes (f_{q}\cdot f_{p})\big)
+\mathbf{S}(r)\bullet \big(e_{p}\otimes e_{q}\otimes (f_{p}\ast f_{q})\big)
\end{align*} 
\end{small}
Assume that $r$ is a solution of the NAP-YBE $\mathbf{S}(r)=\mathbf{A}(r)=0$ and $r+\tau(r)$ is invariant in $A$.
Then Proposition~\ref{Qsc} yields that $\mathbf{A_1}(r)=0$,
where $\mathbf{A_1}(r)=r_{12}\circ r_{23}-r_{23}\circ r_{13}-r_{13}\circ r_{12}.$
It follows that $\mathbf{C}(\hat{r})=0.$ In all,
$\hat{r}$ is a completed solution of the CYBE with $\hat{r}+\hat{\tau} (\hat{r})$ 
 $\mathrm{ad}$-invariant in $A\otimes B$.
By $\sum_{j\in\Omega}e_j\otimes f_j=\sum_{j\in\Omega}f_j\otimes e_j$ established
in the Lemma \ref{Gs}, we have$\hat\tau(\hat r)=-\hat r$
whenever $r$ is skew-symmetric.
The proof is completed.
\end{proof}

\begin{ex} 
Let$(A, \circ, [ \ , \ ])$ be a coherent noncommutative almost Poisson algebra with basis 
$\{\varepsilon_1,\varepsilon_2,\varepsilon_3,\varepsilon_4\}$ as
 given in Example~\ref{Yea1}, and let $(B,\cdot,\ast,\nu)$ be the 
 quadratic $\mathbb{Z}$-graded symmetric $\mathrm{AWB}^{!}$-algebra
 given in Example~\ref{Yea2}. 
Then by Theorem~\ref{LNP6}, 
\begin{align*}
       \hat{r} =& \sum_{m \in \mathbb{Z}}  (\varepsilon_{1} \otimes  e_{m}) \otimes (\varepsilon_{4} \otimes  f_{-m} )
       -(\varepsilon_{4} \otimes  e_{m}) \otimes (\varepsilon_{1} \otimes  f_{-m} )
       \\&+ k(\varepsilon_{4} \otimes  e_{m}) \otimes (\varepsilon_{4} \otimes  f_{-m} )
       +(\varepsilon_{1} \otimes  f_{m}) \otimes (\varepsilon_{4} \otimes  e_{-m} )
       \\&- (\varepsilon_{4} \otimes  f_{m}) \otimes (\varepsilon_{1} \otimes  e_{-m} )
       +k (\varepsilon_{4} \otimes  f_{m}) \otimes (\varepsilon_{4} \otimes  e_{-m} )
   \end{align*}
    is a completed solution of the CYBE in $(A\otimes B, \{ \ , \ \})$ and $\hat{r}+\hat{\tau}(\hat{r})$ is $\mathrm{ad}$-invariant.
\end{ex}


\begin{center}{\textbf{Acknowledgments}}
\end{center}
This work was supported by the Natural Science
Foundation of Zhejiang Province of China (LY19A010001), the Science
and Technology Planning Project of Zhejiang Province
(2022C01118).

\begin{center} {\textbf{Statements and Declarations}}
\end{center}
 All datasets underlying the conclusions of the paper are available
to readers. No conflict of interest exists in the submission of this
manuscript.


\end {document}